\documentclass[11pt,reqno]{amsart}
\usepackage{amsmath}
\usepackage{amsfonts}
\usepackage{amsmath}
\usepackage{amssymb}
\usepackage{amsthm}
\usepackage{array}
\usepackage{calc}
\usepackage{caption}
\usepackage{color}
\usepackage{dashbox}
\usepackage{dutchcal}
\usepackage{enumitem}
\usepackage{extarrows}
\usepackage[hang,flushmargin,symbol*]{footmisc}
\usepackage[margin=1in]{geometry}
\usepackage{graphicx}
\usepackage{float} 
\usepackage[colorlinks=true, citecolor=black, urlcolor=black, linkcolor=black]{hyperref}
\usepackage[capitalise]{cleveref}
\usepackage{mathdots}
\usepackage{mathrsfs}
\usepackage{mathtools}
\usepackage{setspace}
\usepackage{stmaryrd}
\usepackage{tikz-cd}
\usetikzlibrary{arrows,shapes,positioning}
\usetikzlibrary{decorations.markings}
\usetikzlibrary{patterns}
\usepackage[normalem]{ulem}
\usepackage{url}
\usepackage{verbatim}
\usepackage[colorinlistoftodos,loadshadowlibrary]{todonotes} 

\newtheorem{theorem}{Theorem}[section]
\newtheorem{lemma}[theorem]{Lemma}
 
\newtheorem{corollary}[theorem]{Corollary}
\newtheorem{proposition}[theorem]{Proposition}

\theoremstyle{definition}
\newtheorem{definition}[theorem]{Definition}
\newtheorem{example}[theorem]{Example}

\theoremstyle{remark}
\newtheorem{remark}[theorem]{Remark}
\newtheorem*{claim*}{Claim}

\renewcommand{\int}{{\rm int}}

\newcommand{\CC}{\mathbb{C}}

\newcommand{\QQ}{{\mathbb{Q}}}
\newcommand{\OO}{\mathcal{O}}

\newcommand{\pb}{{\arrow[dr, phantom, very near start, "\ulcorner"]}}

\def\overnorm#1{\overline{#1}\vphantom{#1}}
\renewcommand{\bar}[1]{\ensuremath{\overnorm{#1}}}
\newcommand{\Ms}[1][{g, n}]{{\overline{M}_{#1}}}

\newcommand{\Lie}{\operatorname{Lie}}

\newcommand{\bra}[1]{\left[{#1}\right]}

\newcommand{\pt}{{\rm pt}}

\renewcommand{\int}[1]{{\rm int}\,#1}

\usepackage[foot]{amsaddr}

\usepackage{tikz}
\usetikzlibrary{arrows.meta,calc,positioning,shapes.geometric}
\definecolor{peOld}{RGB}{139,52,52}
\definecolor{peNew}{RGB}{35,88,130}
\definecolor{peBranch}{RGB}{143,105,29}
\tikzset{
  pe/figure/.style={x=1cm,y=1cm,font=\small,
    line cap=round,line join=round},
  pe/curve/.style={draw=black,line width=.65pt},
  pe/old/.style={circle,draw=peOld,fill=peOld,inner sep=1.7pt},
  pe/new/.style={circle,draw=peNew,fill=white,line width=.8pt,
    inner sep=1.65pt},
  pe/node/.style={circle,fill=black,inner sep=1.7pt},
  pe/branch/.style={diamond,draw=peBranch,fill=peBranch,inner sep=1.8pt},
  pe/arrow/.style={-{Stealth[length=2mm]},line width=.65pt},
  pe/map/.style={-{Stealth[length=1.5mm]},draw=black!45,
    densely dashed,line width=.5pt},
  pe/note/.style={font=\footnotesize,align=center},
  pe/heading/.style={font=\small\bfseries,align=center},
  pe/cycleold/.style={circle,draw=peOld,fill=peOld!7,
    minimum size=7.5mm,inner sep=0pt},
  pe/cyclenew/.style={circle,draw=peNew,fill=white,
    minimum size=7.5mm,inner sep=0pt},
  pe/vertex/.style={circle,draw=black,fill=white,
    minimum size=8mm,inner sep=1pt}
}
\usetikzlibrary{arrows.meta,calc,positioning,shapes.geometric}
\definecolor{peOld}{RGB}{139,52,52}
\definecolor{peNew}{RGB}{35,88,130}
\definecolor{peBranch}{RGB}{143,105,29}
\tikzset{
  pe/figure/.style={x=1cm,y=1cm,font=\small,
    line cap=round,line join=round},
  pe/curve/.style={draw=black,line width=.65pt},
  pe/old/.style={circle,draw=peOld,fill=peOld,inner sep=1.7pt},
  pe/new/.style={circle,draw=peNew,fill=white,line width=.8pt,
    inner sep=1.65pt},
  pe/node/.style={circle,fill=black,inner sep=1.7pt},
  pe/branch/.style={diamond,draw=peBranch,fill=peBranch,inner sep=1.8pt},
  pe/arrow/.style={-{Stealth[length=2mm]},line width=.65pt},
  pe/map/.style={-{Stealth[length=1.5mm]},draw=black!45,
    densely dashed,line width=.5pt},
  pe/note/.style={font=\footnotesize,align=center},
  pe/heading/.style={font=\small\bfseries,align=center},
  pe/cycleold/.style={circle,draw=peOld,fill=peOld!7,
    minimum size=7.5mm,inner sep=0pt},
  pe/cyclenew/.style={circle,draw=peNew,fill=white,
    minimum size=7.5mm,inner sep=0pt},
  pe/vertex/.style={circle,draw=black,fill=white,
    minimum size=8mm,inner sep=1pt}
}

\title[Equivariant String and Dilaton equations in Quantum $K$]{Permutation-equivariant string and dilaton equations \\
in quantum $K$-theory}
\author{
Kamyar Amini$^1$, 
You-Cheng Chou$^2$,
Leo Herr$^3$,
Y.-P.\ Lee$^4$
}
\date{\today\\
1: Tata Institute of Fundamental Research, 2: KIAS, 3: Virginia Tech, 4: Academia Sinica
}

\begin{document}

\begin{abstract}
We prove a completely permutation-equivariant version of the string and dilaton equations in quantum $K$-theory for all genera. 
\end{abstract}

\maketitle

\section{Introduction}
\label{sec:introduction}

Witten--Kontsevich theory 
identifies the generating function for descendant intersection numbers of a point with the logarithm of a tau-function of the KdV hierarchy. In quantum $K$-theory, the corresponding descendants are the holomorphic Euler characteristics of tensor products of powers of the cotangent line bundles on the same moduli spaces of stable curves. What structure governs these Euler characteristics? Givental speculated that $q$-analogues of the Witten--Kontsevich tau-function might arise from the $K$-theory of the quotient stacks $[\Ms[g,n]/S_n]$ \cite[Preface]{GiventalPermI}.

Permutation equivariance enters even in the computation of ordinary invariants \cite[\S5(c)]{GiventalWDVV}. In fixed-point localization, an automorphism of a stable map may exchange two branches meeting a contracted component. The contribution of that component then depends on the trace of the transposition exchanging its two attaching points, not just on the ordinary Euler characteristic. A different motivation comes from mirror symmetry: as Milanov explains, the usual quantum Lefschetz principle for toric hypersurfaces can fail in ordinary quantum $K$-theory \cite[Introduction]{MilanovHeisenberg}.

Witten–Kontsevich theory has an equivalent formulation in terms of Virasoro constraints. The first two constraints are the string and dilaton equations. In genera zero and one, these two constraints suffice to compute every descendant integral from one initial value in each genus. Geometrically, both equations arise from forgetting a marking. Our starting point in permutation-equivariant quantum \(K\)-theory is to forget an entire cycle of markings at once: forgetting the whole cycle is equivariant, whereas forgetting a single marking in a nontrivial cycle is not.

\subsection{Main results}

Our main results, presented in Section~\ref{sec:main_results}, describe the simultaneous forgetting of several markings in equivariant $K$-theory. Let $I$ and $J$ be disjoint finite sets with $2g-2+|I|>0$, and write
\[
    \pi_J:\Ms[g,I\sqcup J]\longrightarrow\Ms[g,I],\qquad \pi:\mathcal C_{g,I}\longrightarrow\Ms[g,I]
\]
for the forgetful morphism and the universal curve. Write $L_b$ for the cotangent lines on the source, for $b\in I\sqcup J$, and $l_i$ for those on the base, for $i\in I$. Let $\mathcal H$ be the Hodge bundle.

We work over a coefficient \(\lambda\)-algebra \(\Lambda\) over \(\mathbb Q\), with Adams operations \(\Psi^k\). We use the \(K\)-theoretic pushforward \(f_*[E]:=[Rf_*E]\), extended \(\Lambda\)-linearly. In $K$-theoretic expressions we usually write $E$ for $[E]$, and labelled tensor powers $F^{\otimes J}$ carry the permutation action with the usual Koszul signs; see Subsection~\ref{subsec:general_conventions}.

Let $G\subseteq S_I$ act by relabeling the retained markings, and assume $q_{h(i)}=q_i$ for $h\in G$. Set
\[
    \mathcal U^{\mathrm{up}}(\mathbf q):=\prod_{i\in I}\frac{1}{1-q_iL_i},\qquad \mathcal U(\mathbf q):=\prod_{i\in I}\frac{1}{1-q_il_i}.
\]
These insertions package tensor products of powers of the cotangent line bundles. Their expansions and rational interpretation are made precise in Subsection~\ref{subsec:rational_function_conventions}. Let $\mathcal O_i$ denote a copy of the trivial line tagged by $i$, with $G$ permuting the tagged summands, and put
\[
    \mathcal A:=\pi_*\mathcal O_{\mathcal C_{g,I}}=1-\mathcal H^\vee,\qquad \mathcal W(\mathbf q):=\sum_{i\in I}\frac{q_i}{1-q_i}\mathcal O_i.
\]

\begin{theorem}[Permutation-equivariant string equation, Theorem~\ref{Thm:PE_string}]
In the $\mathbf q$-adic completion of $K^0_{G\times S_J}(\Ms[g,I])\otimes_{\mathbb Z}\Lambda$, we have
\[
    (\pi_J)_*\mathcal U^{\mathrm{up}}(\mathbf q)=\mathcal U(\mathbf q)\,\bigl(\mathcal A+\mathcal W(\mathbf q)\bigr)^{\otimes J}.
\]
\end{theorem}

Here $S_J$ acts trivially on the base. The universal curve contributes $\mathcal A$, while rational tails carrying a retained marking contribute $\mathcal W(\mathbf q)$. The labelled tensor power retains the permutation action on these contributions.

Taking traces gives a cyclewise string equation. Let $n=|I|$, keep the retained markings fixed, and let $J$ consist of a single $k$-cycle carrying the insertion $\nu\in\Lambda$ at every marking. Corollary~\ref{cor:cyclewise_PE_string} gives
\[
    \left\langle\mathcal U^{\mathrm{up}}(\mathbf q)\,\nu^{\otimes J}\right\rangle_{g,(1^n)\sqcup(k)}=\frac{\Psi^k(\nu)}{k}\left\langle\mathcal U(\mathbf q)\,\middle|\,1-\Psi^k(\mathcal H^\vee)+\sum_{i\in I}\frac{q_i^k}{1-q_i^k}\right\rangle_{g,n}.
\]
The class after the vertical bar is inserted in the Euler characteristic on the base. 
Here $(1^n)$ and $(k)$ record the retained and forgotten cycle types. The Adams operation comes from the cyclic trace on $\nu$, while $1/k$ comes from the cycle-type normalization. General descendant insertions and arbitrary cycle types are treated in Subsection~\ref{subsec:PE_string}.

For the dilaton equation, the forgotten markings carry the insertion $L_a-1$. Let $f_I(L)=\prod_{i\in I}f_i(L_i)$ be a $G$-equivariant descendant insertion, and define $f_I(l)$ analogously on the base. Put
\[
    \mathcal V_I:=\mathcal H+\mathcal H^\vee-2+\sum_{i\in I}\mathcal O_i.
\]
Write $\operatorname{Part}(J)$ for the set of set partitions of $J$. For a nonempty finite set $\xi$, let $\Lie(\xi)$ be the multilinear component of the free Lie algebra on generators labelled by $\xi$, regarded as a constant bundle with its natural $S_\xi$-action. These representations are introduced in Subsection~\ref{subsec:PE_dilaton}.

\begin{theorem}[Permutation-equivariant dilaton equation, Theorem~\ref{Thm:PE_dilaton}]
In the same completed equivariant $K$-theory, we have
\[
    (\pi_J)_*\left(f_I(L)\,\prod_{a\in J}(L_a-1)\right)=f_I(l)\,\sum_{\mathcal P\in\operatorname{Part}(J)}\prod_{\xi\in\mathcal P}\bigl(\mathcal V_I\,\Lie(\xi)\bigr).
\]
\end{theorem}

The group $S_J$ acts by relabeling the partitions and their tensor factors. Taking traces gives the character and cycle-type formulas in Corollaries~\ref{cor:PE_dilaton_character} and~\ref{cor:cyclewise_PE_dilaton}.

Both pushforward identities hold in arbitrary genus and retain the permutation actions before taking Euler characteristics or traces. Averaging the resulting characters gives the invariant Euler characteristics on quotient stacks.

\begin{theorem}[Stable maps, Theorem~\ref{Thm:PE_stable_maps}]
The string and dilaton pushforward identities also hold for stable maps to a smooth projective target, including the virtual structure sheaf and evaluation insertions, in coherent $G_0$-theory. 
\end{theorem}

Here the descendant and evaluation insertions act on the virtual structure-sheaf class by tensor product with perfect complexes; see \cite[Sections~3.2 and~6.1]{KhanKG}.

The string and dilaton equations are proved in Subsections~\ref{subsec:proof_PE_string} and~\ref{subsec:proof_PE_dilaton} by separating the contributions from the core and rational tails. Appendix~\ref{app:weighted_proof} gives another proof of the string equation using weighted stable curves and wall crossing. The conventions and reduction to the point-target calculation for stable maps are discussed in Subsection~\ref{s:4.2}.

Section~\ref{sec:specializations} discusses several specializations of our formulas. In genus zero, summing over forgotten cycle types produces the exponential involving Adams operations and recovers Givental's small $J$-function \cite{GiventalPermI} and Milanov's point formula \cite[Theorem~1.3]{MilanovHeisenberg}; see Subsection~\ref{subsec:genus_zero_point_specializations}. For the point target, Subsection~\ref{subsec:tang_specializations} discusses Tang's genus-zero string and dilaton equations, together with his genus-one balanced-sector calculations \cite[Propositions~1.1,~1.2 and~4.1, and the proof of Lemma~4.2]{TangReconstruction}.

As an application of the string equation, Section~\ref{sec:applications} computes a one-point descendant series on the universal stable hyperelliptic curve. Let $\overline{\mathcal H}_g$ be the closure of the hyperelliptic locus in $\Ms[g]$, with its reduced structure, and put
\[
    \overline{\mathcal H}_{g,1}:=\overline{\mathcal H}_g\times_{\Ms[g]}\Ms[g,1],
\]
as in \eqref{eq:stablehyper}. Let $L$ be the cotangent line at the marking. Theorem~\ref{thm:hyper} gives, for $g\geq2$,
\[
    \chi\!\left(\overline{\mathcal H}_{g,1};\frac{1}{1-qL}\right)=\frac{1}{\prod_{r=2}^{2g+2}(1-q^r)}-\frac{q}{(1-q)\prod_{r=2}^{2g+1}(1-q^{2r})}.
\]
The admissible-cover comparison and the boundary calculation are carried out in Subsections~\ref{subsec:admissible_model} and~\ref{subsec:boundary_jets}. Since every stable curve of genus two is hyperelliptic, this specializes to
\[
    \chi\!\left(\Ms[2,1];\frac{1}{1-qL}\right)=\frac{1}{\prod_{r=2}^6(1-q^r)}-\frac{q}{(1-q)(1-q^4)(1-q^6)(1-q^8)(1-q^{10})}.
\]
As a check, its leading pole recovers the cohomological one-point invariant, with $\psi_1=c_1(L)$:
\[
    \lim_{q\to1}(1-q)^5\chi\!\left(\Ms[2,1];\frac{1}{1-qL}\right)=\frac1{720}-\frac1{1920}=\intop\nolimits_{\Ms[2,1]}\psi_1^4=\frac{1}{24^2\,2!}.
\]

\subsection{Relation to previous work}\label{ss:historicaloverview}

Lee established the ordinary $K$-theoretic string and dilaton equations in all genera \cite{LeeQuantumK}. Subsequent permutation-equivariant formulas treat particular forgetting operations, choices of insertions, or genera. Givental studied genus-zero equations with mixed ordinary and permutable inputs \cite{GiventalPermVII}. Milanov obtained related equations and explicit genus-zero point formulas with fixed descendant markings and additional permutable primary insertions \cite{MilanovHeisenberg}. Tang established genus-zero equations with permuted descendant inputs and genus-one balanced-sector formulas for the point \cite{TangReconstruction}.

Our identities compute the simultaneous-forgetting pushforward before taking traces. They allow arbitrary cycle types on both the retained and forgotten markings in every genus, with compatible descendant insertions. Thus the forgotten markings may form cycles of any length, while the permutation action on the retained descendants is preserved. The earlier string and dilaton formulas discussed in Section~\ref{sec:specializations} are recovered by specialization.

\begin{figure}[htbp]
    \centering
    \begin{tabular}{c|c|c|c}
        & Non-equivariant & Earlier PE cases & Full PE \\
        \hline
        $g=0$ & \cite{LeeQuantumK} & \cite{GiventalPermVII,MilanovHeisenberg,TangReconstruction} & $\checkmark$ \\
        $g=1$ & \cite{LeeQuantumK} & \cite{TangReconstruction} & $\checkmark$ \\
        $g\geq2$ & \cite{LeeQuantumK} & & $\checkmark$
    \end{tabular}
    \caption{String and dilaton equations. ``Full PE'' allows arbitrary cycle types on both retained and forgotten markings. Checkmarks denote the simultaneous-forgetting identities of the present paper.}
    \label{fig:history}
\end{figure}

Computing descendant potentials is a separate problem. Ordinary point invariants in genera zero and one were computed by Lee \cite{LeePoint} and Lee--Qu \cite{LeeQu}. Permutation-equivariant results include explicit formulas for special insertions \cite{GiventalPermI,GiventalPermX,MilanovHeisenberg} and reconstruction from one-point invariants; Tang's reconstruction allows general permuted descendants \cite{TangReconstruction}. Section~\ref{sec:applications} computes the genus-two one-point series. Explicit full permutation-equivariant descendant potentials through genus two are the subject of subsequent work by Chou, in preparation \cite{ChouGenusTwo}, building on the present identities by successively forgetting cycles.

\begin{figure}[htbp]
    \centering
    \begin{tabular}{c|c|c|c}
        & Non-equivariant & PE results & \shortstack{Explicit full PE\\(in preparation)} \\
        \hline
        $g=0$ & \cite{LeePoint} & \cite{GiventalPermI,GiventalPermX,MilanovHeisenberg,TangReconstruction} & \cite{ChouGenusTwo} \\
        $g=1$ & \cite{LeeQu} & \cite{TangReconstruction} & \cite{ChouGenusTwo} \\
        $g=2$ & 1-point, $\checkmark$ & & \cite{ChouGenusTwo}
    \end{tabular}
    \caption{Descendant potentials for the point. The checkmark denotes our one-point result. Chou's entries refer to subsequent work in preparation.}
    \label{fig:history-potentials}
\end{figure}

\subsection{Convention and notation}
\label{subsec:general_conventions}

All stacks and representations are over $\mathbb C$. Fix a coefficient $\lambda$-algebra $\Lambda$ over $\mathbb Q$, with Adams operations $\Psi^k$.

We write $K^0$ for the Grothendieck ring of vector bundles and $G_0$ for the Grothendieck group of coherent sheaves. The moduli stacks of stable and weighted stable curves used here, and their finite relabeling quotients, are smooth Deligne--Mumford stacks with projective coarse moduli spaces. Every coherent sheaf on these stacks thus admits a finite locally free resolution \cite[Theorem~4.4 and Proposition~5.1]{KreschGeometry}, identifying
\[
    K^0(\Ms[g,I])\cong G_0(\Ms[g,I])
\]
and also equivariantly.

On the possibly singular fiber powers $\mathcal C_{g,I}^{J}$ in Appendix~\ref{app:weighted_proof}, we carry out the coherent-sheaf calculations in $G_0$ and identify the resulting classes with $K^0$-classes after pushforward to the smooth base. We also use $G_0$ for stable-map moduli in Subsection~\ref{s:4.2}; see Remark~\ref{rem:stable_maps_G0} for why the virtual structure sheaf need not come from $K^0$. Perfect complexes act on coherent classes by derived tensor product,
\[
    K^0(Y)\times G_0(Y)\longrightarrow G_0(Y).
\]
This is the interpretation of tensoring the virtual structure sheaf with descendant and evaluation insertions; see \cite[Sections~3.2 and~6.1]{KhanKG}.

We usually write $E$ for the Grothendieck class $[E]$ of a sheaf or complex. Our conventions are
\[
\begin{aligned}
    E,F\in D^b_{\mathrm{coh}}(Y):&\qquad E\simeq F,\\
    E,F\in K^0(Y)\text{ or }G_0(Y):&\qquad E=F.
\end{aligned}
\]
We write $\otimes^{\mathbf L}$ for derived tensor products, and $\otimes$ for vector bundles or whenever ordinary and derived tensor products agree. On singular spaces, tensor products of coherent complexes are used with at least one perfect factor.

Products in $K^0$ and the action of $K^0$ on $G_0$ are written as $EF$ or with $\prod$, with
\[
    EF:=[E\otimes^{\mathbf L}F],
\]
where the right-hand side is computed using representatives. Tensor products of representations and extensions of coefficients retain their ordinary algebraic meaning.

Tensor products of complexes use the Koszul symmetry
\[
    u\otimes v\longmapsto(-1)^{pq}v\otimes u,\qquad u\in E^p,\quad v\in F^q.
\]
Labelled tensor powers $F^{\otimes J}$ carry the resulting $S_J$-action. More generally, when a group acts by relabeling the factors of an indexed product, we use this symmetry. In particular, for vector bundles $E_a$,
\[
    \prod_{a\in J}(E_a-1):=\left[\bigotimes_{a\in J}^{\mathbf L}\bigl(E_a\oplus\mathcal O[1]\bigr)\right],
\]
so the unit factors are odd.

For the proper morphisms considered here, our pushforward notation is
\[
\begin{aligned}
    Rf_*:&\ D^b_{\mathrm{coh}}(Y)\longrightarrow D^b_{\mathrm{coh}}(Z),\\
    f_*:&\ G_0(Y)\longrightarrow G_0(Z).
\end{aligned}
\]
For a coherent sheaf $\mathcal F$ on $Y$, define
\[
    f_*[\mathcal F]:=[Rf_*\mathcal F]=\sum_{j\geq0}(-1)^j[R^jf_*\mathcal F]\in G_0(Z).
\]
For proper morphisms between the smooth stacks considered above, we also regard $f_*$ as a map on $K^0$ through the identification $K^0\cong G_0$. Pushforwards are extended $\Lambda$-linearly.

For a proper stack $Y$ considered here, with structure morphism $p:Y\to\mathrm{pt}$, and a bounded coherent complex $E$, we write
\[
    \chi(Y;E):=p_*[E]=\sum_{j\in\mathbb Z}(-1)^j\dim_{\mathbb C}H^j(Y;E)
\]
for its holomorphic Euler characteristic. This depends only on the Grothendieck class of $E$ and extends $\Lambda$-linearly and coefficientwise to formal insertions.

For a $G$-equivariant complex $E$, the equivariant Euler characteristic satisfies
\[
    [R\Gamma(Y;E)]=\sum_{j\in\mathbb Z}(-1)^j[H^j(Y;E)]\in R(G),\qquad \chi(Y;E)=\dim[R\Gamma(Y;E)].
\]
Its character at $\sigma\in G$ is
\[
\operatorname{Tr}\!\left(\sigma\mid[R\Gamma(Y;E)]\right)=\operatorname{str}_\sigma R\Gamma(Y;E)=\sum_{j\in\mathbb Z}(-1)^j\operatorname{Tr}\!\left(\sigma\mid H^j(Y;E)\right).
\]

Let $\tau$ have order $m$ and act trivially on a stack $Y$, and let $E$ be a $\tau$-equivariant vector bundle. Its class-valued trace is
\[
    \operatorname{Tr}_\tau^K(E):=\sum_{\zeta^m=1}\zeta[E_\zeta]\in K^0(Y)\otimes_{\mathbb Z}\mathbb Q(\zeta_m),
\]
where $E_\zeta$ is the $\zeta$-eigensubbundle and $\zeta_m$ is a primitive $m$th root of unity. Since taking eigensubbundles is exact, this formula descends to an additive map on equivariant $K$-theory.
It is multiplicative, retains commuting equivariant structures, and extends coefficientwise to generating series. The same construction using coherent eigensheaves defines the trace on equivariant $G_0$.

For $V\in K^0(Y)$, the class-valued trace of a $k$-cycle on $V^{\otimes k}$ is $\Psi^k(V)$. When $E$ is $S_N$-equivariant and $S_N$ acts trivially on the base, its class-valued traces lie in rationalized $K^0$, or $G_0$, without adjoining roots of unity.

Throughout this paper, ``ordinary'' quantum $K$-theory means the non-permutation-equivariant version.

\subsection*{Acknowledgments}
We thank Todor Milanov, and Maxime Cazaux for helpful discussion.

You-Cheng Chou is supported by KIAS individual grant (HP 104201). Y.-P.~Lee is partially supported by Taiwan NSTC and Institute of Mathematics, Academia Sinica.

\subsection*{AI usage statement}

Parts of this work utilized AI assistance. Specifically, our preliminary works and partial results over the years were refined into a rigorous formulation presented as Theorem~\ref{Thm:PE_string} with the aid of Claude and ChatGPT. Building upon this foundation, the authors formulated Theorem~\ref{Thm:PE_dilaton}, the proof of which was also completed with AI support. AI was also used in revisions and audits of the draft.

\section{The ordinary $K$-theoretic string and dilaton equations}

We begin with an ``ordinary,'' i.e., non-equivariant formula specializing to both the string and dilaton equation \cite{LeeQuantumK}. We will upgrade this to an $S_n$-equivariant formula in the next section. 

Our formulas apply to the quantum $K$-theory of any target $X$ \cite{GiventalWDVV,LeeQuantumK}, but the target $X$ does not play a big role. We restrict to the case $X = \pt$ here and return to general $X$ in Section~\ref{s:4.2}.

\subsection{Descendant insertions and conventions}
\label{subsec:rational_function_conventions}

Fix a coefficient $\lambda$-algebra $\Lambda$ over $\mathbb Q$, with Adams operations $\Psi^k$. Let $z$ be the cotangent variable and $q_1,\ldots,q_r$ the formal parameters. Choose $t_i=q_i$ for expansion at zero or $t_i=q_i^{-1}$ for expansion at infinity.

Write $\mathscr R_\Lambda(\mathbf t)$ for the algebra of insertions of the form
\[
    f(z,\mathbf t)=\frac{P(z,\mathbf t)}{Q(z,\mathbf t)},\qquad P\in\Lambda[z,z^{-1},\mathbf t],\quad Q\in\mathbb Q[z,z^{-1},\mathbf t],\quad Q(z,\mathbf0)=1.
\]
We expand in the formal parameters $t_i$. The coefficient of each monomial $\mathbf t^\alpha$ is a Laurent polynomial in $z$, so it has finitely many coefficients and we can evaluate at $z=L$. Thus $f(L,\mathbf{t})$ is a power series in the $t_i$ with coefficients in $K^0(\Ms[g,n])\otimes_{\mathbb Z}\Lambda$. With no formal parameters, $\mathscr R_\Lambda(\varnothing)=\Lambda[z,z^{-1}]$.
For a proper morphism $\pi:\Ms[g,n]\to Y$, write $\pi_*[E]:=[R\pi_*E]$ for the $K$-theoretic pushforward, extended $\Lambda$-linearly. For series $E(\mathbf t)=\sum_\alpha\mathbf t^\alpha E_\alpha$ and $F(\mathbf t)=\sum_\alpha\mathbf t^\alpha F_\alpha$ with $E_\alpha,F_\alpha\in K^0(\Ms[g,n])\otimes_{\mathbb Z}\Lambda$, products and pushforwards are given by
\[
    (EF)_\alpha=\sum_{\beta+\gamma=\alpha}E_\beta F_\gamma,\qquad \pi_*E(\mathbf t)=\sum_\alpha\mathbf t^\alpha\pi_*E_\alpha.
\]
The sum in the product is finite for each $\alpha$.

The following lemma justifies writing the insertions as rational functions. 

\begin{lemma}[Rational evaluation]
\label{lem:rational_evaluation}
Let $L$ be an invertible element of a $\mathbb Q$-algebra satisfying a nonzero polynomial relation over $\mathbb Q$. If $Q\in\mathbb Q[z,z^{-1},\mathbf t]$ and $Q(z,\mathbf0)=1$, then $Q(L,\mathbf t)$ is invertible in $\mathbb Q[L,L^{-1}]\otimes_{\mathbb Q}\mathbb Q(\mathbf t)$. Its inverse expands to the formal inverse of $Q(L,\mathbf t)$.
\end{lemma}

\begin{proof}
The algebra $\mathbb Q[L,L^{-1}]$ is finite dimensional. Multiplication by $Q(L,\mathbf t)$ has a matrix over $\mathbb Q[\mathbf t]$ that specializes to the identity at $\mathbf t=0$. Inverting this matrix over $\mathbb Q(\mathbf t)$ and applying it to $1$ gives the inverse over $\mathbb Q(\mathbf t)$. Its expansion gives the formal inverse.
\end{proof}

A suitable tensor power of a cotangent line $L$ on $\Ms$ descends to the coarse moduli space of $\Ms$, where its class is unipotent. Thus
\[
    (L^M-1)^N=0\qquad\text{in }K^0(\Ms[g,n])\otimes_{\mathbb Z}\mathbb Q
\]
for some positive integers $M,N$. Lemma~\ref{lem:rational_evaluation} shows that $f(L, \mathbf{t})$ is the expansion of a rational function of $\mathbf t$ with coefficients in $K^0(\Ms[g,n])\otimes_{\mathbb Z}\Lambda$. The same holds for the moduli spaces of stable maps $\Ms(X, \beta)$ that arise in \S \ref{s:4.2}. 

Linearity of pushforward preserves this property. Indeed, for a finite numerator and $d(\mathbf t)\in\mathbb Q[\mathbf t]$ with $d(\mathbf0)\ne0$,
\[
    \pi_*\!\left(\frac{\sum_\alpha\mathbf t^\alpha E_\alpha}{d(\mathbf t)}\right)=\frac{\sum_\alpha\mathbf t^\alpha\pi_*E_\alpha}{d(\mathbf t)}.
\]

Let $\pi:\Ms[g,n]\to Y$ be proper, let $g_i\in\mathscr R_\Lambda(\mathbf t)$, and let $\Theta\in K^0(\Ms[g,n])\otimes_{\mathbb Z}\Lambda$. Thus the coefficientwise descendant pushforward has a rational representative:
\[
    \pi_*\!\left(\Theta\,\prod_{i=1}^n g_i(L_i)\right)\in\bigl(K^0(Y)\otimes_{\mathbb Z}\Lambda\bigr)\otimes_{\mathbb Q}\mathbb Q(\mathbf q).
\]

\begin{definition}\label{def:Kcorrelators}
For the structure morphism $\pi:\Ms[g,n]\to\mathrm{pt}$, the $K$-\emph{theoretic correlators} are Euler characteristics of the form
\[
    \left\langle g_1,\ldots,g_n\mid\Theta\right\rangle_{g,n}:=\chi\!\left(\Ms[g,n];\Theta\,\prod_{i=1}^n g_i(L_i)\right)\in\Lambda\otimes_{\mathbb Q}\mathbb Q(\mathbf q).
\]
We omit $\Theta$ when it is the structure sheaf.
\end{definition}

Once both sides have rational dependence on $\mathbf q$, the following lemma justifies verifying pushforward identities by comparing their expansions. We take $A=K^0(Y)\otimes_{\mathbb Z}\Lambda$, or the corresponding equivariant group. For ordinary Euler characteristics, this specializes to $A=\Lambda$.

\begin{lemma}[Rational expansion]
\label{lem:rational_expansion}
Let $A$ be a $\mathbb Q$-vector space. Expansion in a fixed order gives an injective map
\[
    A\otimes_{\mathbb Q}\mathbb Q(q_1,\ldots,q_r)\hookrightarrow A((t_1))\cdots((t_r)).
\]
\end{lemma}

\begin{proof}
Clearing a common scalar denominator reduces injectivity to the fact that a Laurent polynomial with zero expansion has every coefficient zero.
\end{proof}

By Lemma~\ref{lem:rational_expansion}, equality of these rational functions can be checked through their simultaneous power-series expansions. For insertions in $\mathscr R_\Lambda(\mathbf t)$, the condition $Q(z,\mathbf0)=1$ ensures that these expansions are independent of the order. This order independence need not hold for general rational expressions.

An important case throughout the paper is the product of insertions $\prod_{i=1}^n(1-q_iL_i)^{-1}$. Its pushforward along a proper morphism $\pi:\Ms[g,n]\to Y$ is rational in $\mathbf q$ by Lemma~\ref{lem:rational_evaluation} and linearity of pushforward. This rational expression is useful in two ways. By Lemma~\ref{lem:rational_expansion}, injectivity of expansion lets us prove a formula for it by comparing coefficients at $\mathbf q=0$, where
\[
    \pi_*\!\left(\prod_{i=1}^n\frac{1}{1-q_iL_i}\right)=\sum_{d_1,\ldots,d_n\geq0}\left(\prod_{i=1}^n q_i^{d_i}\right)\pi_*\!\left(\prod_{i=1}^n L_i^{d_i}\right).
\]
Conversely, a rational formula for this pushforward recovers the pushforwards of all integer powers of the $L_i$. Given $d_1,\ldots,d_n\in\mathbb Z$, expand $q_i$ at zero when $d_i\geq0$ and at infinity when $d_i<0$. The coefficient of $\prod_iq_i^{d_i}$ is then
\[
    (-1)^{\#\{i:d_i<0\}}\,\pi_*\!\left(\prod_{i=1}^n L_i^{d_i}\right).
\]
Taking $\pi$ to be the structure morphism recovers the descendant Euler characteristics for all integer powers.

Throughout the paper, we use $\mathscr R_\Lambda(\mathbf q)$ for our insertions and expand at $\mathbf q=0$ unless otherwise specified.

\subsection{One-point pushforward and the string and dilaton equations}
\label{subsec:one_point_pushforward}

Assume $2g-2+|I|>0$, and consider the forgetful morphism
\[
    \pi:\Ms[g,I\sqcup\{a\}]\longrightarrow\Ms[g,I].
\]
Write $L_i,L_a$ for the cotangent lines on the source, $l_i$ for those on the base, and $\omega_\pi$ for the relative dualizing line bundle.

For a rational function $f(z) \in \Lambda \otimes \QQ(z)$, interpreted as in Subsection~\ref{subsec:rational_function_conventions}, define
\[
    Df(z):=\frac{f(z)-f(1)}{z-1},
    \qquad
    \mathcal H_f:=\pi_*\bigl(f(\omega_\pi)\bigr).
\]

\begin{proposition}[One-point descendant pushforward]
\label{prop:one_point_pushforward}
Let
\[
    f,g_i\in\Lambda\otimes_{\mathbb Q}\mathbb Q(z,q_1,\ldots,q_r)
\]
be rational descendants with regular expansion at $q_i=0$ following the conventions of Subsection~\ref{subsec:rational_function_conventions}. The rational identity holds:
\[
    \pi_*\left(f(L_a)\,\prod_{i\in I}g_i(L_i)\right)
    =\sum_{i\in I}\left(D(fg_i)(l_i)\,\prod_{j\ne i}g_j(l_j)\right)
     \,\, + \,\, \mathcal H_f\,\prod_{i\in I}g_i(l_i).
\]
\end{proposition}

\begin{proof}
From the discussion in Subsection~\ref{subsec:rational_function_conventions}, it suffices to prove the formula for Laurent-polynomial inputs. Multilinearity then reduces the proof to the following monomial formula.

\begin{claim*}
For $d,r_i\in\mathbb Z$, we have
\[
    \pi_*\left(L_a^d\,\prod_{i\in I}L_i^{r_i}\right)
    =\pi_*(\omega_\pi^d)\prod_{i\in I}l_i^{r_i}
    +\sum_{i\in I}D(z^{d+r_i})(l_i)\prod_{j\ne i}l_j^{r_j}.
\]
\end{claim*}

\emph{Proof of the claim}
Let
\[
    D_i\subset\Ms[g,I\sqcup\{a\}]
\]
be the boundary divisor on which the markings $i$ and $a$ lie on a contracted three-pointed rational tail. These divisors are pairwise disjoint, 
and the standard cotangent-line comparison gives
\[
    L_i\simeq\pi^*l_i\otimes\mathcal O(D_i),
    \qquad
    L_a\simeq\omega_\pi\Bigl(\sum_{i\in I}D_i\Bigr).
\]
Writing
\[
    \iota_i:D_i\hookrightarrow\Ms[g,I\sqcup\{a\}],
\]
and identifying $D_i$ with the base, one also has
\[
    \pi\circ\iota_i=\operatorname{id},
    \qquad
    \iota_i^*\omega_\pi\simeq l_i,
    \qquad
    \mathcal O(D_i)|_{D_i}\simeq l_i^{-1}.
\]

Put $m_i=d+r_i$. The preceding line-bundle identities give
\[
    L_a^d\otimes\bigotimes_{i\in I}L_i^{r_i}
    \simeq\pi^*\Bigl(\bigotimes_{i\in I}l_i^{r_i}\Bigr)
    \otimes\omega_\pi^d\Bigl(\sum_{i\in I}m_iD_i\Bigr).
\]

If $E$ is a divisor supported on the other boundary divisors, their disjointness gives the exact sequence
\[
    0\longrightarrow\omega_\pi^d\bigl((k-1)D_i+E\bigr)
    \longrightarrow\omega_\pi^d\bigl(kD_i+E\bigr)
    \longrightarrow R^0(\iota_i)_*l_i^{\,d-k}\longrightarrow0.
\]
Telescoping these sequences yields
\[
    \left[\omega_\pi^d\Bigl(\sum_i m_iD_i\Bigr)\right]
    =[\omega_\pi^d]+\sum_i(\iota_i)_*\left(\sum_{k=1}^{m_i}l_i^{\,d-k}\right).
\]
Here we use the signed finite-sum convention
\[
    \sum_{k=1}^m A_k:=
    \begin{cases}
        A_1+\cdots+A_m,&m>0,\\
        0,&m=0,\\
        -\displaystyle\sum_{k=m+1}^{0}A_k,&m<0.
    \end{cases}
\]

Consequently, the projection formula gives
\[
    \pi_*\left(L_a^d\,\prod_iL_i^{r_i}\right)
    =\pi_*(\omega_\pi^d)\prod_i l_i^{r_i}
    +\sum_i\left(l_i^{r_i}\sum_{k=1}^{m_i}l_i^{d-k}\right)\prod_{j\ne i}l_j^{r_j}.
\]
By the signed finite-sum convention,
\[
    l_i^{r_i}\sum_{k=1}^{m_i}l_i^{d-k}
    =\sum_{k=1}^{m_i}l_i^{m_i-k}=D(z^{m_i})(l_i).
\]
Since $m_i=d+r_i$, substitution proves the claim.
\end{proof}

For the following corollaries, take
\[
    I=\{1,\ldots,n\},
    \qquad
    a=n+1,
\]
and write
\[
    \mathcal H:=R^0\pi_*\omega_\pi
\]
for the Hodge bundle on $\Ms[g,n]$.

\begin{corollary}[String equation {\cite{LeeQuantumK}}]
\label{cor:string_eqn}
\[
\begin{aligned}
    \left\langle\frac{1}{1-q_1L_1},\ldots,\frac{1}{1-q_nL_n},1\right\rangle_{g,n+1}
    &={}\left\langle\frac{1}{1-q_1L_1},\ldots,\frac{1}{1-q_nL_n}\,\middle|\,1-\mathcal H^\vee\right\rangle_{g,n}\\
    &\quad+\left(\sum_{i=1}^n\frac{q_i}{1-q_i}\right)
    \left\langle\frac{1}{1-q_1L_1},\ldots,\frac{1}{1-q_nL_n}\right\rangle_{g,n}.
\end{aligned}
\]
\end{corollary}

\begin{proof}
Put $g_i(z)=(1-q_iz)^{-1}$ and $f(z)=1$. Relative Serre duality gives
\[
    \mathcal H_f = \pi_*f(\omega) = \pi_*\mathcal O_{\Ms[g,n+1]} = 1-\mathcal H^\vee.
\]
Moreover,
\[
    D(g_if)(z)=\frac{g_i(z)-g_i(1)}{z-1}=\frac{q_i}{1-q_i}g_i(z).
\]
Applying Proposition~\ref{prop:one_point_pushforward} coefficientwise gives
\[
    \pi_*\left(\prod_{i=1}^ng_i(L_i)\right)
    =\left(1-\mathcal H^\vee+\sum_{i=1}^n\frac{q_i}{1-q_i}\right)
    \prod_{i=1}^ng_i(l_i).
\]
Taking Euler characteristics on $\Ms[g,n]$ proves the formula.
\end{proof}

We next specialize the pushforward formula to $f(z)=z-1$.

\begin{corollary}[Dilaton equation {\cite{LeeQuantumK}}]
\label{cor:dilaton_eqn}
For rational descendants $g_1,\ldots,g_n$ as in Proposition~\ref{prop:one_point_pushforward}, the following rational identity holds:
\[
\begin{aligned}
    \left\langle g_1(L_1),\ldots,g_n(L_n),L_{n+1}-1\right\rangle_{g,n+1}
    &={}\left\langle g_1(L_1),\ldots,g_n(L_n)\,\middle|\,\mathcal H+\mathcal H^\vee\right\rangle_{g,n}\\
    &\quad+(n-2)\left\langle g_1(L_1),\ldots,g_n(L_n)\right\rangle_{g,n}.
\end{aligned}
\]
\end{corollary}

\begin{proof}
Put $f(z)=z-1$. Relative Serre duality gives
\[
    \mathcal H_f=\mathcal H+\mathcal H^\vee-2.
\]
Moreover, for every $i$,
\[
    D(g_if)(z)=\frac{(z-1)g_i(z)}{z-1}=g_i(z).
\]
Thus each of the $n = |I|$ correction terms in Proposition~\ref{prop:one_point_pushforward} equals $\prod_{j=1}^ng_j(l_j)$, and consequently
\[
    \pi_*\left(\left(\prod_{i=1}^ng_i(L_i)\right)(L_{n+1}-1)\right)
    =\bigl(\mathcal H+\mathcal H^\vee+n-2\bigr)\,\prod_{i=1}^ng_i(l_i).
\]
Taking Euler characteristics on $\Ms[g,n]$ proves the formula.
\end{proof}

\begin{remark}
\label{rem:other_dilaton_insertions}
The insertion $z-1$ is distinguished by two properties: $D\bigl((z-1)g\bigr)=g$, and $\mathcal H_{z-1}$ involves only the Hodge bundle. Other insertions vanishing at $z=1$ do not give a closed equation. For example, take $f(z)=1-z^{-1}$. Relative Serre duality, $\pi_*(E)=-\bigl(\pi_*(E^\vee\,\omega_\pi)\bigr)^\vee$, gives
\[
    \mathcal H_f=1-\mathcal H^\vee+\bigl(\pi_*\omega_\pi^{2}\bigr)^\vee,
    \qquad
    D(fg_i)(z)=z^{-1}g_i(z).
\]
Proposition~\ref{prop:one_point_pushforward} therefore gives
\[
    \pi_*\left(\left(\prod_{i=1}^ng_i(L_i)\right)(1-L_{n+1}^{-1})\right)
    =\Bigl(1-\mathcal H^\vee+\bigl(\pi_*\omega_\pi^{2}\bigr)^\vee\Bigr)\prod_{i=1}^ng_i(l_i)
    +\sum_{i=1}^nl_i^{-1}g_i(l_i)\prod_{j\neq i}g_j(l_j).
\]
Here $\pi_*\omega_\pi^2$ is a new class, and the corrections shift each insertion by $l_i^{-1}$. 
\end{remark}

\section{Main results: Permutation-equivariant string and dilaton equations}
\label{sec:main_results}

This section gives \emph{permutation-equivariant} string and dilaton equations for forgetting several markings simultaneously. We state the results as equivariant pushforward identities and take supertraces to obtain formulas for each fixed cycle type.

We refer the reader to the foundational works of A.~Givental \cite{GiventalPermI,GiventalPermVII} for basic definitions of permutation-equivariant quantum $K$-theory. For the point target, the theory studies the $S_n$-representations carried by the alternating sum of the sheaf cohomologies of tautological classes on $\Ms[g,n]$. Their invariants are recorded through characters.

\subsection{Cycle-type invariants}
\label{subsec:cycle_type_invariants}

We introduce the permutation actions and normalization conventions used throughout the paper.

For a representation \(\rho\) of \(S_n\), each permutation \(\sigma\in S_n\) acts by the linear map \(\rho(\sigma)\). The character of \(\rho\) is the function
\[
\chi_\rho(\sigma):=\operatorname{Tr}\bigl(\rho(\sigma)\bigr),
\qquad \sigma\in S_n.
\]
Conjugate permutations act by conjugate linear maps and therefore have the same trace. Thus \(\chi_\rho(\sigma)\) depends only on the cycle type of \(\sigma\), which is recorded by a partition of \(n\).

Let \(\rho_i\) run over the irreducible representations of \(S_n\) up to isomorphism, and write \(\chi_i\) for the character of \(\rho_i\). Every virtual representation $\rho$ has a unique expression in the representation ring \(\operatorname{Rep}(S_n)\):
\[
\rho=\sum_i m_i[\rho_i],
\qquad m_i\in\mathbb Z.
\]
The multiplicities are recovered from the character by
\[
m_i=\frac1{n!}\sum_{\sigma\in S_n}
\chi_\rho(\sigma)\overline{\chi_i(\sigma)}.
\]

\begin{definition}
    Let $\sigma \in S_n$ have cycle type $\lambda=(1^{\ell_1}2^{\ell_2}\cdots)\vdash n$ 
    and $V$ be a $\sigma$-equivariant perfect complex on $\Ms$. Define 
    \[
        Z_\lambda(V) = Z_\sigma(V) \coloneqq \operatorname{str}_\sigma R\Gamma\bigl(\Ms[g,n];V\bigr)
    =\sum_{j\in\mathbb Z}(-1)^j\operatorname{Tr}\!\left(\sigma\mid H^j\bigl(\Ms[g,n];V\bigr)\right).
\]
This depends only on the equivariant $K$-class of $V$ and extends coefficientwise to the formal insertions of Subsection~\ref{subsec:rational_function_conventions}. This notation is justified by conjugation invariance of the supertrace under simultaneous relabeling of the permutation and the insertion. We use the two notions interchangeably.
\end{definition}

For each $d\geq1$, denote the $d$-cycles of $\sigma_\lambda$ by $\{C_{d,j}\}_{j=1}^{\ell_d}$. Place the same insertion $f_{d,j}(L)$ at every marking belonging to $C_{d,j}$, and set
\[
    V:=\prod_{d\geq1}\prod_{j=1}^{\ell_d}\prod_{a\in C_{d,j}}f_{d,j}(L_a).
\]

\begin{definition}
\label{def:cycle_type_invariant}
For a $\sigma_\lambda$-equivariant class $\Theta$ on $\Ms[g,n]$, define the \emph{cycle-type invariant} 
\[
    \left\langle V\mid\Theta\right\rangle_{g,\lambda}
    :=\frac{Z_\lambda(\Theta\, V)}{\prod_{d\geq1}d^{\ell_d}}.
\]
\end{definition}
We omit $\Theta$ when it is the structure sheaf, and write $\langle f,\ldots,f\rangle_{g,\lambda}$ when every marking carries the same insertion $f(L)$.

For \(\lambda=(1^{\ell_1}2^{\ell_2}\cdots)\), let \(\operatorname{Aut}(\lambda)\) be the group of permutations of its parts that preserve their sizes. Thus
\[
\operatorname{Aut}(\lambda)\cong\prod_{d\geq1}S_{\ell_d},
\qquad
|\operatorname{Aut}(\lambda)|=\prod_{d\geq1}\ell_d!.
\]
\begin{lemma}
\label{lem:cycle_type_averaging}
For the $S_n$-equivariant insertion $\prod_{i=1}^nf(L_i)$, we have
\[
    \chi\!\left([\Ms[g,n]/S_n];\prod_{i=1}^nf(L_i)\right)
    =\sum_{\lambda\vdash n}\frac{1}{|\operatorname{Aut}(\lambda)|}\left\langle f,\ldots,f\right\rangle_{g,\lambda}.
\]
\end{lemma}

\begin{proof}
Put $V=\prod_{i=1}^nf(L_i)$. Taking $S_n$-invariants is given by character averaging:
\[
    \chi\!\left([\Ms[g,n]/S_n];V\right)=\frac{1}{n!}\sum_{\sigma\in S_n}Z_\sigma(V).
\]
The conjugacy class corresponding to $\lambda=(1^{\ell_1}2^{\ell_2}\cdots)$ has cardinality
\[
    \frac{n!}{\prod_{d\geq1}\ell_d! d^{\ell_d}} =\frac{1}{|\operatorname{Aut}(\lambda)| } \frac{n!}{\prod_d d^{\ell_d}}.
\]
The factors $\prod_d d^{\ell_d}$ come from cyclic rotations in each cycle.

Grouping the character sum by cycle type therefore gives
\[
    \frac{1}{n!}\sum_{\sigma\in S_n}Z_\sigma(V)
    =\sum_{\lambda\vdash n}\frac{Z_\lambda(V)}{\prod_{d\geq1}d^{\ell_d}\ell_d!}
    =\sum_{\lambda\vdash n}\frac{1}{|\operatorname{Aut}(\lambda)|}\left\langle f,\ldots,f\right\rangle_{g,\lambda}.
\]
\end{proof}

\begin{example}
\label{ex:cycle_type_22}
Let $\sigma=(12)(34)$, and take $a,b\geq0$. The permutation fixes the cross-ratio and hence acts trivially on $\Ms[0,4]\cong\mathbb P^1$.

On each exchanged pair of markings, the induced cotangent-line identifications are inverse to one another. Consequently, the natural action on $L_1^a\otimes L_2^a\otimes L_3^b\otimes L_4^b$ is trivial. Since $L_i\simeq\mathcal O_{\mathbb P^1}(1)$, we have
\[
    L_1^a\otimes L_2^a\otimes L_3^b\otimes L_4^b\simeq\mathcal O_{\mathbb P^1}(2a+2b),
\]
with trivial $\sigma$-linearization. Its higher cohomology vanishes, so
\[
    \operatorname{str}_\sigma R\Gamma\!\left(\Ms[0,4];L_1^a\otimes L_2^a\otimes L_3^b\otimes L_4^b\right)
    =h^0\!\left(\mathbb P^1,\mathcal O_{\mathbb P^1}(2a+2b)\right)=2a+2b+1.
\]

In the expansion of the tensor insertion, monomial summands whose exponents are not constant along the cycles are permuted without fixed summands and contribute zero to the trace. Therefore
\[
    Z_{(2,2)}\!\left(\prod_{i=1}^4\frac{1}{1-qL_i}\right)
    =\sum_{a,b\geq0}(2a+2b+1)q^{2a+2b}=\frac{1+3q^2}{(1-q^2)^3}.
\]
The corresponding cycle-type invariant is normalized as
\[
    \left\langle\frac{1}{1-qL},\frac{1}{1-qL},\frac{1}{1-qL},\frac{1}{1-qL}\right\rangle_{0,(2,2)}
    =\frac14\frac{1+3q^2}{(1-q^2)^3}.
\]
\end{example}

\subsection{Permutation-equivariant string equation}
\label{subsec:PE_string}

Let $I$ and $J$ be disjoint finite label sets with $2g-2+|I|>0$. Write
\[
    \pi_J:\Ms[g,I\sqcup J]\longrightarrow\Ms[g,I]
\]
for the morphism forgetting $J$. The markings in $J$ carry the unit insertion. For $i\in I$, write $L_i$ and $l_i$ for the cotangent lines on the source and base of $\pi_J$.

For $\mathbf q=(q_i)_{i\in I}$, put
\[
    \mathcal U^{\mathrm{up}}(\mathbf q):=\prod_{i\in I}\frac{1}{1-q_iL_i},
    \qquad
    \mathcal U(\mathbf q):=\prod_{i\in I}\frac{1}{1-q_il_i}.
\]
Let $\mathcal O_i$ denote a copy of the trivial line tagged by $i$. Relabeling the $I$ markings permutes these tagged copies.

For a perfect complex $E$ on $\Ms[g,I]$, $S_J$ acts on the labeled tensor power $[E]^{\otimes J} = \bra{\bigotimes_{a\in J}^{\mathbf L}E}$
by permuting the factors with the usual Koszul signs. 
The same notation denotes the induced tensor-power operation on virtual classes and its extension to generating series.

\begin{theorem}[Permutation-equivariant string equation]
\label{Thm:PE_string}
Let $S_I$ be the permutation group of $I$ and $G\subset S_I$.
We use the same $q_i$ variables for the $G$-orbits
\[
    q_{h(i)}=q_i\qquad(h\in G,\ i\in I).
\]
Let $G\times S_J$ act on the left-hand side below by relabeling the markings of $\Ms[g,I\sqcup J]$, and on the base by relabeling $I$, with $S_J$ acting trivially on the base. Equip $\bigoplus_{i\in I}\mathcal O_i$ with the permutation action induced by $G$ on $I$, and give $\mathcal H$ its natural $G$-equivariant structure. In the $\mathbf q$-adic completion of $K^0_{G\times S_J}(\Ms[g,I])\otimes_{\mathbb Z}\Lambda$, we have
\[
    (\pi_J)_*\mathcal U^{\mathrm{up}}(\mathbf q)
    =\mathcal U(\mathbf q)\,\left(1-\mathcal H^\vee+\sum_{i\in I}\frac{q_i}{1-q_i}\mathcal O_i\right)^{\otimes J}.
\]
\end{theorem}

We give two proofs of the theorem: one Section~\ref{subsec:proof_PE_string} and one in Appendix~\ref{app:weighted_proof}. We now formulate its consequence for fixed cycle types.

The pushforward formula gives a cyclewise string equation by taking the class-valued trace for the forgotten markings and then the equivariant Euler characteristic for the retained markings.

Choose $h\in S_I$ and $\tau\in S_J$ with cycle types
\[
    \lambda_1=(1^{\ell_1}2^{\ell_2}\cdots)\vdash |I|,
    \qquad
    \lambda_2=(1^{m_1}2^{m_2}\cdots)\vdash |J|.
\]
Denote the $d$-cycles of $h$ by $\{C_{d,j}\}_{j=1}^{\ell_d}$. Choose $f_{d,j}(z)\in\Lambda[z,z^{-1}]$, and put
\[
    \mathbf f_I(L):=\prod_{d\geq1}\prod_{j=1}^{\ell_d}\prod_{a\in C_{d,j}}f_{d,j}(L_a).
\]
Define $\mathbf f_I(l)$ analogously on $\Ms[g,I]$. The common insertion $f_{d, j}$ on each cycle $C_{d, j}$ endows these classes with natural $h$-equivariance. 

For $r\geq1$, define an operator on $\Lambda[z,z^{-1}]$ by
\[
    T_r(f)(z):=\frac1r\sum_{w^r=1}w\,\frac{f(z)-f(w)}{z-w}.
\]
In particular, $T_1=D$. For an $h$-equivariant base insertion
$\Theta$, define
\begin{equation}\label{e:1}
    \mathsf A_k\left\langle\mathbf f_I(l)\,\middle|\,\Theta\right\rangle_{g,\lambda_1}
    :=\left\langle\mathbf f_I(l)\,\middle|\,\Theta\,\bigl(1-\Psi^k(\mathcal H^\vee)\bigr)\right\rangle_{g,\lambda_1}
    +\sum_{d\mid k}d\sum_{j=1}^{\ell_d}\left\langle\ldots,T_{k/d}f_{d,j},\ldots\,\middle|\,\Theta\right\rangle_{g,\lambda_1}.
\end{equation}
In the second term, $T_{k/d}f_{d,j}$ replaces the common insertion
at every marking in $C_{d,j}$. These operators act on the labelled
insertion data before evaluating the correlators. They commute,
since divided differences at fixed evaluation points commute and
Hodge multiplication commutes with the cycle replacements.

\begin{corollary}[Cyclewise permutation-equivariant string equation]
\label{cor:cyclewise_PE_string}
With the above notation, let $\nu\in\Lambda$ be the insertion at each
marking in $J$.
Then
\[
    \left\langle\mathbf f_I(L)\,\nu^{\otimes J}\right\rangle_{g,\lambda_1\sqcup\lambda_2}
    =\left[\prod_{\substack{k\geq1\\m_k>0}}\left(\frac{\Psi^k(\nu)}{k}\mathsf A_k\right)^{m_k}\right]
    \left\langle\mathbf f_I(l)\right\rangle_{g,\lambda_1}.
\]
\end{corollary}

Figure~\ref{fig:pe-cycle-matching} illustrates the cycle-replacement term in $\mathsf A_k$ for a retained $d$-cycle and a forgotten $k$-cycle with $(k,d)=(6,2)$. The $d$ choices of starting tag give the multiplicity. For $f(z)=(1-qz)^{-1}$, the trace in the figure shows how the $T_{k/d}$ multiplier enters through $\Psi^d$.

\begin{figure}[htbp]
  \centering
\begin{tikzpicture}[pe/figure]
  \foreach \shift/\phase in {0/1,6.8/2}{
    \begin{scope}[xshift=\shift cm]
      \node at (0,2.8) {$\phi(j_1)=i_{\phase}$};

      \coordinate (u1) at (-1.1,1.4);
      \coordinate (u2) at (1.1,1.4);
      \foreach \a/\x in {1/-2.5,2/-1.5,3/-.5,4/.5,5/1.5,6/2.5}{
        \coordinate (v\a) at (\x,-.9);
      }

      \ifnum\phase=1
        \foreach \a/\b in {1/1,2/2,3/1,4/2,5/1,6/2}{
          \draw[pe/map,shorten >=4mm,shorten <=4mm] (v\a) -- (u\b);
        }
      \else
        \foreach \a/\b in {1/2,2/1,3/2,4/1,5/2,6/1}{
          \draw[pe/map,shorten >=4mm,shorten <=4mm] (v\a) -- (u\b);
        }
      \fi

      \node[fill=white,inner sep=2pt] at (0,.3) {$\phi$};
      \node[pe/cycleold] (i1) at (u1) {$i_1$};
      \node[pe/cycleold] (i2) at (u2) {$i_2$};
      \draw[pe/arrow] (i1) to[bend left=28] node[above=3pt] {$h$} (i2);
      \draw[pe/arrow] (i2) to[bend left=22] (i1);

      \foreach \a in {1,2,3,4,5,6}{
        \node[pe/cyclenew] (j\a) at (v\a) {$j_{\a}$};
      }
      \foreach \a/\b in {1/2,2/3,3/4,4/5,5/6}{
        \draw[pe/arrow] (j\a) -- (j\b);
      }
      \draw[pe/arrow] (j6.south) .. controls (2.5,-1.85) and (-2.5,-1.85)
        .. (j1.south) node[pos=.5,below=3pt] {$\tau$};
    \end{scope}
  }

  \node at (3.4,-2.7) {$
    \phi\circ\tau=h\circ\phi,\qquad
    \#\{\text{compatible assignments }C_k\to C_d\}
    =
    \begin{cases}
      d,&d\mid k,\\
      0,&d\nmid k.
    \end{cases}
  $};

  \node[anchor=north] at (3.4,-3.4) {$\displaystyle
    \operatorname{Tr}_{(h,\tau)}\!\left(
      \left(\frac{q}{1-q}(\mathcal O_{i_1}\oplus\mathcal O_{i_2})\right)^{\otimes 6}
    \right)
    =
    \underbrace{\sum_{b\geq1}q^{6b}}_{\phi(j_1)=i_1}
    +
    \underbrace{\sum_{b\geq1}q^{6b}}_{\phi(j_1)=i_2}
    =
    2\Psi^2\!\underbrace{\left(\frac{q^3}{1-q^3}\right)}_{(T_3f)(z)/f(z)}
  $};
\end{tikzpicture}
  \caption{Compatible assignments for a retained $2$-cycle and a forgotten $6$-cycle. Dashed arrows show the map $\phi$ from new labels to old tags. The relation $\phi\circ\tau=h\circ\phi$ determines each assignment from $\phi(j_1)$. In the trace below the panels, the two choices of starting tag give the factor $2$, and the ratio $6/2=3$ gives the index of $T_3$.} \label{fig:pe-cycle-matching}
\end{figure}

\begin{proof}
By Lemma~\ref{lem:rational_expansion}, it suffices to establish the identity for the insertions
\[
    f_{d,j}(z)=\frac{1}{1-q_{d,j}z},
    \qquad
    q_i=q_{d,j}\quad(i\in C_{d,j}).
\]
Indeed, the resulting cotangent-line expressions have rational representatives. Their expansions at zero and infinity in the parameters recover all Laurent monomials. Additivity of the cyclic trace in each common cycle insertion, 
together with Adams semilinearity in its coefficients, then gives the Laurent-polynomial case.

We compute the left-hand side by applying Theorem~\ref{Thm:PE_string}, taking the $\tau$-trace of the pushforward, and then taking the $h$-equivariant Euler characteristic. The class-valued trace
$
    \operatorname{Tr}_\tau^K[E]:=\sum_{\zeta^{\operatorname{ord}(\tau)}=1}\zeta[E_\zeta],
$
is as defined in Conventions \S \ref{subsec:general_conventions}. 
This definition extends additively to equivariant $K$-classes and coefficientwise to generating series. The $\tau$-trace factors over its disjoint cycles. For a $k$-cycle $c_k$, the corresponding factor is
\[
    \operatorname{Tr}_{c_k}^K\!\left(\left(1-\mathcal H^\vee+\sum_{i\in I}\frac{q_i}{1-q_i}\mathcal O_i\right)^{\otimes k}\right)
    =\Psi^k\!\left(1-\mathcal H^\vee+\sum_{i\in I}\frac{q_i}{1-q_i}\mathcal O_i\right).
\]
This trace retains the $h$-equivariant structure. The Hodge contribution $1-\Psi^k(\mathcal H^\vee)$ remains inside the subsequent Euler characteristic and gives the first term in $\mathsf A_k$.

For the constant tagged representation, its ordinary $h$-trace is
\[
    \operatorname{Tr}_h\!\left(\Psi^k\!\left(\sum_{i\in I}\frac{q_i}{1-q_i}\mathcal O_i\right)\right)
    =\sum_{d\mid k}d\sum_{j=1}^{\ell_d}\frac{q_{d,j}^k}{1-q_{d,j}^k}.
\]
Indeed, the character of the $k$th Adams operation at $h$ is the original character at $h^k$, with the parameters replaced by their $k$th powers. The permutation $h^k$ fixes all $d$ tags in $C_{d,j}$ when $d\mid k$, and otherwise fixes none. The two panels in Figure~\ref{fig:pe-cycle-matching} show the assignments determined by these fixed tags when $d=2$ and $k=6$.

To identify the tagged contribution with the cycle-replacement terms in $\mathsf A_k$, suppose $d\mid k$. Applying $T_{k/d}$ to the resolvent gives
\[
    T_{k/d}f_{d,j}(z)=\frac{q_{d,j}^{k/d}}{1-q_{d,j}^{k/d}}\,f_{d,j}(z).
\]
Replacing the common insertion on $C_{d,j}$ by $T_{k/d}f_{d,j}$ multiplies its cyclic trace by
\[
    \Psi^d\!\left(\frac{q_{d,j}^{k/d}}{1-q_{d,j}^{k/d}}\right)=\frac{q_{d,j}^k}{1-q_{d,j}^k}.
\]
Together with the $d$ fixed tags, this gives the corresponding cycle-replacement term in $\mathsf A_k$.

Finally, each new $k$-cycle contributes $\Psi^k(\nu)$ from the insertion $\nu$ and $1/k$ from the fixed-cycle normalization. Its total contribution is therefore
\[
    \frac{\Psi^k(\nu)}{k}\mathsf A_k.
\]
Multiplying these contributions over the disjoint cycles of $\tau$ proves the formula.
\end{proof}

\subsection{Permutation-equivariant dilaton equation}
\label{subsec:PE_dilaton}

We keep the notation and conventions of the preceding subsection.
For a nonempty finite set $\xi$, let $\mathfrak f_\xi$ be the free Lie algebra over $\mathbb Q$ on generators $x_a$, $a\in \xi$, and let
\[
    \Lie(\xi)\subset\mathfrak f_\xi
\]
be its multilinear component, spanned by the brackets of degree one in every generator. 
A bijection $\alpha:\xi\to \xi'$ relabels the generators and induces an isomorphism $\Lie(\xi)\xrightarrow{\sim}\Lie(\xi')$. In particular, $\Lie(\xi)$ carries its natural $S_\xi$-action. When used in equivariant $K$-theory, $\Lie(\xi)$ is regarded as a constant bundle concentrated in cohomological degree zero.

\begin{remark}
\label{rem:Lie_labels}
Throughout, $\xi$ is a nonempty subset of the set $J$ of forgotten markings; if $J=\{1,\ldots,n\}$, then $\xi\subseteq\{1,\ldots,n\}$. Up to relabeling, $\Lie(\xi)$ depends only on $k=|\xi|$: identifying $\xi$ with $\{1,\ldots,k\}$ gives the classical $S_k$-module $\mathrm{Lie}_k$. We keep $\xi$ as a label set so that $\tau\in S_J$ acts by $\Lie(\xi)\to\Lie(\tau\xi)$.
\end{remark}

\begin{lemma}[A basis of $\Lie(\xi)$]
\label{lem:K_basis}
Fix $a_0\in \xi$ and put $n=|\xi|$. For $n\geq2$, the brackets
\[
    [x_{a_1},[x_{a_2},\ldots,[x_{a_{n-1}},x_{a_0}]\ldots]],
\]
indexed by all orderings $(a_1,\ldots,a_{n-1})$ of $\xi\setminus\{a_0\}$, form a basis of $\Lie(\xi)$. For $n=1$, the basis consists of $x_{a_0}$. In particular,
\[
    \dim\Lie(\xi)=(|\xi|-1)!.
\]
\end{lemma}

\begin{proof}
The case $n=1$ is immediate. For spanning, consider a bracket monomial and write it as $[u,v]$. By antisymmetry, we may assume that $x_{a_0}$ occurs in $v$. The Jacobi identity, in the form
\[
    [[u_1,u_2],v]=[u_1,[u_2,v]]-[u_2,[u_1,v]],
\]
repeatedly replaces a composite left argument by successive bracketings with its individual generators. Applying induction also to $v$ expresses the original monomial as a linear combination of the displayed brackets.

For independence, map the free Lie algebra to the tensor algebra on the same generators, with bracket $[u,v]=uv-vu$. The expansion of each displayed bracket contains exactly one associative word ending in $x_{a_0}$, namely
\[
    x_{a_1}\cdots x_{a_{n-1}}x_{a_0},
\]
with coefficient one. These words are distinct for different orderings, so the displayed brackets are linearly independent.
\end{proof}

\begin{example}
\label{ex:K_small_cases}
For a singleton, $\Lie(\{a\})=\mathbb Q \cdot x_a$.
For two labels, $\Lie(\{a,b\})=\mathbb Q\cdot[x_a,x_b]$, on which the transposition acts by $-1$ by antisymmetry of the bracket. Thus $\Lie(\{a,b\})$ is the sign representation.
\end{example}

Let $\operatorname{Part}(J)$ denote the set of set partitions of $J$. In a sum indexed by $\operatorname{Part}(J)$, a permutation $\tau\in S_J$ sends the summand indexed by $\mathcal P$ to that indexed by $\tau\mathcal P$, using the induced maps $\Lie(\xi)\to\Lie(\tau \xi)$. Permutations of tensor factors use the usual derived symmetry. For $J=\varnothing$, the empty partition contributes the tensor unit.

For disjoint nonempty sets $A$ and $B$, the Lie bracket adds the degrees in the generators. Its restriction to $\Lie(A)\times\Lie(B)$ is bilinear and therefore induces the linear map
\[
    \Lie(A)\otimes\Lie(B)\longrightarrow\Lie(A\sqcup B),
    \qquad u\otimes v\longmapsto[u,v].
\]
This map commutes with relabeling.

\begin{theorem}[Permutation-equivariant dilaton equation]
\label{Thm:PE_dilaton}
Let $G\subset S_I$, and let $f_I(L)=\prod_{i\in I}f_i(L_i)$ be the $G$-equivariant descendant insertion. In $K^0_{G\times S_J}(\Ms[g,I])\otimes_{\mathbb Z}\Lambda$, we have
\[
    (\pi_J)_*\left(f_I(L)\,\prod_{a\in J}(L_a-1)\right)
    =f_I(l)\,\sum_{\mathcal P\in\operatorname{Part}(J)}\prod_{\xi\in\mathcal P}
    \left(\left(\mathcal H+\mathcal H^\vee-2+\sum_{i\in I}\mathcal O_i\right)\,\Lie(\xi)\right).
\]
Here $\mathcal H$ has its natural $G$-equivariant structure, and $\bigoplus_{i\in I}\mathcal O_i$ is the trivial bundle whose summands are permuted by $G$ according to its action on $I$. Following Subsection~\ref{subsec:general_conventions}, $\prod_{a\in J}(L_a-1)$ denotes the $S_J$-equivariant class of $\bigotimes^{\mathbf L}_{a\in J}(L_a\oplus\OO[1])$, with Koszul signs.
\end{theorem}

\begin{remark}[Ordinary specialization]
The theorem is an equality of $K$-classes, not an assertion of a splitting of the derived pushforward. Write
\[
    (A)_0:=1,\qquad (A)_m:=\prod_{j=0}^{m-1}(A+j)
\]
for the rising Pochhammer symbol. The cycle decomposition of permutations gives the polynomial identity
\[
    \sum_{\mathcal P\in\operatorname{Part}(J)}A^{|\mathcal P|}\prod_{\xi\in\mathcal P}(|\xi|-1)!=(A)_{|J|}.
\]
Since $\dim\Lie(\xi)=(|\xi|-1)!$, forgetting the $S_J$-action therefore gives, in $K^0_G(\Ms[g,I])\otimes_{\mathbb Z}\Lambda$,
\[
    (\pi_J)_*\left(f_I(L)\,\prod_{a\in J}(L_a-1)\right)
    =f_I(l)\,\left(\mathcal H+\mathcal H^\vee-2+\sum_{i\in I}\mathcal O_i\right)_{|J|}.
\]
The tagged sum retains the permutation action of $G$. After also forgetting the $G$-action, this becomes
\[
    (\pi_J)_*\left(f_I(L)\,\prod_{a\in J}(L_a-1)\right)
    =f_I(l)\,\bigl(\mathcal H+\mathcal H^\vee-2+|I|\bigr)_{|J|}.
\]
This is precisely the result of iterating the ordinary one-point dilaton equation (Corollary~\ref{cor:dilaton_eqn}): the Hodge bundle pulls back under the forgetful maps, and the successive multipliers differ by one. Forgetting an action should not be confused with taking its invariant part.
\end{remark}

For a class $F$ in equivariant $K$-theory with coefficients in $\Lambda$, put
\[
    \mathfrak m_r(F):=\frac1r\sum_{d\mid r}\mu(r/d)\Psi^d(F),
\]
where $\mu$ is the number-theoretic M\"obius function.

Since $S_J$ acts trivially on the base, the class-valued traces at all $\tau\in S_J$ determine the equivariant $K$-class with coefficients in $\Lambda$. The following Corollary~\ref{cor:PE_dilaton_character} is therefore an equivalent character form of Theorem~\ref{Thm:PE_dilaton}.

Let $p_1,p_2,\ldots$ be the power-sum generators of the algebra of symmetric functions over $\mathbb Q$. We regard them as independent formal variables, with $\deg p_r=r$.

For $\sigma\in S_N$ and $E\in K^0_{G\times S_N}(\Ms[g,I])\otimes_{\mathbb Z}\Lambda$, with $S_N$ acting trivially on the base, recall the class-valued trace $\operatorname{Tr}_\sigma^K(E)$ of Subsection~\ref{subsec:general_conventions}. It lies in $K^0_G(\Ms[g,I])\otimes_{\mathbb Z}\Lambda$, since symmetric-group characters are rational.

The Frobenius characteristic is defined by
\[
    \operatorname{ch}_{S_N}(E):=\sum_{\lambda=(1^{m_1}2^{m_2}\cdots)\vdash N}\frac{\operatorname{Tr}_{\sigma_\lambda}^K(E)}{\prod_{k\geq1}k^{m_k}m_k!}\prod_{k\geq1}p_k^{m_k},
\]
where $\sigma_\lambda$ represents the cycle type $\lambda$. This is the average over $S_N$ grouped by cycle type, since there are $N!/\prod_k k^{m_k}m_k!$ permutations of type $\lambda$. Thus
\[
    \operatorname{ch}_{S_N}(E)\in\left(K^0_G(\Ms[g,I])\otimes_{\mathbb Z}\Lambda\right)[p_1,p_2,\ldots],
\]
and it is homogeneous of weighted degree $N$.

\begin{corollary}[Character form of the dilaton equation]
\label{cor:PE_dilaton_character}
Let $\tau\in S_J$ have cycle type $\lambda_2=(1^{m_1}2^{m_2}\cdots)$. Then
\[ \operatorname{Tr}_\tau^K\!\left((\pi_J)_*\left(f_I(L)\,\prod_{a\in J}(L_a-1)\right)\right) = f_I(l)\,\prod_{k\geq1}k^{m_k}\left(\mathfrak m_k\!\left(\mathcal H+\mathcal H^\vee-2+\sum_{i\in I}\mathcal O_i\right)\right)_{m_k}.
\]
\end{corollary}

\begin{proof}
For the character calculation, put
\[
    F=\mathcal H+\mathcal H^\vee-2+\sum_{i\in I}\mathcal O_i.
\]
For each $N$, choose a set $J_N$ of $N$ new labels and identify $S_{J_N}$ with $S_N$. The standard character formula for $\Lie(\xi)$ \cite[Section~8.2]{Reutenauer} and the exponential formula for set partitions give
\[
    \sum_{N\geq0}\operatorname{ch}_{S_N}\!\left(\sum_{\mathcal P\in\operatorname{Part}(J_N)}
    \prod_{\xi\in\mathcal P}\bigl(F\,\Lie(\xi)\bigr)\right)
    =\prod_{r\geq1}(1-p_r)^{-\mathfrak m_r(F)}.
\]
All series are understood in the weighted-degree completion, where
\[
    (1-p)^{-A}:=\sum_{m\geq0}\frac{(A)_m}{m!}p^m.
\]
The coefficient of $\prod_kp_k^{m_k}$ on the right is
\[
    \prod_{k\geq1}\frac{\bigl(\mathfrak m_k(F)\bigr)_{m_k}}{m_k!}.
\]
By the definition of the Frobenius characteristic, the corresponding coefficient on the left is the $\tau$-trace of the partition sum divided by $\prod_k k^{m_k}m_k!$. Comparing coefficients therefore gives this trace as
\[
    \prod_{k\geq1}k^{m_k}\bigl(\mathfrak m_k(F)\bigr)_{m_k}.
\]
Theorem~\ref{Thm:PE_dilaton}, with the factor $f_I(l)$ retained outside the partition sum, now proves the formula.
\end{proof}

\begin{corollary}[Dilaton equation for cycle-type invariants]
\label{cor:cyclewise_PE_dilaton}
Let $h\in G$ and $\tau\in S_J$ have cycle types
\[
    \lambda_1=(1^{\ell_1}2^{\ell_2}\cdots),
    \qquad
    \lambda_2=(1^{m_1}2^{m_2}\cdots),
\]
respectively. For a primary coefficient $\nu\in\Lambda$, we have
\[
    \left\langle\mathbf f_I(L)\,(\nu(L-1))^{\otimes J}\right\rangle_{g,\lambda_1\sqcup\lambda_2}
    =\left\langle\mathbf f_I(l)\,\Bigg|\,
    \prod_{k\geq1}\left((\Psi^k\nu)^{m_k}
    \left(\mathfrak m_k(\mathcal H+\mathcal H^\vee-2)+\ell_k\right)_{m_k}\right)\right\rangle_{g,\lambda_1}.
\]
\end{corollary}

\begin{proof}
By compatibility of equivariant Euler characteristics with proper
pushforward, we compute the left-hand side by taking the $\tau$-trace
of the pushforward and then the $h$-supertrace of cohomology on the base.
Corollary~\ref{cor:PE_dilaton_character} gives the Pochhammer factors
for the dilaton insertions. The common factor $\nu$ at the forgotten
markings contributes
\[
    \operatorname{Tr}_\tau^K(\nu^{\otimes J})
    =\prod_{k\geq1}\bigl(\Psi^k(\nu)\bigr)^{m_k}.
\]

To evaluate the tagged contribution in each Pochhammer factor, recall
that the character of the $d$th Adams operation at $h$ is the original
character at $h^d$. Thus
\[
    \operatorname{Tr}_h\!\left(\mathfrak m_k\!\left(\sum_{i\in I}\mathcal O_i\right)\right)
    =\frac1k\sum_{d\mid k}\mu(k/d)\operatorname{Tr}_{h^d}\!\left(\sum_{i\in I}\mathcal O_i\right)
    =\frac1k\sum_{d\mid k}\mu(k/d)\sum_{a\mid d}a\,\ell_a=\ell_k.
\]
Indeed, $h^d$ fixes all $a$ tags in a retained $a$-cycle exactly when
$a\mid d$, and the last equality is M\"obius inversion.

By additivity of $\mathfrak m_k$, the tagged term is added to the Hodge
term in each Pochhammer factor. Tensoring with a constant representation
multiplies the $h$-supertrace by its character, so taking the
$h$-supertrace replaces the tagged term by $\ell_k$ and leaves the
Hodge classes inside the Euler characteristic.

Finally, the fixed-cycle normalization divides by
$\prod_{k\geq1}k^{\ell_k+m_k}$. The factors $k^{m_k}$ in
Corollary~\ref{cor:PE_dilaton_character} cancel the normalization
for the forgotten cycles, leaving $\prod_{k\geq1}k^{\ell_k}$
in the denominator, as required for $\lambda_1$.
\end{proof}

\section{Proofs of string and dilaton equations via boundary decomposition}
\label{sec:boundary_decomposition}

We prove the two equivariant pushforward identities using induction over subsets while retaining the full permutation action. We establish the common geometric statements first and then give the string and dilaton proofs separately.

Assume $2g-2+|I|>0$, and let
\[
    \pi_J:\Ms[g,I\sqcup J]\longrightarrow\Ms[g,I],
    \qquad
    \pi:\mathcal C_{g,I}\longrightarrow\Ms[g,I]
\]
be the forgetful morphism and the universal curve. For each $a\in J$, write
\[
    \pi_{J\setminus\{a\}}:\Ms[g,I\sqcup J]\longrightarrow\Ms[g,I\sqcup\{a\}]\cong\mathcal C_{g,I}
\]
for the morphism forgetting all new markings except $a$. Thus
\[
    \pi\circ\pi_{J\setminus\{a\}}=\pi_J.
\]
Subscripts on forgetful morphisms indicate the labels being forgotten. Relabeling $J$ permutes these maps, or equivalently the copies of the universal curve indexed by $J$.

\begin{lemma}[The structure-sheaf term]
\label{lem:core}
There is a canonical $S_J$-equivariant isomorphism in $D^b_{\mathrm{coh}}(\Ms[g,I])$:
\[
    R(\pi_J)_*\OO\simeq\left(R\pi_*\OO_{\mathcal C_{g,I}}\right)^{\otimes^{\mathbf L}J}.
\]
\end{lemma}

\begin{proof}
For each $j\in J$, decompose $\pi_J$ as
\[
    \Ms[g,I\sqcup J]\xrightarrow{\pi_{J\setminus\{j\}}}\mathcal C_{g,I}\xrightarrow{\pi}\Ms[g,I].
\]
Applying $R\pi_*$ to the unit of the derived adjunction
\[
    \OO_{\mathcal C_{g,I}}\longrightarrow R(\pi_{J\setminus\{j\}})_*\OO_{\Ms[g,I\sqcup J]}
\]
gives a canonical map
\[
    R\pi_*\OO_{\mathcal C_{g,I}}\longrightarrow R(\pi_J)_*\OO_{\Ms[g,I\sqcup J]}.
\]
Taking these maps for all $j\in J$ and then applying the derived cup product gives a canonical map
\[
    \left(R\pi_*\OO_{\mathcal C_{g,I}}\right)^{\otimes^{\mathbf L}J}\longrightarrow R(\pi_J)_*\OO_{\Ms[g,I\sqcup J]}.
\]
Its construction is compatible with relabeling, so it is $S_J$-equivariant. We prove that it is an isomorphism by induction on $|J|$. The case $J=\varnothing$ is immediate.

Choose $j\in J$, put $J'=J\setminus\{j\}$, and consider the diagram
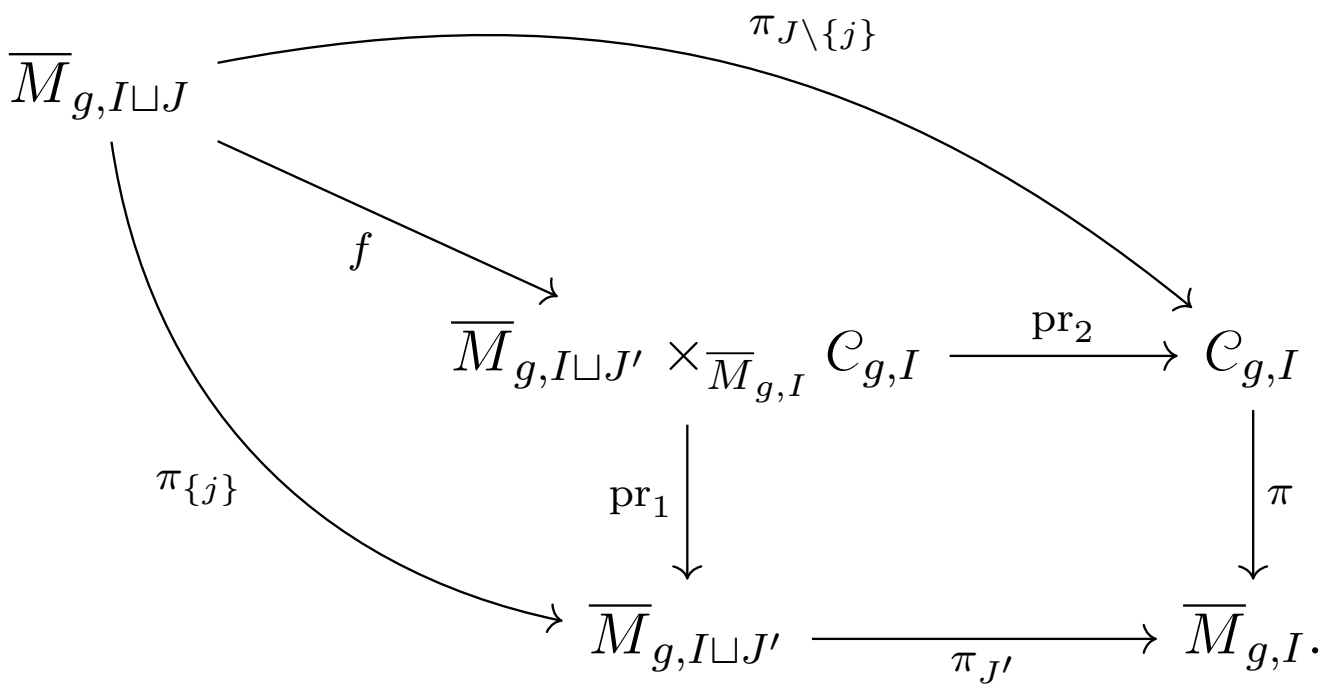
\[
\begin{tikzcd}[column sep=large, row sep=large]
\Ms[g,I\sqcup J]
\arrow[rrd, bend left=25, "\pi_{J\setminus\{j\}}"]
\arrow[rd, "f"']
\arrow[rdd, bend right=35, "\pi_{\{j\}}"']
& & \\
&
\Ms[g,I\sqcup J']\times_{\Ms[g,I]}\mathcal C_{g,I}
\arrow[r, "\mathrm{pr}_2"]
\arrow[d, "\mathrm{pr}_1"']
&
\mathcal C_{g,I}
\arrow[d, "\pi"]
\\
&
\Ms[g,I\sqcup J']
\arrow[r, "\pi_{J'}"']
&
\Ms[g,I].
\end{tikzcd}
\]
Here $\pi_{\{j\}}$ is the universal curve over $\Ms[g,I\sqcup J']$, and $f$ is induced by $\pi_{\{j\}}$ and $\pi_{J\setminus\{j\}}$.

The map $f$ is proper and birational. Its target has rational singularities: \'etale locally near a node, its equation, up to smooth factors, is
\[
    xy=t_1\cdots t_s,
\]
because stabilization multiplies the smoothing parameters along the contracted chain. Here $t_1,\ldots,t_s$ are independent smoothing parameters for the nodes along that chain. These are normal toric singularities and hence have rational singularities in characteristic zero. Since the source is smooth, the canonical map
\[
    \OO_{\Ms[g,I\sqcup J']\times_{\Ms[g,I]}\mathcal C_{g,I}}\longrightarrow Rf_*\OO_{\Ms[g,I\sqcup J]}
\]
is an isomorphism.

Flat base change and this isomorphism give
\begin{equation}\label{eq:core-base-change}
    L\pi_{J'}^*R\pi_*\OO_{\mathcal C_{g,I}}
    \simeq R(\mathrm{pr}_1)_*\OO_{\Ms[g,I\sqcup J']\times_{\Ms[g,I]}\mathcal C_{g,I}}
    \simeq R(\pi_{\{j\}})_*\OO_{\Ms[g,I\sqcup J]}.
\end{equation}
Therefore, by the projection formula,
\[
\begin{aligned}
    R(\pi_J)_*\OO_{\Ms[g,I\sqcup J]}
    &\simeq R(\pi_{J'})_*R(\pi_{\{j\}})_*\OO_{\Ms[g,I\sqcup J]}
    \simeq R(\pi_{J'})_*\left(L\pi_{J'}^*R\pi_*\OO_{\mathcal C_{g,I}}\right)\\
    &\simeq R\pi_*\OO_{\mathcal C_{g,I}}\otimes^{\mathbf L}R(\pi_{J'})_*\OO_{\Ms[g,I\sqcup J']}
    \simeq\left(R\pi_*\OO_{\mathcal C_{g,I}}\right)^{\otimes^{\mathbf L}J},
\end{aligned}
\]
where the last isomorphism follows from the induction hypothesis. These identifications agree with the canonical cup-product map constructed above, because each of them is induced by adjunction units, and these are the units used to define that map. Thus the canonical $S_J$-equivariant comparison is an isomorphism.
\end{proof}

The same argument, together with the projection formula, gives the following corollary.

\begin{corollary}
\label{cor:universal-curve-insertions}
For perfect complexes $\mathcal E_a$ on $\mathcal C_{g,I}$, there is a natural isomorphism
\[
    R(\pi_J)_*\left(\bigotimes_{a\in J}^{\mathbf L}L\pi_{J\setminus\{a\}}^*\mathcal E_a\right)
    \simeq\bigotimes_{a\in J}^{\mathbf L}R\pi_*\mathcal E_a.
\]
It is compatible with simultaneous relabeling of the markings and the inputs. In particular, for identical inputs, it is $S_J$-equivariant.
\end{corollary}

\begin{proof}
As in the proof of Lemma~\ref{lem:core}, adjunction and the derived cup product define a natural comparison from the right-hand side to the left-hand side, compatible with simultaneous relabeling. We prove that it is an isomorphism by induction on $|J|$. The empty case is immediate.

Choose $j\in J$ and put $J'=J\setminus\{j\}$. Use the morphism $f$ and the projections from the diagram in the preceding proof. Since $Rf_*\OO\simeq\OO$, the projection formula and derived base change give
\[
    R(\pi_{\{j\}})_*L\pi_{J\setminus\{j\}}^*\mathcal E_j
    \simeq R(\mathrm{pr}_1)_*Rf_*Lf^*L\mathrm{pr}_2^*\mathcal E_j
    \simeq R(\mathrm{pr}_1)_*L\mathrm{pr}_2^*\mathcal E_j
    \simeq L\pi_{J'}^*R\pi_*\mathcal E_j.
\]
For $a\in J'$, we have
\[
    \pi_{J\setminus\{a\}}=\pi_{J'\setminus\{a\}}\circ\pi_{\{j\}}.
\]
The remaining insertions therefore pull back from $\Ms[g,I\sqcup J']$. Applying the projection formula to $\pi_{\{j\}}$ and then to $\pi_{J'}$ yields
\[
    R(\pi_J)_*\left(\bigotimes_{a\in J}^{\mathbf L}L\pi_{J\setminus\{a\}}^*\mathcal E_a\right)
    \simeq R(\pi_{J'})_*\left(\bigotimes_{a\in J'}^{\mathbf L}L\pi_{J'\setminus\{a\}}^*\mathcal E_a\right)
    \otimes^{\mathbf L}R\pi_*\mathcal E_j
    \simeq\bigotimes_{a\in J}^{\mathbf L}R\pi_*\mathcal E_a,
\]
where the last step is the induction hypothesis. These identifications agree with the natural comparison constructed above, proving the statement.
\end{proof}

For a virtual representation \(V\) of a finite group, define the rational function
\[
\operatorname{Sym}_q(V):=\frac{1}{\lambda_{-q}(V)},
\]
where \(\lambda_{-q}\) is the total exterior-power operation evaluated at \(-q\). For a finite-dimensional representation \(V\), 
the exterior-power formula and the expansion at \(q=0\) are
\[
\lambda_{-q}(V)=\sum_{a=0}^{\dim V}(-q)^a[\textstyle\bigwedge^a V],
\qquad
\operatorname{Sym}_q(V)=\sum_{m\geq0}q^m[\operatorname{Sym}^m(V)].
\]
For $|B|\geq2$, let $S_B$ permute the markings in $B$ and fix $i$.
Its standard representation $\operatorname{Std}_B$ is given by
\[
    \operatorname{Std}_B=\ker\!\left(\mathbb C^B\xrightarrow{\sum}\mathbb C\right),
    \qquad
    \mathbb C^B=\mathbb C\cdot(1,\ldots,1)\oplus\operatorname{Std}_B.
\]
In the formulas below, $p$ denotes the structure morphism to a point.

\begin{lemma}
\label{lem:cotangent_cohomology}
In $R(S_B)\otimes_{\mathbb Z}\mathbb Q(q)$, we have
\[
    p_*\!\left(\frac{1}{1-qL_i}\right)=\operatorname{Sym}_q(\operatorname{Std}_B),
    \qquad p:\Ms[0,B\sqcup\{i\}]\longrightarrow\mathrm{pt}.
\]
\end{lemma}

\begin{proof}
Kapranov's morphism \cite{Kapranov}
\[
    \kappa:\Ms[0,B\sqcup\{i\}]\longrightarrow\mathbb P\bigl(H^0(L_i)^\vee\bigr)\cong\mathbb P^{|B|-2}
\]
is a succession of blowups along smooth centers, with $L_i\simeq\kappa^*\mathcal O(1)$ and $R\kappa_*\mathcal O\simeq\mathcal O$.

To identify the linearization, a residue vector $(u_b)_{b\in B}$ with $\sum_bu_b=0$ determines the unique dualizing differential with prescribed residues $u_b$ and at most simple poles at the markings in $B$. Evaluation at $i$ gives a section of $L_i$. These sections identify $H^0(L_i)$ with $\operatorname{Std}_B$, equivariantly.

The projection formula therefore gives, for every $m\in\mathbb Z$,
\[
    R\Gamma\!\left(\Ms[0,B\sqcup\{i\}];L_i^m\right)
    \simeq R\Gamma\!\left(\mathbb P^{|B|-2};\mathcal O(m)\right),
\]
with the induced $S_B$-action. For $m\geq0$, the right-hand side is $\operatorname{Sym}^m(\operatorname{Std}_B)$ in degree zero. Summing at $q=0$ and applying Lemma~\ref{lem:rational_expansion} proves the rational identity.
\end{proof}

\begin{remark}
\label{rem:cotangent_cohomology_specializations}
For $B\ne\varnothing$, applying the lemma to $B\sqcup\{*\}$ and restricting to $S_B$ gives the two-fixed-marking specialization of the calculation in \cite{GiventalPermI}, since
\[
    \operatorname{Std}_{B\sqcup\{*\}}\big|_{S_B}\simeq\mathbb C^B.
\]
Thus, with $i,*$ fixed,
\[
    p_*\!\left(\frac{1}{1-qL_i}\right)=\operatorname{Sym}_q(\mathbb C^B),
    \qquad p:\Ms[0,B\sqcup\{i,*\}]\longrightarrow\mathrm{pt}.
\]

For $|B|\geq2$, put $r=|B|-1$. The same projective-space calculation gives
\[
    \left[R\Gamma\!\left(\Ms[0,B\sqcup\{i\}];L_i^m\right)\right]
    =\begin{cases}
        \operatorname{Sym}^m(\operatorname{Std}_B),&m\geq0,\\[2mm]
        0,&-r<m<0,\\[2mm]
        (-1)^{r-1}\operatorname{sgn}_B\,\operatorname{Sym}^{-m-r}(\operatorname{Std}_B),&m\leq-r.
    \end{cases}
\]
Cohomology is concentrated in degree zero in the first range and in degree $r-1$ in the last range; it vanishes in the intermediate range. The last case follows from equivariant Serre duality and $\det(\operatorname{Std}_B)\simeq\operatorname{sgn}_B$.
\end{remark}

\subsection{Proof of Theorem \ref{Thm:PE_string}, the string equation}
\label{subsec:proof_PE_string}

Let $B$ be a nonempty finite set disjoint from $\{i,*\}$. Let
\[
    D^B_{i,S}\subset\Ms[0,B\sqcup\{i,*\}],
    \qquad \varnothing\neq S\subsetneq B,
\]
be the boundary divisor corresponding to the partition
\[
    \{i\}\sqcup S\;\big|\;\{*\}\sqcup(B\setminus S),
\]
and set
\[
    \Delta_B:=\sum_{\varnothing\neq S\subsetneq B}D^B_{i,S}.
\]
Thus this is the boundary on which the two distinguished markings lie on different components. Define
\[
    P_q(B):=\sum_{n\geq1}q^n
    \left[R\Gamma\!\left(\Ms[0,B\sqcup\{i,*\}];L_i^n\otimes\mathcal O(-\Delta_B)\right)\right]
    \in R(S_B)[[q]],
\]
and set $P_q(\varnothing):=1$.

\begin{lemma}
\label{lem:tail_boundary_cohomology}
We have
\[
    P_q(B)=\left(\bigoplus_{a\geq1}q^a\CC\right)^{\otimes B}
\]
in $R(S_B)[[q]]$, where the right-hand side carries the natural $S_B$-action permuting the factors.
\end{lemma}

\begin{proof}
For every $n\geq1$, the divisor exact sequence
\[
    0\longrightarrow L_i^n\otimes\mathcal O(-\Delta_B)
    \longrightarrow L_i^n
    \longrightarrow L_i^n|_{\Delta_B}
    \longrightarrow0
\]
gives
\[
    P_q(B)
    =\sum_{n\geq1}q^n\left[R\Gamma\!\left(\Ms[0,B\sqcup\{i,*\}];L_i^n\right)\right]
    -\sum_{n\geq1}q^n\left[R\Gamma\!\left(\Delta_B;L_i^n|_{\Delta_B}\right)\right].
\]
We compute the boundary contribution by inclusion--exclusion, using an $S_B$-equivariant filtration.

Put
\[
    U_r:=\bigcup_{\substack{\varnothing\neq S\subsetneq B\\|S|\leq r}}D^B_{i,S},
    \qquad 0\leq r\leq|B|-1.
\]
Thus
\[
    U_0=\varnothing,
    \qquad U_1\subseteq U_2\subseteq\cdots\subseteq U_{|B|-1}=\Delta_B.
\]
By the standard intersection rule for boundary divisors, the divisors added at each step are pairwise disjoint. The filtration is $S_B$-equivariant because permutations preserve subset cardinality. The union exact sequence therefore gives
\[
    0\longrightarrow
    \bigoplus_{\substack{S\subsetneq B\\|S|=r}}
    \mathcal O_{D^B_{i,S}}\bigl(-U_{r-1}|_{D^B_{i,S}}\bigr)
    \longrightarrow\mathcal O_{U_r}
    \longrightarrow\mathcal O_{U_{r-1}}
    \longrightarrow0.
\]
Here sheaves on closed strata are viewed as sheaves on the ambient moduli space by their closed immersions. The kernel consists of sections on the new divisors that vanish along their intersections with the preceding union.

Tensoring these sequences by $L_i^n$ and taking cohomology gives additive identities of $K$-classes. Summing over $r$, the intermediate terms telescope. Since $U_0=\varnothing$, we obtain the explicit filtration formula
\[
    \left[R\Gamma\!\left(\Delta_B;L_i^n|_{\Delta_B}\right)\right]
    =\sum_{r=1}^{|B|-1}\sum_{\substack{S\subsetneq B\\|S|=r}}
    \left[R\Gamma\!\left(
        D^B_{i,S};L_i^n|_{D^B_{i,S}}\otimes
        \mathcal O_{D^B_{i,S}}\bigl(-U_{r-1}|_{D^B_{i,S}}\bigr)
    \right)\right].
\]
All subset sums carry the natural action relabeling their summands.

For $|S|=r$, the gluing identification is
\[
    D^B_{i,S}\cong
    \Ms[0,S\sqcup\{i,\bullet\}]
    \times\Ms[0,(B\setminus S)\sqcup\{*,\circ\}],
\]
where $\bullet,\circ$ label the two branches of the node. Both $L_i$ and the restricted divisor $U_{r-1}|_{D^B_{i,S}}$ come from the first factor, where the latter is the separating boundary $\Delta_S$ with $\bullet$ replacing $*$. Relabeling $\bullet$ as $*$, the K\"unneth formula gives
\[
\begin{aligned}
    &\left[R\Gamma\!\left(
        D^B_{i,S};L_i^n|_{D^B_{i,S}}\otimes
        \mathcal O_{D^B_{i,S}}\bigl(-U_{r-1}|_{D^B_{i,S}}\bigr)
    \right)\right]\\
    &\quad=
    \left[R\Gamma\!\left(
        \Ms[0,S\sqcup\{i,*\}];L_i^n\otimes\mathcal O(-\Delta_S)
    \right)\right]
    \,
    \left[R\Gamma\!\left(
        \Ms[0,(B\setminus S)\sqcup\{*,\circ\}];\mathcal O
    \right)\right]\\
    &\quad=
    \left[R\Gamma\!\left(
        \Ms[0,S\sqcup\{i,*\}];L_i^n\otimes\mathcal O(-\Delta_S)
    \right)\right].
\end{aligned}
\]
The second equality follows from the constant coefficient in Remark~\ref{rem:cotangent_cohomology_specializations}: the second factor contributes $\mathbb C$ in degree zero, with trivial permutation action. The equality is $S_S\times S_{B\setminus S}$-equivariant, with $S_{B\setminus S}$ acting trivially on the final expression.

Applying Remark~\ref{rem:cotangent_cohomology_specializations} to the ambient moduli space also gives
\[
    \sum_{n\geq1}q^n
    \left[R\Gamma\!\left(\Ms[0,B\sqcup\{i,*\}];L_i^n\right)\right]
    =\operatorname{Sym}_q(\mathbb C^B)-1.
\]
Substituting these identities into the initial divisor formula yields the recursion
\[
    P_q(B)=\operatorname{Sym}_q(\mathbb C^B)-\sum_{S\subsetneq B}P_q(S),
    \qquad P_q(\varnothing)=1.
\]

Finally, splitting each labelled symmetric-algebra factor into its degree-zero and positive-degree parts gives the equivariant graded identity
\[
    \operatorname{Sym}_q(\mathbb C^B)
    =\left(\mathbb C\oplus\bigoplus_{a\geq1}q^a\mathbb C\right)^{\otimes B}
    =\bigoplus_{S\subseteq B}\left(\bigoplus_{a\geq1}q^a\mathbb C\right)^{\otimes S}.
\]
The subset $S$ records precisely the factors of positive degree, and the empty subset contributes the tensor unit. The proposed expression therefore satisfies the same subset recursion and empty-set initial condition. Induction on $|B|$ proves
\[
    P_q(B)=\left(\bigoplus_{a\geq1}q^a\mathbb C\right)^{\otimes B}.
\]
\end{proof}

\begin{proof}[Proof of Theorem~\ref{Thm:PE_string}]
We work coefficientwise in the $\mathbf q$-adic completion, as in Subsection~\ref{subsec:rational_function_conventions}.

Let $D_{i,S}$ be the rational-tail divisor containing the old marking $i$, no other old marking, and precisely the new markings in $\varnothing\ne S\subseteq J$. Set
\[
    D_i:=\sum_{\varnothing\ne S\subseteq J}D_{i,S}.
\]
Cotangent comparison gives
\[
    L_i\simeq\pi_J^*l_i\otimes\OO(D_i).
\]
The divisor exact sequence then gives the $K$-class equality
\[
    L_i-\pi_J^*l_i=L_i\,[\OO_{D_i}].
\]
Hence
\[
    \frac{1-q_i\pi_J^*l_i}{1-q_iL_i}
    =1+\sum_{n\geq1}q_i^nL_i^n\,[\OO_{D_i}].
\]

Apply the preceding boundary filtration to each $D_i$, adding divisors in increasing order of subset cardinality. On the divisor indexed by a nonempty subset $B_i\subseteq J$, the intersection with the preceding union is the separating boundary $\Delta_{B_i}$ on the rational-tail factor. Thus its contribution has tail insertion
\[
    L_i^n\otimes\OO(-\Delta_{B_i}),
\]
with the structure sheaf on the core factor. Divisors corresponding to distinct old markings intersect only when their new label sets are disjoint, and these intersections are transverse. Multiplying the filtered identities therefore gives contributions indexed by decompositions
\[
    J=U\sqcup\bigsqcup_{i\in I}B_i.
\]

For each such decomposition, consider the gluing map indexed by the family $(B_i)_{i\in I}$:
\[
    \iota_{B_i}:
    \underbrace{\Ms[g,I\sqcup U]}_{\mathrm{core}}
    \times
    \prod_{\substack{i\in I\\B_i\ne\varnothing}}
    \underbrace{\Ms[0,B_i\sqcup\{i,*\}]}_{\mathrm{tail}_i}
    \longrightarrow\Ms[g,I\sqcup J].
\]
For $B_i\ne\varnothing$, the marking $i$ on the core is used as the attaching point and is glued to $*$ on the corresponding tail. The core has genus $g$, whereas every tail has genus zero.

Let
\[
    \pi_U:\Ms[g,I\sqcup U]\longrightarrow\Ms[g,I]
\]
forget $U$. After forgetting the markings in $B_i$, the corresponding tail has only the marking $i$ and its attaching node. It is therefore contracted, and the attaching point on the core becomes the old marking $i$. Consequently,
\[
    \pi_J\circ\iota_{B_i}=\pi_U\circ\operatorname{pr}_{\mathrm{core}}.
\]
Figure~\ref{fig:core-tail-contraction} illustrates this contraction for two rational tails.

\begin{figure}[tbp]
    \centering
    \begin{tikzpicture}[
        x=1cm,y=1cm,
        every node/.style={font=\small},
        oldmark/.style={
            circle,fill=red!75!black,draw=black,
            inner sep=1.8pt
        },
        newmark/.style={
            circle,fill=blue!70,draw=black,
            inner sep=1.6pt
        },
        nodept/.style={
            circle,fill=black,inner sep=2pt
        }
    ]

    \foreach \panelshift in {0,-5.1}{
        \begin{scope}[shift={(0,\panelshift)}]

            \draw[thick]
                (-.6,0)
                .. controls (-.6,.6) and (.5,1)
                .. (1.4,1.15)
                .. controls (2.3,1.3) and (2.4,.8)
                .. (3,.65)
                .. controls (3.8,.45) and (5.6,.6)
                .. (5.6,0)
                .. controls (5.6,-.6) and (5,-1.3)
                .. (4.2,-1.35)
                .. controls (3.6,-1.4) and (3.1,-1.1)
                .. (2.4,-1.15)
                .. controls (1.5,-1.2) and (.7,-1)
                .. (.2,-.55)
                .. controls (-.1,-.3) and (-.6,-.6)
                .. (-.6,0);

            \draw[thick]
                (1,.05)
                .. controls (1.35,.45) and (1.75,.45)
                .. (2.05,.05)
                .. controls (1.75,-.35) and (1.35,-.35)
                .. (1,.05);

            \draw[thick]
                (3.3,-.15)
                .. controls (3.65,.2) and (4,.2)
                .. (4.3,-.15)
                .. controls (4,-.5) and (3.65,-.5)
                .. (3.3,-.15);

            \node at (2.65,-.05) {$\cdots$};

            \node[oldmark] at (1.4,1.15) {};

            \node at (2.4,-1.95) {core, genus $g$};

        \end{scope}
    }

    \draw[thick] (-1.7,0) circle (1.1);
    \draw[thick] (6.7,0) circle (1.1);

    \node[nodept] at (-.6,0) {};
    \node[nodept] at (5.6,0) {};

    \node[oldmark] at (-2.8,0) {};
    \node[left=6pt] at (-2.8,0) {$i$};

    \node[oldmark] at (7.8,0) {};
    \node[right=6pt] at (7.8,0) {$i'$};

    \node[newmark] at (-2.25,.9526) {};
    \node[newmark] at (-1.15,.9526) {};
    \node[newmark] at (-1.7,-1.1) {};
    \node at (-1.7,1.5) {$B_i$};

    \node[newmark] at (6.15,.9526) {};
    \node[newmark] at (7.25,.9526) {};
    \node[newmark] at (6.7,-1.1) {};
    \node at (6.7,1.5) {$B_{i'}$};

    \node[newmark] at (5.2,-.8813) {};
    \node[newmark] at (3.7641,-1.3328) {};
    \node at (4.65,-1.75) {$U$};

    \draw[->,thick]
        (2.4,-2.5) -- (2.4,-3.55)
        node[midway,right=9pt,align=left]
        {forget $J$\\and stabilize};

    \node[oldmark] at (-.6,-5.1) {};
    \node[left=6pt] at (-.6,-5.1) {$i$};

    \node[oldmark] at (5.6,-5.1) {};
    \node[right=6pt] at (5.6,-5.1) {$i'$};

    \node[oldmark] at (.2,-7.85) {};
    \node[anchor=west] at (.4,-7.85) {old markings};

    \node[newmark] at (3.2,-7.85) {};
    \node[anchor=west] at (3.4,-7.85) {new markings};

    \end{tikzpicture}

    \caption{Two rational tails carrying new markings
    in $B_i$ and $B_{i'}$, where
    $J=B_i\sqcup B_{i'}\sqcup U$.
    The core carries the genus $g$ and the remaining
    new markings $U$.
    After forgetting $J$ and stabilizing, both tails
    contract, and their attaching points become the
    old markings $i$ and $i'$ on the core.}
    \label{fig:core-tail-contraction}
\end{figure}
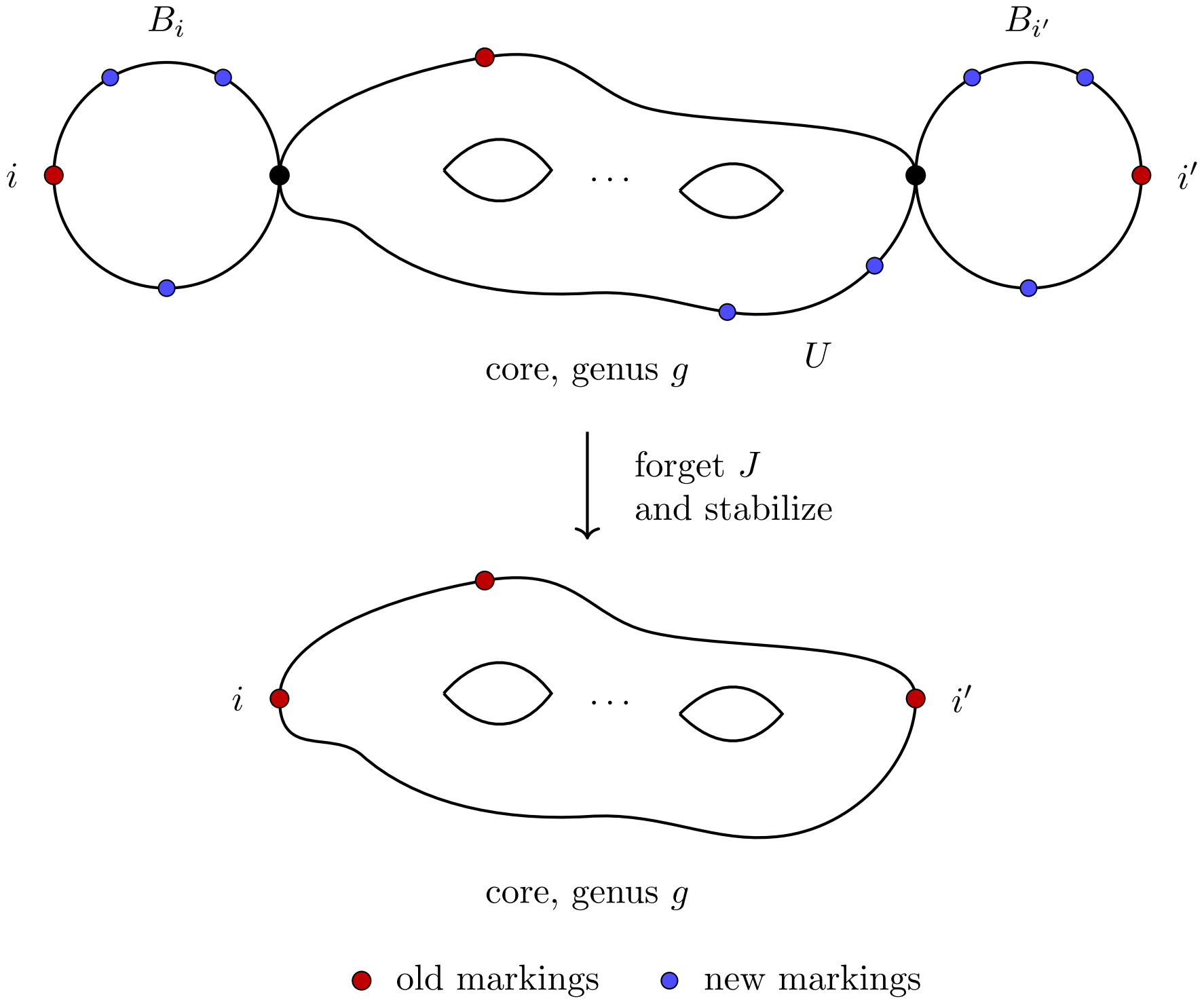

The product description separates the geometry of the core and tails. For perfect complexes $E_i$ on the tail factors, let $\operatorname{pr}_i$ denote the corresponding projections from the gluing product. The K\"unneth and projection formulas give
\[
    (\pi_J)_*(\iota_{B_i})_*
    \left[\bigotimes_{\substack{i\in I\\B_i\ne\varnothing}}^{\mathbf L}L\operatorname{pr}_i^*E_i\right]
    =(\pi_U)_*[\OO_{\mathrm{core}}]\,
    \prod_{\substack{i\in I\\B_i\ne\varnothing}}
    \left[R\Gamma(\mathrm{tail}_i;E_i)\right].
\]
Indeed, pushing first along $\operatorname{pr}_{\mathrm{core}}$ takes the cohomology of each tail, viewed as a constant complex on the core; one then applies $(\pi_U)_*$. This factorization justifies using genus-zero cohomology to compute the tail contributions to the genus-$g$ pushforward.

Apply this coefficientwise with
\[
    E_i:=L_i^{n_i}\otimes\OO(-\Delta_{B_i}),
    \qquad n_i\geq1.
\]
Lemma~\ref{lem:tail_boundary_cohomology} gives the tagged tail contribution
\[
    P_{q_i}(B_i)\,\OO_i^{\otimes B_i}
    =\left(\bigoplus_{a\geq1}q_i^a\OO_i\right)^{\otimes B_i}.
\]
By Lemma~\ref{lem:core}, the core contributes
\[
    (\pi_U)_*[\OO_{\mathrm{core}}]
    =\left(\pi_*[\OO_{\mathcal C_{g,I}}]\right)^{\otimes U}
    =(1-\mathcal H^\vee)^{\otimes U}.
\]
Thus every rational-tail contribution is computed in genus zero. All genus dependence of the normalized pushforward is carried by the core contribution.

All decompositions retain their natural $S_J$-action, with permutations relabeling the subsets and their tensor factors. Consequently,
\[
\begin{aligned}
    (\pi_J)_*\left(\prod_{i\in I}\frac{1-q_i\pi_J^*l_i}{1-q_iL_i}\right)
    &=\sum_{J=U\sqcup\bigsqcup_{i\in I}B_i}
    (1-\mathcal H^\vee)^{\otimes U}\,
    \prod_{i\in I}\left(\bigoplus_{a\geq1}q_i^a\OO_i\right)^{\otimes B_i}\\
    &=\left(1-\mathcal H^\vee+\sum_{i\in I}\frac{q_i}{1-q_i}\OO_i\right)^{\otimes J}.
\end{aligned}
\]
The last equality is the equivariant tensor-power expansion, with empty tensor powers interpreted as the unit. The constructions also commute with simultaneous relabeling of the old markings, their tags, and the parameters, so they preserve the old permutation action in the theorem.

Finally, the projection formula identifies the left-hand side with
\[
    \left(\prod_{i\in I}(1-q_il_i)\right)\,
    (\pi_J)_*\left(\prod_{i\in I}\frac{1}{1-q_iL_i}\right).
\]
Each factor $1-q_il_i$ has constant term one and is therefore invertible in the chosen completion. Multiplying by their inverses proves the string equation. The corresponding rational identity follows from Lemma~\ref{lem:rational_expansion}.
\end{proof}

\subsection{Proof of Theorem \ref{Thm:PE_dilaton}, the dilaton equation}
\label{subsec:proof_PE_dilaton}

For a nonempty finite set $\xi$, let $\mathfrak f_\xi$ be the free Lie
algebra over $\mathbb Q$ on generators $x_a$, $a\in\xi$, as in
Subsection~\ref{subsec:PE_dilaton}. Define
\[
    \Lie^{\wedge s}(\xi):=
    \left(\bigwedge^s\mathfrak f_\xi\right)_{\text{degree one in every }x_a},
    \qquad s\geq0.
\]
The degree in each generator is counted across all $s$ exterior factors.
The group $S_\xi$ acts by relabeling the generators.

\begin{example}
For $s=1$, the degree condition is imposed on a single Lie factor, so
\[
    \Lie^{\wedge1}(\xi)=\Lie(\xi).
\]
For $s=|\xi|$, each exterior factor must consist of a single generator,
since every factor has positive degree. Thus, writing
$\xi=\{a_1,\ldots,a_n\}$, we have
\[
    \Lie^{\wedge n}(\xi)=\mathbb Q\cdot(x_{a_1}\wedge\cdots\wedge x_{a_n})
    \cong\operatorname{sgn}_\xi.
\]
A permutation of the labels acts on this line by its sign.
\end{example}

For disjoint nonempty sets $A$ and $B$, the Lie bracket adds the degrees
in the generators. Its restriction to $\Lie(A)\times\Lie(B)$ is
bilinear and therefore induces the linear map
\[
    \Lie(A)\otimes\Lie(B)\longrightarrow\Lie(A\sqcup B),
    \qquad u\otimes v\longmapsto[u,v].
\]
This map commutes with relabeling.

\begin{lemma}[Partition decomposition and cancellation]
\label{lem:K_cancellation}
For a partition $\mathcal Q$ with $s$ blocks, set
\[
    \operatorname{sgn}(\mathcal Q):=\bigwedge^s\mathbb Q^{\mathcal Q}.
\]
Permuting the blocks acts on this top exterior power by the sign of the permutation. There is a natural $S_\xi$-equivariant isomorphism
\begin{equation}\label{eq:K_partitions}
    \Lie^{\wedge s}(\xi)\simeq\bigoplus_{\substack{\mathcal Q\in\operatorname{Part}(\xi)\\|\mathcal Q|=s}}\operatorname{sgn}(\mathcal Q)\otimes\bigotimes_{A\in\mathcal Q}\Lie(A),
\end{equation}
where $S_\xi$ acts by relabeling the partitions and their factors.

For $|\xi|\geq2$, the Chevalley--Eilenberg differential induces a natural exact sequence of $S_\xi$-representations
\[
    0\longrightarrow\Lie^{\wedge|\xi|}(\xi)\longrightarrow\cdots\longrightarrow\Lie^{\wedge2}(\xi)\longrightarrow\Lie(\xi)\longrightarrow0.
\]
In particular,
\[
    \sum_{s=1}^{|\xi|}(-1)^s[\Lie^{\wedge s}(\xi)]=0\qquad\text{in }R(S_\xi).
\]
\end{lemma}

\begin{proof}
Order the blocks of $\mathcal Q$ as $A_1,\ldots,A_s$. Let $e_A$ be the basis vector of $\mathbb Q^{\mathcal Q}$ indexed by $A$, and regard $u_A\in\Lie(A)$ as an element of $\mathfrak f_\xi$ via the inclusion of generators. The map on the summand for $\mathcal Q$ is
\[
    (e_{A_1}\wedge\cdots\wedge e_{A_s})\otimes(u_{A_1}\otimes\cdots\otimes u_{A_s})\longmapsto u_{A_1}\wedge\cdots\wedge u_{A_s}.
\]
Reordering the blocks gives the same exterior sign on both sides, so the map is independent of the chosen order and commutes with relabeling.

Choose a basis of $\mathfrak f_\xi$ homogeneous in the degree of each generator. In the induced wedge basis, the wedges of degree one in every generator are precisely those whose factors each have degree one in their own labels and whose label sets partition $\xi$. Each such wedge therefore selects one basis vector from $\Lie(A)$ for each block $A$ of a unique partition. The displayed map sends the tensor bases of the partition summands bijectively, up to sign, to this wedge basis.

The Chevalley--Eilenberg differential brackets pairs of exterior factors with the exterior signs. It preserves the degree in every generator and commutes with relabeling. Its multilinear component therefore has the stated terms and equivariance.

Put $V=\mathbb Q^\xi$ and $T(V)=\bigoplus_{m\geq0}V^{\otimes m}$. The enveloping algebra of $\mathfrak f_\xi$ is $T(V)$, and multiplication gives a free resolution
\[
    0\longrightarrow T(V)\otimes V\xrightarrow{\mathrm{multiplication}}T(V)\longrightarrow\mathbb Q\longrightarrow0,
\]
since every nonempty word has a unique last letter. Tensoring with the trivial right module $\mathbb Q$ makes the differential zero. Since Lie algebra homology is computed by $\operatorname{Tor}^{T(V)}_\bullet(\mathbb Q,\mathbb Q)$, we obtain
\[
    H_0(\mathfrak f_\xi;\mathbb Q)\simeq\mathbb Q,\qquad H_1(\mathfrak f_\xi;\mathbb Q)\simeq V,\qquad H_s(\mathfrak f_\xi;\mathbb Q)=0\quad(s\geq2).
\]
For $|\xi|\geq2$, neither surviving homology group has degree one in every generator. Taking that component therefore gives the stated exact sequence. Its alternating sum proves the identity in $R(S_\xi)$.
\end{proof}

\begin{example}
For $\xi=\{a,b\}$, the bracket $x_a\wedge x_b\mapsto[x_a,x_b]$
gives the equivariant isomorphism
\[
    \Lie^{\wedge2}(\{a,b\})=\mathbb Q\cdot(x_a\wedge x_b)
    \xrightarrow{\ \sim\ }
    \mathbb Q\cdot[x_a,x_b]=\Lie(\{a,b\}).
\]
The transposition exchanges $a$ and $b$ and acts by $-1$ on both sides.
This is the two-element case of Lemma~\ref{lem:K_cancellation}.
\end{example}
\begin{remark}[Geometric interpretation]
\label{rem:K_configuration}
The cancellation in Lemma~\ref{lem:K_cancellation} can also be understood through configuration spaces.
Put $n=|\xi|\geq2$, and let
\[
    \operatorname{Conf}_\xi:=\{(z_a)_{a\in\xi}\in\mathbb C^\xi:z_a\neq z_b\text{ for }a\neq b\}.
\]
By \cite[Theorem~2.2]{Sundaram}, there is an isomorphism of $S_\xi$-representations
\[
    \Lie^{\wedge s}(\xi)\simeq\operatorname{sgn}_\xi\otimes H^{n-s}(\operatorname{Conf}_\xi;\mathbb Q).
\]

Subtracting the centroid gives an equivariant deformation retraction onto the centered configurations. With $*$ at infinity, common rescaling gives a principal $\mathbb C^\times$-bundle over the open moduli space $M_{0,\xi\sqcup\{*\}}$:
\[
    \pi:\left\{z\in\operatorname{Conf}_\xi:\sum_{a\in\xi}z_a=0\right\}\longrightarrow M_{0,\xi\sqcup\{*\}}.
\]
Let $\alpha\in H^1(\mathbb C^\times;\mathbb Q)$ evaluate to $1$ on the positively oriented unit circle. Summing over unordered pairs, define
\[
    \eta:=\sum_{\{a,b\}\in\binom{\xi}{2}}(z_a-z_b)^*\alpha\in H^1(\operatorname{Conf}_\xi;\mathbb Q),
\]
where $z_a-z_b$ denotes the difference map to $\mathbb C^\times$. Multiplication by $-1$ acts trivially on $H^1(\mathbb C^\times;\mathbb Q)$, so each summand is independent of the order of $a,b$ and $\eta$ is $S_\xi$-invariant.

For a centered representative $w$ of $[w]\in M_{0,\xi\sqcup\{*\}}$, the fibre over $[w]$ is parametrized by $c\mapsto cw$. Each difference map then becomes multiplication by $w_a-w_b$, so
\[
    (c\mapsto cw)^*\eta=\binom n2\,\alpha.
\]
This class spans the first cohomology of the fibre over $\mathbb Q$. Leray--Hirsch gives the equivariant decomposition
\[
    H^r(\operatorname{Conf}_\xi;\mathbb Q)\simeq H^r(M_{0,\xi\sqcup\{*\}};\mathbb Q)\oplus H^{r-1}(M_{0,\xi\sqcup\{*\}};\mathbb Q),
\]
with the second summand obtained by pullback and cup product with $\eta$. The degree shift recovers the cancellation in Lemma~\ref{lem:K_cancellation}:
\[
    \sum_s(-1)^s[\Lie^{\wedge s}(\xi)]=(-1)^n[\operatorname{sgn}_\xi]\,\sum_r(-1)^r[H^r(\operatorname{Conf}_\xi;\mathbb Q)]=0.
\]
Thus the cancellation reflects the common scale forgotten when a configuration is replaced by its rational tail.
\end{remark}

\begin{lemma}[Cotangent comparison on a rational tail]
\label{lem:tail_cotangent_comparison}
Let $|S|\geq2$. For $T\subset S$ with $2\leq |T|<|S|$, let
$D_T\subset\Ms[0,S\sqcup\{*\}]$ be the boundary divisor separating
$T$ from $(S\setminus T)\sqcup\{*\}$. For $a\in S$, there is a natural
isomorphism
\[
    L_a\otimes L_*\simeq
    \mathcal O\left(\sum_{\substack{a\in T\subsetneq S\\|T|\geq2}}D_T\right),
\]
compatible with relabeling.
\end{lemma}

\begin{proof}
On a smooth rational curve, choose an affine coordinate $u$ in which
both $a$ and $*$ are finite. The expression
\[
    \sigma=\frac{du(a)\,du(*)}{(u(a)-u(*))^2}
\]
is invariant under M\"obius transformations of $u$, so it defines a
nonvanishing section of $L_a\otimes L_*$ on the smooth locus.

At a general point of a boundary divisor, choose coordinates $x$ and
$y$ on the two components, with the node at zero in each. Take the
transverse smoothing given by the closure of $xy=t$ in
$\mathbb P^1_x\times\mathbb P^1_y\times\mathbb A^1_t$, with each marking
held fixed in the coordinate of its limiting component. If $a$ and $*$
lie on the same component, their coordinates have distinct finite
limits and $\sigma$ stays nonvanishing.

If $a$ lies on the $x$-component and $*$ on the $y$-component, use
$x=t/y$ on the smooth fibre. Taking relative differentials gives
\[
    \sigma=-t\,\frac{dx(a)\,dy(*)}{\bigl(x(a)y(*)-t\bigr)^2}.
\]
Since $x(a)$ and $y(*)$ are nonzero at $t=0$, the section has a simple
zero along this divisor. The separating divisors therefore give
\[
    \operatorname{div}(\sigma)=
    \sum_{\substack{a\in T\subsetneq S\\|T|\geq2}}D_T.
\]
The section identifies $L_a\otimes L_*$ with the line bundle of this
divisor, compatibly with relabeling.
\end{proof}

The next lemma isolates the step that lets us replace the descendants at the old markings by their pullbacks. Let $D_{i,S}$ ($\varnothing\neq S\subseteq J$) and $D_i=\sum_SD_{i,S}$ be the rational-tail divisors of Section~\ref{subsec:proof_PE_string}, so that $L_i\simeq\pi_J^*l_i\otimes\OO(D_i)$. Under the identification $\Ms[g,I\sqcup\{a\}]\cong\mathcal C_{g,I}$, the cotangent line $L_a$ corresponds to $\omega_\pi\bigl(\sum_{i\in I}x_i\bigr)$, where $x_i$ is the divisor of the old section $i$ (see the proof of Proposition~\ref{prop:one_point_pushforward}). Put
\[
    \widetilde L_a:=\pi_{J\setminus\{a\}}^*L_a=\pi_{J\setminus\{a\}}^*\Bigl(\omega_\pi\Bigl(\sum_{i\in I}x_i\Bigr)\Bigr),
    \qquad a\in J.
\]

\begin{lemma}[Old descendants can be pulled back]
\label{lem:pull_back_descendants}
For a $G$-equivariant descendant insertion $f_I(L)=\prod_{i\in I}f_i(L_i)$,
we have, in $K^0_{G\times S_J}(\Ms[g,I])\otimes_{\mathbb Z}\Lambda$,
\[
    (\pi_J)_*\Bigl(f_I(L)\,\prod_{a\in J}(\widetilde L_a-1)\Bigr)
    =f_I(l)\,(\pi_J)_*\Bigl(\prod_{a\in J}(\widetilde L_a-1)\Bigr).
\]
\end{lemma}

\begin{proof}
We first take each $f_i$ to be a Laurent polynomial. The case of
insertions depending on formal parameters follows coefficientwise.

\emph{Step 1: the difference is supported on the tails.}
The divisor $D_i$ is the reduced union of the smooth divisors $D_{i,S}$.
For $n\in\mathbb Z$, the divisor sequences give, with the signed finite-sum
convention of Proposition~\ref{prop:one_point_pushforward},
\[
    L_i^n-\pi_J^*l_i^n
    =\pi_J^*l_i^n\,\left(\sum_{k=1}^{n}\OO(kD_i)\right)\,[\OO_{D_i}].
\]
Hence $f_i(L_i)-\pi_J^*f_i(l_i)=A_i\,[\OO_{D_i}]$ for a class
$A_i$ on $\Ms[g,I\sqcup J]$. Expanding the labelled tensor product gives
\[
    f_I(L)-\pi_J^*f_I(l)
    =\sum_{\varnothing\neq M\subseteq I}B_M\,[\OO_{D_M}],
    \qquad D_M:=\bigcap_{i\in M}D_i,
\]
where $B_M:=\left(\prod_{i\in M}A_i\right)\,
\prod_{i\notin M}\pi_J^*f_i(l_i)$. Here
$\prod_{i\in M}[\OO_{D_i}]=[\OO_{D_M}]$ because the local
equations of the $D_i$ for distinct $i$ are products of disjoint sets
of normal-crossings boundary parameters. The group $G$ permutes the
summands, so the sum over each orbit of $M$ is induced from the
stabilizer $G_M\times S_J$.

\emph{Step 2: each tail stratum contributes zero.}
Fix $M\neq\varnothing$ and put $H=G_M\times S_J$. For $i\in M$, use
the filtration from the proof of Lemma~\ref{lem:tail_boundary_cohomology},
\[
    U_{i,r}:=\bigcup_{\substack{\varnothing\neq S\subseteq J\\|S|\leq r}}D_{i,S},
    \qquad U_{i,0}=\varnothing,\qquad U_{i,|J|}=D_i.
\]
For fixed $i$, the divisors added at each step are disjoint. The union
exact sequence on the ambient moduli space gives
\[
    0\longrightarrow
    \bigoplus_{\substack{S\subseteq J\\|S|=r}}
    \OO_{D_{i,S}}\bigl(-U_{i,r-1}|_{D_{i,S}}\bigr)
    \longrightarrow\OO_{U_{i,r}}
    \longrightarrow\OO_{U_{i,r-1}}
    \longrightarrow0.
\]
Summing over $r$ and tensoring the filtrations over $i\in M$ gives
\[
    [\OO_{D_M}]
    =\sum_{\substack{\varnothing\neq S_i\subseteq J\\i\in M}}
    \OO\Bigl(-\sum_{i\in M}U_{i,|S_i|-1}\Bigr)
    \,\bigl[\OO_{\bigcap_{i\in M}D_{i,S_i}}\bigr].
\]
The tensor products of the divisor terms give the indicated
intersections by transversality, and $H$ acts on the sum by relabeling.

For a nonempty intersection, set $S=\bigcup_{i\in M}S_i$. If $a\in S_i$,
forgetting the other new markings sends the intersection into $x_i$,
so the residue map gives
\[
    \left.\widetilde L_a\right|_{\bigcap_{i\in M}D_{i,S_i}}
    \simeq\OO_{\bigcap_{i\in M}D_{i,S_i}}.
\]
These identifications commute with relabeling, and $S$ is invariant
under the stabilizer of $(S_i)_{i\in M}$. The factors indexed by the
nonempty set $S$ therefore form the labelled tensor power of the
zero class. Hence, in equivariant $K$-theory for this stabilizer,
\[
    \left.\left(\prod_{a\in J}(\widetilde L_a-1)\right)
    \right|_{\bigcap_{i\in M}D_{i,S_i}}=0.
\]
By the projection formula, each term in the displayed expansion of
$[\OO_{D_M}]$ contributes zero.

\emph{Step 3: conclusion.}
By Steps 1 and 2,
\[
    (\pi_J)_*\left((f_I(L)-\pi_J^*f_I(l))\,
    \prod_{a\in J}(\widetilde L_a-1)\right)=0.
\]
The projection formula gives
\[
    (\pi_J)_*\left(\pi_J^*f_I(l)\,\prod_{a\in J}(\widetilde L_a-1)\right)
    =f_I(l)\,(\pi_J)_*\left(\prod_{a\in J}(\widetilde L_a-1)\right),
\]
as required.
\end{proof}

\begin{proof}[Proof of Theorem~\ref{Thm:PE_dilaton}]
The case $J=\varnothing$ is immediate. Write
\[
    \mathcal A(J):=(\pi_J)_*\left(f_I(L)\,
    \prod_{a\in J}(\widetilde L_a-1)\right),
\]
and let $\mathcal D(J)$ be the same pushforward with $L_a$ in place of
$\widetilde L_a$. By Lemma~\ref{lem:pull_back_descendants}, we may replace
$f_I(L)$ by $\pi_J^*f_I(l)$ in $\mathcal A(J)$. The one-point calculation
in Corollary~\ref{cor:dilaton_eqn} gives
\[
    \pi_*\left(\omega_\pi\Bigl(\sum_{i\in I}x_i\Bigr)-1\right)
    =F:=\mathcal H+\mathcal H^\vee-2+\sum_{i\in I}\mathcal O_i,
\]
where $G$ permutes the residue summands $\mathcal O_i$ at the old
markings. Applying Corollary~\ref{cor:universal-curve-insertions} to
$\omega_\pi(\sum_{i\in I}x_i)\oplus\OO[1]$ and using the projection
formula gives
\begin{equation}\label{eq:dilaton_ancestor_pushforward}
    \mathcal A(J)=f_I(l)\, F^{\otimes J}.
\end{equation}

Let $D_T$ be the rational-tail divisor carrying precisely
$T\subseteq J$, with $|T|\geq2$. Cotangent comparison gives
\[
    \widetilde L_a\simeq
    L_a\otimes\mathcal O\left(-\sum_{\substack{a\in T\subseteq J\\|T|\geq2}}D_T\right).
\]
In the expansion of the labelled product, let $A\subseteq J$ index
the factors in which $\widetilde L_a$ is selected. The remaining factors
are represented by $\OO[1]$, and the multiplicity of $D_T$ is
$m_T=|A\cap T|$. For the inclusion $\iota_T:D_T\hookrightarrow
\Ms[g,I\sqcup J]$, the divisor filtration gives
\[
    [\mathcal O(-mD_T)]
    =1-(\iota_T)_*\left(\sum_{h=0}^{m-1}N_T^{-h}\right),
    \qquad N_T=\mathcal O(D_T)|_{D_T},\quad m\geq1.
\]
Here the quotient term comes from the two-term complex
$[\OO\to\mathcal O_{mD_T}]$ in degrees zero and one. This convention
keeps track of the signs under relabeling.

The divisors in a nonempty intersection are indexed by nested or
disjoint subsets and meet transversely. Their maximal subsets are
pairwise disjoint and, together with the remaining singleton labels,
form a partition $\mathcal P$ of $J$. The corresponding gluing map is
\[
    \iota_{\mathcal P}:
    \underbrace{\Ms[g,I\sqcup\mathcal P]}_{\mathrm{core}}
    \times\prod_{\substack{\xi\in\mathcal P\\|\xi|\geq2}}
    \underbrace{\Ms[0,\xi\sqcup\{*\}]}_{\mathrm{tail}_\xi}
    \longrightarrow\Ms[g,I\sqcup J].
\]
Forgetting $J$ contracts the tails and then forgets the block markings
on the core, so $\pi_J\circ\iota_{\mathcal P}
=\pi_{\mathcal P}\circ\operatorname{pr}_{\mathrm{core}}$.

On a maximal tail $\xi$, summing over the proper internal divisors
recovers the full internal twist. Lemma~\ref{lem:tail_cotangent_comparison}
therefore gives
\[
    \left(\bigotimes_{a\in A\cap\xi}L_a\right)\otimes
    \mathcal O\left(-\sum_{\substack{T\subsetneq\xi\\|T|\geq2}}
    |A\cap T|D_T\right)\simeq L_*^{-d},
    \qquad d=|A\cap\xi|.
\]
Since $N_\xi\simeq(L_\xi\otimes L_*)^{-1}$, the contribution from the
maximal divisor is $-\sum_{r=1}^d L_\xi^{d-r}\, L_*^{-r}$.

Put $s=|\xi|$. By Remark~\ref{rem:cotangent_cohomology_specializations}, only $r=s-1,s$ can contribute, so only $d=s,s-1$ survive. The choice $d=s$ gives the $L_\xi$ and $\operatorname{Std}_\xi$ terms below. For $d=s-1$, the odd unit at the omitted marking cancels the divisor sign, and summing over that marking gives the factor $\mathbb C^\xi$. The total contribution is
\[
    (-1)^{s-2}\operatorname{sgn}_\xi\bigl(\mathbb C^\xi-L_\xi-\operatorname{Std}_\xi\bigr)
    =(-1)^{s-2}\operatorname{sgn}_\xi(1-L_\xi)
    =(-1)^{s-1}\operatorname{sgn}_\xi(L_\xi-1).
\]
The retained descendants and the factors at singleton blocks restrict to the corresponding insertions on the core. The K\"unneth and projection formulas therefore give
\begin{equation}\label{eq:dilaton_gluing}
    \mathcal A(J)=\sum_{\mathcal P\in\operatorname{Part}(J)}\mathcal D(\mathcal P)\,\prod_{\xi\in\mathcal P}\bigl((-1)^{|\xi|-1}\operatorname{sgn}_\xi\bigr).
\end{equation}
Here $\mathcal D(\mathcal P)$ uses $\mathcal P$ as the label set, and the signed coefficient places $\operatorname{sgn}_\xi$ in degree $|\xi|-1$.

Applying \eqref{eq:dilaton_gluing} to each $\mathcal A(\mathcal P)$, we obtain
\[
\begin{aligned}
    &f_I(l)\sum_{\mathcal P\in\operatorname{Part}(J)}\prod_{\xi\in\mathcal P}\bigl(F\,\Lie(\xi)\bigr)\\
    &\quad=\sum_{\mathcal P\in\operatorname{Part}(J)}\mathcal A(\mathcal P)\,\prod_{A\in\mathcal P}\Lie(A)\\
    &\quad=\sum_{\mathcal R\in\operatorname{Part}(J)}\mathcal D(\mathcal R)\,
    \prod_{\xi\in\mathcal R}\left(
        \sum_{\mathcal Q\in\operatorname{Part}(\xi)}
        (-1)^{|\mathcal Q|-1}\operatorname{sgn}(\mathcal Q)\prod_{A\in\mathcal Q}\Lie(A)
    \right)\\
    &\quad=\sum_{\mathcal R\in\operatorname{Part}(J)}\mathcal D(\mathcal R)\,
    \prod_{\xi\in\mathcal R}\left(
        \sum_{s=1}^{|\xi|}(-1)^{s-1}\Lie^{\wedge s}(\xi)
    \right)\\
    &\quad=\mathcal D(J).
\end{aligned}
\]
The first equality uses \eqref{eq:dilaton_ancestor_pushforward}. The second substitutes \eqref{eq:dilaton_gluing} and regroups by the coarser partition $\mathcal R$, with $\mathcal Q$ recording a refinement of each block $\xi$. The third equality uses \eqref{eq:K_partitions}. By the exact sequence in Lemma~\ref{lem:K_cancellation}, the inner alternating coefficient vanishes for every nonsingleton block and equals one for a singleton, proving the last equality. All sums and products retain their natural relabeling actions and Koszul signs, including exchanges of blocks. This proves the partition formula in the theorem.

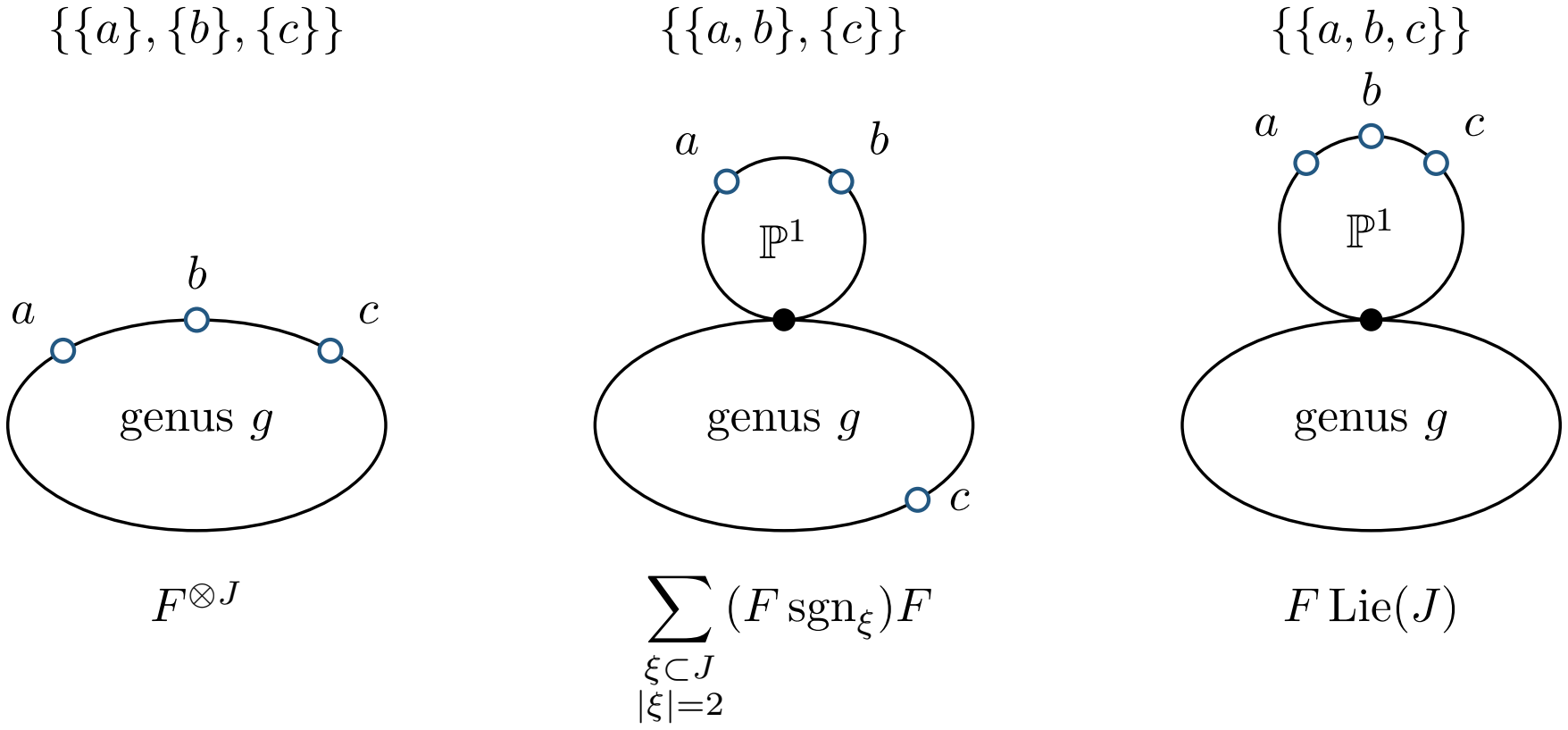
Figure~\ref{fig:pe-dilaton-partitions} illustrates the partition types and their contributions to the final formula.

\begin{figure}[htbp]
  \centering
  \begin{tikzpicture}[pe/figure]
  \begin{scope}[xshift=-4.35cm]
    \node at (0,2.92) {$\{\{a\},\{b\},\{c\}\}$};
    \draw[pe/curve] (0,0) ellipse (1.4 and .78);
    \node at (0,0) {genus $g$};
    \node[pe/new,label=above left:$a$] at (-.99,.552) {};
    \node[pe/new,label=above:$b$] at (0,.78) {};
    \node[pe/new,label=above right:$c$] at (.99,.552) {};
    \node[anchor=base] at (0,-1.45) {$F^{\otimes J}$};
  \end{scope}

  \begin{scope}
    \node at (0,2.92) {$\{\{a,b\},\{c\}\}$};
    \draw[pe/curve] (0,0) ellipse (1.4 and .78);
    \draw[pe/curve] (0,1.38) circle (.60);
    \node at (0,0) {genus $g$};
    \node at (0,1.38) {$\mathbb P^1$};
    \node[pe/node] at (0,.78) {};
    \node[pe/new,label=above left:$a$] at (-.424,1.804) {};
    \node[pe/new,label=above right:$b$] at (.424,1.804) {};
    \node[pe/new,label=right:$c$] at (.99,-.552) {};
    \node[anchor=base] at (0,-1.45) {$\displaystyle
      \sum_{\substack{\xi\subset J\\|\xi|=2}}
      (F\operatorname{sgn}_\xi) F
    $};
  \end{scope}

  \begin{scope}[xshift=4.35cm]
    \node at (0,2.92) {$\{\{a,b,c\}\}$};
    \draw[pe/curve] (0,0) ellipse (1.4 and .78);
    \draw[pe/curve] (0,1.46) circle (.68);
    \node at (0,0) {genus $g$};
    \node at (0,1.46) {$\mathbb P^1$};
    \node[pe/node] at (0,.78) {};
    \node[pe/new,label=above left:$a$] at (-.481,1.941) {};
    \node[pe/new,label=above:$b$] at (0,2.14) {};
    \node[pe/new,label=above right:$c$] at (.481,1.941) {};
    \node[anchor=base] at (0,-1.45) {$F\Lie(J)$};
  \end{scope}

    \node[anchor=north,inner sep=0pt] at (0,-2.43) {%
    \resizebox{.78\linewidth}{!}{$\displaystyle
      (\pi_J)_*\Bigl(\prod_{a\in J}(L_a-1)\Bigr)
      =F^{\otimes J}
      +\sum_{\substack{\xi\subset J\\|\xi|=2}}(F\operatorname{sgn}_\xi) F
      +F\Lie(J)
      =\sum_{\mathcal P\in\operatorname{Part}(J)}
        \prod_{\xi\in\mathcal P}\bigl(F\Lie(\xi)\bigr).
    $}%
  };
\end{tikzpicture}
  \caption{The dilaton pushforward for $J=\{a,b,c\}$, with
    $F=\mathcal H+\mathcal H^\vee-2+\sum_{i\in I}\mathcal O_i$.
    The panels show the three partition types, with singleton blocks
    on the core and larger blocks on rational tails. Old markings are
    omitted. The middle sum runs over the three choices of a two-element
    block $\xi$, for which $\Lie(\xi)\simeq\operatorname{sgn}_\xi$.}
  \label{fig:pe-dilaton-partitions}
\end{figure}
\end{proof}

\section{Specializations and Examples}
\label{sec:specializations}

We first specialize Corollary~\ref{cor:cyclewise_PE_string} to recover
Givental's small $J$-function and Milanov's genus-zero correlators for the
point. We then recover Tang's genus-zero one-point equations and compare
the genus-one formulas on his balanced sectors. We conclude with the
corresponding string and dilaton equations for stable maps.

\subsection{Genus-zero permutation-equivariant formulas for the point}
\label{subsec:genus_zero_point_specializations}

We first keep all retained markings fixed. Thus $\lambda_1=(1^{|I|})$, with $|I|\geq3$. For $\lambda_2=(1^{m_1}2^{m_2}\cdots)$, choose $J$ with $|J|=\sum_k km_k$, and write
\[
    \left\langle\mathbf f_I(L)\right\rangle_{0,|I|}(\nu)
    :=\sum_{\lambda_2}\frac{1}{\prod_{k\geq1}m_k!}
    \left\langle\mathbf f_I(L)\,\nu^{\otimes J}\right\rangle_{0,\lambda_1\sqcup\lambda_2}.
\]
The sum runs over all cycle types of the additional markings. The factors $k^{m_k}$ are already included in the fixed-cycle normalization, so only the multiplicity factorials remain. Equivalently, this sums the invariant correlators over all numbers of additional markings. We use a superscript $S_N$ for the invariant correlator with $N$ additional markings.

These sums are formal in the number of additional markings: after replacing $\nu$ by $t\nu$, with $\Psi^k(t)=t^k$, they are interpreted $t$-adically. We suppress $t$ in the notation.

Apply the corollary coefficientwise to $\mathcal U^{\mathrm{up}}(\mathbf q)$, following Subsection~\ref{subsec:rational_function_conventions}. Since $\mathcal H=0$ in genus zero, the definition of $\mathsf A_k$ in \eqref{e:1} and the identity for $T_k$ give
\[
    \mathsf A_k\left\langle\mathcal U(\mathbf q)\right\rangle_{0,\lambda_1}
    =\left(1+\sum_{i\in I}\frac{q_i^k}{1-q_i^k}\right)
    \left\langle\mathcal U(\mathbf q)\right\rangle_{0,\lambda_1}.
\]
Consequently, the fixed-cycle formula becomes
\[
    \left\langle\mathcal U^{\mathrm{up}}(\mathbf q)\,\nu^{\otimes J}\right\rangle_{0,\lambda_1\sqcup\lambda_2}
    =\chi\!\left(\Ms[0,I];\mathcal U(\mathbf q)\right)
    \prod_{k\geq1}\left(\frac{\Psi^k(\nu)}{k}
    \left(1+\sum_{i\in I}\frac{q_i^k}{1-q_i^k}\right)\right)^{m_k}.
\]
Summing independently over the multiplicities $m_k$ gives
\begin{equation}\label{eq:genus_zero_averaged_string}
    \left\langle\mathcal U^{\mathrm{up}}(\mathbf q)\right\rangle_{0,|I|}(\nu)
    =\chi\!\left(\Ms[0,I];\mathcal U(\mathbf q)\right)
    \exp\left(\sum_{k\geq1}\frac{\Psi^k(\nu)}{k}
    \left(1+\sum_{i\in I}\frac{q_i^k}{1-q_i^k}\right)\right).
\end{equation}

With three fixed insertions $(1-qL)^{-1},1,1$, formula \eqref{eq:genus_zero_averaged_string} gives
\[
    \left\langle\frac{1}{1-qL},1,1\right\rangle_{0,3}(\nu)
    =\frac{1}{1-q}
    \exp\left(\sum_{k\geq1}\frac{\Psi^k(\nu)}{k(1-q^k)}\right).
\]
For $N\geq2$, the ordinary string equation (Corollary~\ref{cor:string_eqn}) gives
\[
    \left\langle\frac{1}{1-qL},1,1,\nu,\ldots,\nu\right\rangle_{0,N+3}^{S_N}
    =\frac{1}{(1-q)^2}
    \left\langle\frac{1}{1-qL},\nu,\ldots,\nu\right\rangle_{0,N+1}^{S_N},
\]
where $S_N$ permutes the $\nu$-insertions and each forgotten unit contributes the factor $1+\frac{q}{1-q}=\frac1{1-q}$. After multiplication by $(1-q)^2$, the first two terms of the three-point series give the conventional unstable contributions $1-q$ and $\nu$. This gives Givental's small $J$-function \cite{GiventalPermI}
\[
    J_{\mathrm{pt}}(\nu)
    :=1-q+\nu+\sum_{N\geq2}
    \left\langle\frac{1}{1-qL},\nu,\ldots,\nu\right\rangle_{0,N+1}^{S_N}
    =(1-q)\exp\left(\sum_{k\geq1}\frac{\Psi^k(\nu)}{k(1-q^k)}\right).
\]

More generally, for $n\geq1$, apply \eqref{eq:genus_zero_averaged_string} with $n$ fixed descendant insertions and two fixed units. Substituting the ordinary genus-zero point formula \cite{LeePoint} gives
\[
\begin{aligned}
    &\left\langle\frac{1}{1-q_1L_1},\ldots,\frac{1}{1-q_nL_n},1,1\right\rangle_{0,n+2}(\nu)\\
    &\qquad=
    \frac{\left(1+\sum_{i=1}^n\frac{q_i}{1-q_i}\right)^{n-1}}{\prod_{i=1}^n(1-q_i)}
    \exp\left(\sum_{k\geq1}\frac{\Psi^k(\nu)}{k}
    \left(1+\sum_{i=1}^n\frac{q_i^k}{1-q_i^k}\right)\right).
\end{aligned}
\]
This is Milanov's formula \cite[Theorem~1.3]{MilanovHeisenberg},  with his power-sum variables identified as $\nu_k=\Psi^k(\nu)$ in the universal coefficient $\lambda$-algebra.

\subsection{Specializations to Tang's formulas}
\label{subsec:tang_specializations}

We now keep the retained cycle type $\lambda_1$ arbitrary. In genus zero,
forget one fixed marking $a$ and take $\nu=1$. Since $T_1=D$ and
$\mathcal H=0$, Corollaries~\ref{cor:cyclewise_PE_string}
and~\ref{cor:cyclewise_PE_dilaton} give
\[
\begin{aligned}
    \left\langle\mathbf f_I(L)\,1\right\rangle_{0,\lambda_1\sqcup(1)}
    &=\left\langle\mathbf f_I(l)\right\rangle_{0,\lambda_1}
    +\sum_{j=1}^{\ell_1}\left\langle\ldots,Df_{1,j},\ldots\right\rangle_{0,\lambda_1},\\
    \left\langle\mathbf f_I(L)\,(L_a-1)\right\rangle_{0,\lambda_1\sqcup(1)}
    &=(\ell_1-2)\left\langle\mathbf f_I(l)\right\rangle_{0,\lambda_1}.
\end{aligned}
\]
These are Tang's one-point equations for the point
\cite[Propositions~1.1--1.2]{TangReconstruction}.

In genus one, let the forgotten markings form a single $M$-cycle and
take $\nu=1$. We use unnormalized traces on the displayed cycles, as in
Tang's double brackets \cite[\S0.2]{TangReconstruction}.

For the string equation, take $M=2$ and $\lambda_1=1^4 2^{\ell_2}$.
Use $(1-p_jz^2)^{-1}$ at the four fixed markings and $(1-u_i z)^{-1}$
at both markings of the $i$th retained pair, with $q_i=u_i^2$ after
taking the pair trace. In Corollary~\ref{cor:cyclewise_PE_string}, the
fixed markings contribute through $T_2$ and the retained pairs through
$T_1$. On the balanced involution sector, the Hodge eigenvalue is $-1$,
so the unnormalized multiplier is
\[
    1-(\mathcal H^\vee)^2+\sum_{j=1}^4\frac{p_j}{1-p_j}
    +2\sum_{i=1}^{\ell_2}\frac{q_i}{1-q_i}.
\]
This is the string pushforward in the proof of
\cite[Lemma~4.2]{TangReconstruction}.

For the dilaton equation, use the same retained insertions for $M=2$.
For $M=3,4,6$, put units on the shorter retained cycles and use
$(1-u_i z)^{-1}$ at each marking of the $i$th retained $M$-cycle, with
$q_i=u_i^M$ after tracing. The cyclic trace of the forgotten factors
gives Tang's cycle insertion $\bar L-1$ for ancestors. To pass to
ancestor insertions, first forget the auxiliary primary markings.
By Theorem~\ref{Thm:PE_string} with all descendant parameters zero,
their Hodge factor pulls back under $\pi_J$.

In Corollary~\ref{cor:PE_dilaton_character}, restrict the pushforward
character to the balanced sector on the base where the automorphism
lifting the retained permutation acts on $\mathcal H$ by a primitive
$M$th root $\zeta$. The positive-degree Hodge terms vanish in the Chern
character on this sector, leaving the multiplier
\[
    M\ell_M+\sum_{d\mid M}\mu(M/d)(\zeta^d+\zeta^{-d}-2).
\]
This gives the following balanced-sector multipliers in
\cite[Proposition~4.1]{TangReconstruction}.
\[
\begin{array}{c|c|c}
    M & \text{Retained cycle type} & \text{Dilaton multiplier}\\
    \hline
    2 & 1^4 2^{\ell_2}      & 4+2\ell_2\\
    3 & 1^3 3^{\ell_3}      & 3+3\ell_3\\
    4 & 1^2 2\,4^{\ell_4}   & 4+4\ell_4\\
    6 & 1\,2\,3\,6^{\ell_6} & 6+6\ell_6
\end{array}
\]

\subsection{String and dilaton equations for stable maps}
\label{s:4.2}

Let $X$ be a smooth projective variety over $\mathbb C$, and let $\beta$ be an effective curve class such that $\Ms[g,I](X,\beta)$ is nonempty. Let
\[
    \pi_J:\Ms[g,I\sqcup J](X,\beta)\longrightarrow\Ms[g,I](X,\beta)
\]
forget the markings in $J$ and stabilize the map. Write $L_i$ and $l_i$ for the cotangent lines before and after forgetting, and let $\mathcal H$ be the Hodge bundle on the base.

For $\gamma_i\in K^0(X)$, put
\[
    \mathcal U^{\mathrm{up}}(\mathbf q):=
    \prod_{i\in I}\frac{\operatorname{ev}_i^*\gamma_i}{1-q_iL_i},
    \qquad
    \mathcal U(\mathbf q):=
    \prod_{i\in I}\frac{\operatorname{ev}_i^*\gamma_i}{1-q_il_i}.
\]
More generally, let $f_I(L)=\prod_{i\in I}(\operatorname{ev}_i^*\gamma_i\,f_i(L_i))$ be a descendant insertion, and define $f_I(l)$ analogously on the base. Let $G\subset S_I$ preserve the retained insertions and parameters.

Write $G_0$ for the Grothendieck group of coherent sheaves. We need to use this for the moduli space of stable maps, as the virtual structure sheaf $\mathcal O^{\mathrm{vir}}_{\Ms[g, I](X, \beta)}$ does not lie in the Grothendieck group of locally free sheaves $K^0$ as in the next remark. 

\begin{remark}
\label{rem:stable_maps_G0}
Consider the moduli space
\[
 M:=\Ms[1,0](\mathbb P^2,3),\qquad \operatorname{vdim}M=9.
\]
In Vakil--Zinger's plane-cubic example, the main component has dimension $9$ and is generically unobstructed. The one-tail component, parameterizing a contracted elliptic curve attached to a degree-three rational curve, has dimension $10$ and is generically smooth with a rank-one excess obstruction bundle. Hence
\[
 \operatorname{rk}_{\mathrm{main}}\mathcal O_M^{\mathrm{vir}}=1,\qquad
 \operatorname{rk}_{\mathrm{one\text{-}tail}}\mathcal O_M^{\mathrm{vir}}=0.
\]
These components meet when the rational map has a cusp at the attaching point. Since a perfect complex has locally constant virtual rank, this implies
\[
 \mathcal O_M^{\mathrm{vir}}\notin\operatorname{im}\bigl(K^0(M)\longrightarrow G_0(M)\bigr),
\]
even with rational coefficients. Thus projectivity of the target and quasi-smoothness of the derived moduli stack do not suffice to put the virtual structure sheaf in classical $K^0$.
\end{remark}

\begin{theorem}[Permutation-equivariant string and dilaton equations for stable maps]
\label{Thm:PE_stable_maps}
The following identities hold in $G_0^{G\times S_J}(\Ms[g,I](X,\beta))\otimes_{\mathbb Z}\Lambda$, with the completion convention fixed above and $\beta > 0$ or $2g-2 + |I| > 0$:
\[
    (\pi_J)_*\left(\mathcal O^{\mathrm{vir}}_{g,I\sqcup J,\beta}\,\mathcal U^{\mathrm{up}}(\mathbf q)\right)
    =\mathcal O^{\mathrm{vir}}_{g,I,\beta}\,\mathcal U(\mathbf q)\,
    \left(1-\mathcal H^\vee+\sum_{i\in I}\frac{q_i}{1-q_i}\mathcal O_i\right)^{\otimes J},
\]
and
\[
\begin{aligned}
    &(\pi_J)_*\left(
        \mathcal O^{\mathrm{vir}}_{g,I\sqcup J,\beta}\,f_I(L)\,
        \prod_{a\in J}(L_a-1)
    \right)\\
    &\qquad=
    \mathcal O^{\mathrm{vir}}_{g,I,\beta}\,f_I(l)\,
    \sum_{\mathcal P\in\operatorname{Part}(J)}
    \prod_{\xi\in\mathcal P}
    \left(\left(\mathcal H+\mathcal H^\vee-2+\sum_{i\in I}\mathcal O_i\right)\,\Lie(\xi)\right).
\end{aligned}
\]
The tagged summands $\mathcal O_i$ carry the permutation action of $G$, and the partition sum carries the same relabeling action as before.
\end{theorem}

\begin{proof}
The proof of the string and dilaton equations use the same reduction: extend the point-target identities to prestable curves, then apply base change and the projection formula. We give the details for the string equation and omit the analogous argument for the dilaton equation. 

Let $\mathfrak M_{g,I}$ be the stack of $I$-marked prestable curves of genus $g$. We first describe the relative modification stack $\mathfrak U_{g,I}^{J}$. Over a scheme $T$, its objects are families of contractions
\[
    (C';(p_i')_{i\in I},(p_a')_{a\in J})\xrightarrow{c}(C;(p_i)_{i\in I}),
\]
where $C',C$ are proper flat nodal curves of genus $g$, $c(p_i')=p_i$, and $c$ contracts rational trees and is an isomorphism elsewhere. Every contracted rational component has at least three special points with respect to the $I\sqcup J$ markings and nodes. No stability condition is imposed on the prestable core $C$.

For one new marking, this is the universal-curve construction: at a smooth point away from the old markings, simply add the marking; at an old marking, insert a three-pointed rational tail; at a node, insert a three-pointed rational bridge. Iterating this construction gives a proper flat morphism
\[
    \pi_J^{\mathfrak M}:\mathfrak U_{g,I}^{J}\longrightarrow\mathfrak M_{g,I},\qquad (C'\xrightarrow{c}C)\longmapsto C.
\]
The contraction description is independent of the chosen ordering of $J$ and gives the natural relabeling action. See \cite[Proposition~1.2 and Corollary~2.8]{BaeSchmitt} for the construction over the prestable stack.

Forgetting the maps to $X$ gives the Cartesian square
\[
\begin{tikzcd}[column sep=large, row sep=large]
    \Ms[g,I\sqcup J](X,\beta) \arrow[r,"u'"] \arrow[d,"\pi_J"'] \pb
    & \mathfrak U_{g,I}^{J} \arrow[d,"\pi_J^{\mathfrak M}"]\\
    \Ms[g,I](X,\beta) \arrow[r,"u"']
    & \mathfrak M_{g,I}
\end{tikzcd}
\]
as in \cite[Corollary 4.6]{behrendmanin}. On objects, these maps are
\[
\begin{tikzcd}[column sep=large, row sep=large]
    {[f':C'\to X]} \arrow[r,mapsto] \arrow[d,mapsto]
    & {[C'\xrightarrow{c}C]} \arrow[d,mapsto]\\
    {[f:C\to X]} \arrow[r,mapsto]
    & {[C]},
\end{tikzcd}
\qquad f'=f\circ c.
\]
Here $f:C\to X$ is obtained by forgetting $J$ and stabilizing the map. Conversely, a stable map $f:C\to X$ and a modification $c:C'\to C$ give the stable map $f\circ c:C'\to X$. These constructions are inverse in families, proving the Cartesian property.

For a decomposition $J=J_0\sqcup\bigsqcup_{i\in I}B_i$, the same boundary filtration has gluing factors
\[
\mathfrak U_{g,I}^{J_0}\times\prod_{\substack{i\in I\\B_i\ne\varnothing}}\Ms[0,B_i\sqcup\{i,*\}].
\]
This follows from the condition on $C'$ that the rational tree part should be stable.

Write $\widetilde L_i$ and $\widetilde l_i$ for the old cotangent lines on $\mathfrak U_{g,I}^{J}$ and $\mathfrak M_{g,I}$, respectively, and $\widetilde{\mathcal H}$ for the Hodge bundle on $\mathfrak M_{g,I}$. Let $\widetilde{\mathcal O}_i$ be the trivial line tagged by $i$. Put
\[
    \widetilde{\mathcal U}^{\mathrm{up}}(\mathbf q):=\prod_{i\in I}\frac1{1-q_i\widetilde L_i},\qquad \widetilde{\mathcal U}(\mathbf q):=\prod_{i\in I}\frac1{1-q_i\widetilde l_i}.
\]
All calculations on the prestable stacks are interpreted coefficientwise in $\mathbf q$.

The boundary proof of the string equation applies to this universal family. Indeed, the proof of Lemma~\ref{lem:core} uses only proper flat base change and invariance of structure-sheaf cohomology under rational-tree and bridge contractions. The cotangent comparison and divisor sequences are unchanged. For $J=J_0\sqcup\bigsqcup_iB_i$, the filtration has gluing factors
\[
    \mathfrak U_{g,I}^{J_0}\times\prod_{\substack{i\in I\\B_i\neq\varnothing}}\Ms[0,B_i\sqcup\{i,*\}].
\]
The rational tails are stable by the definition of $\mathfrak U_{g,I}^{J}$. The structure-sheaf term and Lemma~\ref{lem:tail_boundary_cohomology} therefore give
\[
    (\pi_J^{\mathfrak M})_*\widetilde{\mathcal U}^{\mathrm{up}}(\mathbf q)=\widetilde{\mathcal U}(\mathbf q)\,\sum_{J=J_0\sqcup\bigsqcup_iB_i}(1-\widetilde{\mathcal H}^{\vee})^{\otimes J_0}\,\prod_{i\in I}\left(\bigoplus_{a\geq1}q_i^a\widetilde{\mathcal O}_i\right)^{\otimes B_i}.
\]
Expanding the labelled tensor power identifies this with
\begin{equation}\label{stable map string}
    (\pi_J^{\mathfrak M})_*\widetilde{\mathcal U}^{\mathrm{up}}(\mathbf q)=\widetilde{\mathcal U}(\mathbf q)\,\left(1-\widetilde{\mathcal H}^{\vee}+\sum_{i\in I}\frac{q_i}{1-q_i}\widetilde{\mathcal O}_i\right)^{\otimes J}.
\end{equation}
This is an identity of completed equivariant $K$-classes. All filtrations and gluing maps commute with relabeling, and stability of the prestable core is not used.

For $\mathbf n\in\mathbb Z_{\geq0}^{I}$, the monomial insertion $E_{\mathbf n}:=\bigotimes_{i\in I}\widetilde L_i^{n_i}$ is perfect. Properness and flatness of $\pi_J^{\mathfrak M}$ give derived base change
\begin{equation}\label{derived diagram}
    \mathbf L u^*\mathbf R(\pi_J^{\mathfrak M})_*E_{\mathbf n}\simeq\mathbf R(\pi_J)_*\mathbf L(u')^*E_{\mathbf n}.
\end{equation}

The universal families give the natural identifications
\[
    (u')^*\widetilde L_i\simeq L_i,\qquad u^*\widetilde l_i\simeq l_i,\qquad u^*\widetilde{\mathcal H}^{\vee}\simeq\mathcal H^\vee.
\]
The Hodge comparison follows from cohomology and base change for the universal curve. Applying \eqref{derived diagram} coefficientwise to \eqref{stable map string} gives
\[
    (\pi_J)_*\left(\prod_{i\in I}\frac1{1-q_iL_i}\right)=\left(\prod_{i\in I}\frac1{1-q_il_i}\right)\left(1-\mathcal H^\vee+\sum_{i\in I}\frac{q_i}{1-q_i}\mathcal O_i\right)^{\otimes J}.
\]

The forgetting-tail axiom \cite[Proposition~8]{LeeQuantumK} gives
\[
    \mathcal O^{\mathrm{vir}}_{g,I\sqcup J,\beta}=\pi_J^*\mathcal O^{\mathrm{vir}}_{g,I,\beta},
\]
and moreover $\operatorname{ev}_i\circ\pi_J=\operatorname{ev}_i$. The projection formula therefore supplies the virtual structure sheaf and the evaluation insertions $\gamma_i$. All constructions are compatible with relabeling the markings, so the resulting identity has the required $G\times S_J$-equivariance.
\end{proof}

\section{Applications}
\label{sec:applications}
In this section, we compute the Euler characteristics of all powers of the cotangent line on the universal hyperelliptic curve. The main geometric input is the genus-zero permutation-equivariant computation \eqref{eq:Pn}, which is a special case of the specializations in Section~\ref{subsec:genus_zero_point_specializations}.
\subsection{Hyperelliptic moduli}

Fix $g\geq2$ and put $N=2g+2$. Let $\overline{\mathcal{H}}_g$ be the closed
Deligne--Mumford substack of $\Ms[g]$ obtained as the closure of the smooth
hyperelliptic locus, with its reduced structure. Equivalently, it is the
stack of stable hyperelliptic curves with their unique hyperelliptic
involution, whose fixed locus is finite. Define
\begin{equation}\label{eq:stablehyper}
 \overline{\mathcal{H}}_{g,1}:=
\overline{\mathcal{H}}_g\times_{\Ms[g]} \Ms[g,1],
 \qquad L:=L_1|_{\overline{\mathcal{H}}_{g,1}}.
\end{equation}
This is the universal stable curve over $\overline{\mathcal{H}}_g$, expressed as a
stack of stable one-pointed curves. The marking is not required to be a
Weierstrass point. If it lies over a node of the unpointed stable curve,
the corresponding one-pointed curve has the usual rational component
inserted at that node. We retain all automorphism groups.

For $n\geq2$, put
\begin{equation}\label{eq:Pn}
 P_n(q):=\chi\left([\Ms[0,n+1]/S_n];\frac1{1-qL_x}\right)
       =\frac1{\prod_{j=2}^{n}(1-q^j)}.
\end{equation}
Here $x$ is the distinguished marking and $S_n$ permutes the other
markings. This is the fixed-number-of-inputs component of Givental's
permutation-equivariant $J$-function of a point \cite{GiventalPermI}. It also follows from Section~\ref{subsec:genus_zero_point_specializations}: put $\nu=t$ with $\Psi^k(t)=t^k$. Then the invariant correlator with $n$ inputs is $t^nP_n(q)$, and Euler's identity
\[
    \exp\left(\sum_{k\geq1}\frac{t^k}{k(1-q^k)}\right)
    =\prod_{j\geq0}\frac{1}{1-tq^j}
    =\sum_{n\geq0}\frac{t^n}{\prod_{j=1}^n(1-q^j)}
\]
gives $P_n(q)=(1-q)\prod_{j=1}^n(1-q^j)^{-1}$ for $n\geq2$.
\begin{theorem}
\label{thm:hyper}
For the compactification \eqref{eq:stablehyper},
\begin{equation}\label{eq:hyperformula}
 \chi\left(\overline{\mathcal{H}}_{g,1};\frac1{1-qL}\right)
 =P_N(q)-\frac{q}{1-q}P_{N-1}(q^2)
 =\frac1{\prod_{j=2}^{N}(1-q^j)}
  -\frac{q}{(1-q)\prod_{j=2}^{N-1}(1-q^{2j})}.
\end{equation}
\end{theorem}

The proof splits into a geometric comparison (Section~\ref{subsec:admissible_model}) and a finite calculation (Section~\ref{subsec:boundary_jets}). The admissible-cover stack introduced next is
not identified with the stable hyperelliptic compactification as a stack; only a structure-sheaf and a cotangent-line comparison are needed.

\subsection{A pointed admissible-cover model}
\label{subsec:admissible_model}
A smooth hyperelliptic curve with a non-Weierstrass marking $p$ determines a rational curve with an unordered branch divisor and an additional marking $x$, the image of $p$. We extend this correspondence to the boundary using $\mathcal{A}_g$, relating $\overline{\mathcal H}_{g,1}$ to $S_N$-equivariant geometry in genus zero.

Work on $\Ms[0,N+1]$ with markings $x,b_1,\ldots,b_N$, all of weight one. For $\varnothing\neq S\subset\{1,\ldots,N\}$ with $|S|\leq N-2$, let $D_S\subset\Ms[0,N+1]$ be the boundary divisor whose $x$-component contains exactly the marking $x$ and the $b_i$ with $i\in S$. Set
\[
    D_{\mathrm{odd}}=\sum_{|S|\text{ odd}}D_S,\qquad D_1=\sum_{i=1}^{N}D_{\{i\}}.
\]
The group $S_N$ permutes the markings $b_i$. Root each irreducible odd divisor separately:
\begin{equation}\label{eq:rootmodel}
    \widetilde{\mathcal{A}}_g:=\prod_{D_S\subset D_{\mathrm{odd}},\,\Ms[0,N+1]}\sqrt[2]{(\Ms[0,N+1],D_S)},\qquad \mathcal{A}_g=[\widetilde{\mathcal{A}}_g/S_N],\qquad a:\mathcal{A}_g\longrightarrow[\Ms[0,N+1]/S_N].
\end{equation}
The product is a fiber product over $\Ms[0,N+1]$, not a single root of its reducible boundary sum. Let $E_1$ be the sum of the root divisors over $D_1$, so that $2E_1=a^*D_1$.

Writing $\widetilde a:\widetilde{\mathcal{A}}_g\to\Ms[0,N+1]$ for the root-stack projection, the comparison maps fit into the diagram
\[
\begin{tikzcd}[column sep=large, row sep=large]
    \widetilde{\mathcal{A}}_g \arrow[r] \arrow[d,"\widetilde a"']
    & \mathcal{A}_g \arrow[r,"\rho"] \arrow[d,"a"]
    & \overline{\mathcal H}_{g,1}\\
    \Ms[0,N+1] \arrow[r]
    & {[\Ms[0,N+1]/S_N]}
    &
\end{tikzcd}
\]
The left square is Cartesian, and the horizontal quotient maps forget the branch labels. The morphism $\rho$ is obtained by stabilizing the source of the double cover.

The roots record the square roots of smoothing parameters at ramified nodes. The stack $\widetilde{\mathcal{A}}_g$ parametrizes balanced admissible double covers of the labelled target, branched at the $b_i$, with a chosen lift $p$ of the unramified marking $x$. This is the all-weight-one case of Fedorchuk's construction: the separate boundary roots are given by \cite[Theorem~2.13]{Fedorchuk}, and the double cover with its chosen lift is given by \cite[Lemma~3.3 and Theorem~3.9]{Fedorchuk}. Choosing $p$ removes the deck-transformation ambiguity. The universal cover and its chosen section are compatible with relabeling the $b_i$ and therefore descend to $\mathcal{A}_g$.

Let $\mathcal Y\to \mathcal{A}_g$ be the universal rational orbicurve, and let $\varphi:C'\to\mathcal Y$ be its double cover, with $\varphi\circ p=x$. Stabilizing $C'$ with $p$ retained gives a family $\pi_C:C\to \mathcal{A}_g$ and a commutative diagram
\[
\begin{tikzcd}[column sep=large, row sep=large]
    C' \arrow[r,"\varphi"] \arrow[d,"c"']
    & \mathcal Y \arrow[d]\\
    C \arrow[r,"\pi_C"']
    & \mathcal{A}_g.
\end{tikzcd}
\]
The stable pointed family $(C,p_{\mathrm{st}})$, where $p_{\mathrm{st}}=c\circ p$, defines $\rho:\mathcal{A}_g\to\overline{\mathcal H}_{g,1}$.

Over a generic point of the root divisor above $D_S$, with $|S|$ odd, the induced map to the coarse target is ramified at the node, with local equations
\begin{equation}\label{eq:ramifiednode}
    zw=s,\qquad uv=t,\qquad u=z^2,\quad v=w^2,\quad t=s^2.
\end{equation}
Here $z,w$ are coordinates along the two source branches, and $u,v$ are coordinates along the corresponding coarse target branches. The smoothing parameters are $s$ on a root-stack atlas and $t=s^2$ on the coarse base. At an even node the two source nodes have the unchanged target smoothing parameter.

The stack $\mathcal{A}_g$ is smooth since the $D_S$ form a normal crossings divisor on the smooth space $\Ms[0,N+1]$, so iterated square roots along distinct components and the quotient by $S_N$ are smooth. The root stack $\widetilde{\mathcal{A}}_g$ has the same underlying topology as $\Ms[0,N+1]$, so it is irreducible; its quotient $\mathcal{A}_g$ is therefore irreducible as well.

The morphism $\rho$ is proper and is an isomorphism over the dense open subset $U$ of smooth hyperelliptic curves with a non-Weierstrass marking. Let $\widetilde{\mathcal{A}}_g^\circ$ denote the locus over the interior of $\Ms[0,N+1]$. Then
\[
    \rho^{-1}(U)=\mathcal{A}_g^\circ=[\widetilde{\mathcal{A}}_g^\circ/S_N].
\]
The inverse is the hyperelliptic quotient, together with the image of the marking and the unordered branch divisor.
\begin{lemma}[Structure-sheaf comparison]\label{lem:hyperO}
There is a natural isomorphism
\[
R\rho_*\OO_{\mathcal{A}_g} \simeq \OO_{\overline{\mathcal{H}}_{g,1}}.
\]
\end{lemma}
\begin{proof}

We use the following birational fact.
If $f:X\to Z$ is proper between smooth integral tame Deligne--Mumford
stacks in characteristic zero and is an isomorphism on a dense open,
then $Rf_*\OO_X=\OO_Z$. After an etale scheme atlas $U\to Z$, factor
$X_U\to U$ through its coarse algebraic space $X_c$. Tame coarse
pushforward is exact \cite{AOV}. The map $X_c\to U$ is proper and
birational, and $X_c$ has finite quotient, hence rational, singularities
\cite{Boutot}. A resolution of $X_c$, compared with the smooth space
$U$, gives $R(X_c\to U)_*\OO_{X_c}=\OO_U$. Etale base change and descent
give the assertion for $f$. We will apply this to $\rho$ by showing $\mathcal{A}_g$, and $\overline{\mathcal H}_{g,1}$ are smooth and irreducible.

We already saw that $\mathcal{A}_g$ is smooth and irreducible. Now we show these properties for $\overline{\mathcal H}_{g,1}$: By \cite[Prop.~2.23]{Pernice}, $\overline{\mathcal H}_g$ is smooth and
connected. Let $[C]\in\overline{\mathcal H}_g$ with hyperelliptic involution
$\iota$. Combining \cite[Prop.~2.10, Thm.~3.17]{Pernice} with the closed
immersion $\overline{\mathcal H}_g\hookrightarrow\Ms[g]$ shows that, \'etale
locally near $[C]$, $\overline{\mathcal H}_g=[D/\mathrm{Aut}(C)]$ with
$D=\mathrm{Def}(C)^\iota$, the fixed locus of $\iota$ on the smooth
deformation space $\mathrm{Def}(C)$. As $\iota$ has finite order in
characteristic $0$, $D$ is smooth with tangent space $T^\iota$, where
$T=\mathrm{Ext}^1(\Omega_C,\mathcal O_C)$. 

Since $\Ms[g,1]\to\Ms[g]$ is the universal curve, $\overline{\mathcal H}_{g,1}$
is the universal curve over $\overline{\mathcal H}_g$, so it is smooth away
from the nodes of the fibres. At a node $p$ of $C$ the universal curve over
$\mathrm{Def}(C)$ is $uv=t_p$, so over $D$ it is $uv=t_p|_D$, which is
regular if and only if $t_p|_D\notin\mathfrak m_D^2$, i.e.\ $dt_p|_{T^\iota}\ne0$.
The differential $dt_p$ is the $p$-component of the $\iota$-equivariant
surjection
\[
 T\twoheadrightarrow H^0(\mathcal Ext^1(\Omega_C,\mathcal O_C))
 =\bigoplus_pT^1_p,\qquad T^1_p=T_1\otimes T_2,
\]
Taking invariants is exact in characteristic $0$, so $T^\iota\to(\bigoplus_pT^1_p)^\iota$
is surjective, and it suffices to show that the $p$-component of
$(\bigoplus_pT^1_p)^\iota$ is nonzero. There are three cases.
\begin{itemize}
\item $\iota$ swaps $p$ and $\iota(p)$: the invariants in
 $T^1_p\oplus T^1_{\iota p}$ are the diagonal, which projects onto $T^1_p$.
\item $\iota$ fixes $p$ and exchanges the branches: $\iota^*u=\alpha v$,
 $\iota^*v=\alpha^{-1}u$, so $uv$ is invariant and $\iota$ acts trivially on
 $T^1_p$.
\item $\iota$ fixes $p$ and preserves the branches: by
 \cite[Prop.~1.3(c), Rem.~1.6]{Pernice}, finiteness of the fixed locus forces
 $\iota$ to act by $-1$ on both branch tangent lines (acting by $+1$ on a
 branch would make it the identity on the component containing it), hence
 trivially on $T_1\otimes T_2$.
\end{itemize}
So $\overline{\mathcal H}_{g,1}$ is smooth. It is connected, being proper and
flat with connected fibres over the connected stack $\overline{\mathcal H}_g$,
hence irreducible. Now, the birational fact gives the result.

\end{proof}

\begin{figure}[htbp]
  \centering
\definecolor{peMarkingColor}{HTML}{0072B2}
\definecolor{peBranchColor}{HTML}{D55E00}

\begin{tikzpicture}[
  pe/figure,
  pe/old/.append style={draw=peMarkingColor,fill=peMarkingColor},
  pe/branch/.append style={draw=peBranchColor,fill=peBranchColor},
  pe/node/.append style={draw=black,fill=black},
  pe/conjugate/.style={pe/old,fill=white,line width=.9pt},
  pe/legend/.style={font=\footnotesize,anchor=west}
]
  \node[pe/heading] at (0,3.0) {Target};
  \node[pe/heading] at (4.8,3.0) {Two-pointed source};
  \node[pe/heading] at (9.6,3.0) {Stabilized source};

  \draw[pe/curve] (0,0) ellipse (1.2 and .72);
  \draw[pe/curve] (0,1.47) circle (.75);
  \node at (0,.15) {$\mathbb P^1$};
  \node at (0,-.28) {$\cdots$};
  \node at (0,1.47) {$\mathbb P^1$};
  \node[pe/node] at (0,.72) {};
  \node[pe/old,label={above left:{$x$}}] at (-.5303,2.0003) {};
  \node[pe/branch,label={above=4pt:{$b_i$}}] at (0,2.22) {};
  \foreach \aa in {210,270,330}{
    \node[pe/branch] at ({1.2*cos(\aa)},{.72*sin(\aa)}) {};
  }

  \foreach \xx in {4.8,9.6}{
    \begin{scope}[shift={(\xx,0)}]
      \draw[pe/curve] (0,0) ellipse (1.2 and .72);
      \draw[pe/curve]
        (-.86,.08) .. controls (-.68,.32) and (-.43,.32) .. (-.25,.08)
        .. controls (-.43,-.15) and (-.68,-.15) .. (-.86,.08);
      \draw[pe/curve]
        (.25,.08) .. controls (.43,.32) and (.68,.32) .. (.86,.08)
        .. controls (.68,-.15) and (.43,-.15) .. (.25,.08);
      \node at (0,.08) {$\cdots$};
      \node at (0,-.38) {genus $g$};
    \end{scope}
  }

  \draw[pe/curve] (4.8,1.47) circle (.75);
  \node at (4.8,1.47) {$\mathbb P^1$};
  \node[pe/node] at (4.8,.72) {};
  \node[pe/old,label={above left:{$p$}}] at (4.2697,2.0003) {};
  \node[pe/conjugate,label={above right:{$p'$}}] at (5.3303,2.0003) {};
  \node[pe/old,draw=black,fill=black,label={above=5pt:{$p_{\mathrm{st}}$}}] at (9.6,.72) {};

  \draw[pe/arrow] (3.40,0) -- (1.40,0)
    node[midway,above=5pt] {$\varphi$}
    node[midway,below=5pt] {$2:1$};
  \draw[pe/arrow] (6.25,.15) -- (8.15,.15)
    node[midway,above=5pt] {$c$};

  \node at (0,-1.15) {$uv=t$};
  \node at (2.4,-1.15) {$t=s^2$};
  \node at (4.8,-1.15) {$zw=s$};

  \draw[black!25,line width=.5pt] (-1.35,-1.72) -- (10.95,-1.72);

  \begin{scope}[shift={(0,-3.6)}]
    \node at (1.9,1.45) {$|S|=2$};

    \draw[pe/curve]
      (2.413604,.791960)
      .. controls (2.10,.401697) and (1.82,.28) .. (1.82,0)
      .. controls (1.82,-.28) and (2.10,-.401697) .. (2.413604,-.791960)
      .. controls (2.85,-1.335031) and (1.68,-1.28) .. (.80,-1.04)
      .. controls (.01,-.824545) and (-.20,-.40) .. (-.20,0)
      .. controls (-.20,.40) and (.01,.824545) .. (.80,1.04)
      .. controls (1.68,1.28) and (2.85,1.335031) .. (2.413604,.791960);

    \draw[pe/curve]
      (.15,.10) .. controls (.33,.33) and (.58,.33) .. (.76,.10)
      .. controls (.58,-.13) and (.33,-.13) .. (.15,.10);
    \node at (1.10,.10) {$\cdots$};
    \node[font=\footnotesize] at (.86,-.38) {genus $g-1$};

    \draw[pe/curve] (3.05,0) ellipse (.90 and 1.12);
    \node[pe/node] at (2.413604,.791960) {};
    \node[pe/node] at (2.413604,-.791960) {};
    \node at (3.05,0) {$\mathbb P^1$};
    \node[pe/old,label={above right:{$p$}}] at (3.829423,.56) {};
    \node[pe/conjugate,label={below right:{$p'$}}] at (3.829423,-.56) {};
  \end{scope}

  \begin{scope}[shift={(5.8,-3.6)}]
    \node at (2.0,1.45) {$|S|=3$};

    \draw[pe/curve] (1.0,0) ellipse (1.2 and 1.10);
    \draw[pe/curve]
      (.15,.10) .. controls (.33,.33) and (.58,.33) .. (.76,.10)
      .. controls (.58,-.13) and (.33,-.13) .. (.15,.10);
    \node at (1.10,.10) {$\cdots$};
    \node[font=\footnotesize] at (1.0,-.38) {genus $g-1$};

    \draw[pe/curve] (3.10,0) ellipse (.90 and 1.12);
    \draw[pe/curve]
      (2.72,.16) .. controls (2.94,.42) and (3.26,.42) .. (3.48,.16)
      .. controls (3.26,-.10) and (2.94,-.10) .. (2.72,.16);
    \node[font=\footnotesize] at (3.10,-.36) {genus $1$};

    \node[pe/node] at (2.20,0) {};
    \node[pe/old,label={above right:{$p$}}] at (3.879423,.56) {};
    \node[pe/conjugate,label={below right:{$p'$}}] at (3.879423,-.56) {};
  \end{scope}

  \node[pe/old] at (.50,-5.45) {};
  \node[pe/legend] at (.72,-5.45) {marking};

  \node[pe/conjugate] at (3.05,-5.45) {};
  \node[pe/legend] at (3.27,-5.45) {conjugate $p'$};

  \node[pe/branch] at (6.25,-5.45) {};
  \node[pe/legend] at (6.47,-5.45) {target branch point};
\end{tikzpicture}
  \caption{The cotangent correction over the singleton boundary $D_i$.
    The target tail contains $x$ and one branch marking $b_i$; diamonds
    denote branch markings, with those on the complementary target drawn
    schematically. Its source tail contains $p$, $p'$ and the ramified
    attaching node. Forgetting $p'$ contracts this tail and leaves a
    Weierstrass marking. Here $E_i$ is the root divisor over $D_i$ and
    $E_1=\sum_iE_i$. The dual graphs below show two other generic boundary
    types: with two branch markings the marked rational component has
    two attachments, and with three it has genus one. Both survive
    stabilization with $p$ retained.}
  \label{fig:pe-hyperelliptic-correction}
\end{figure}
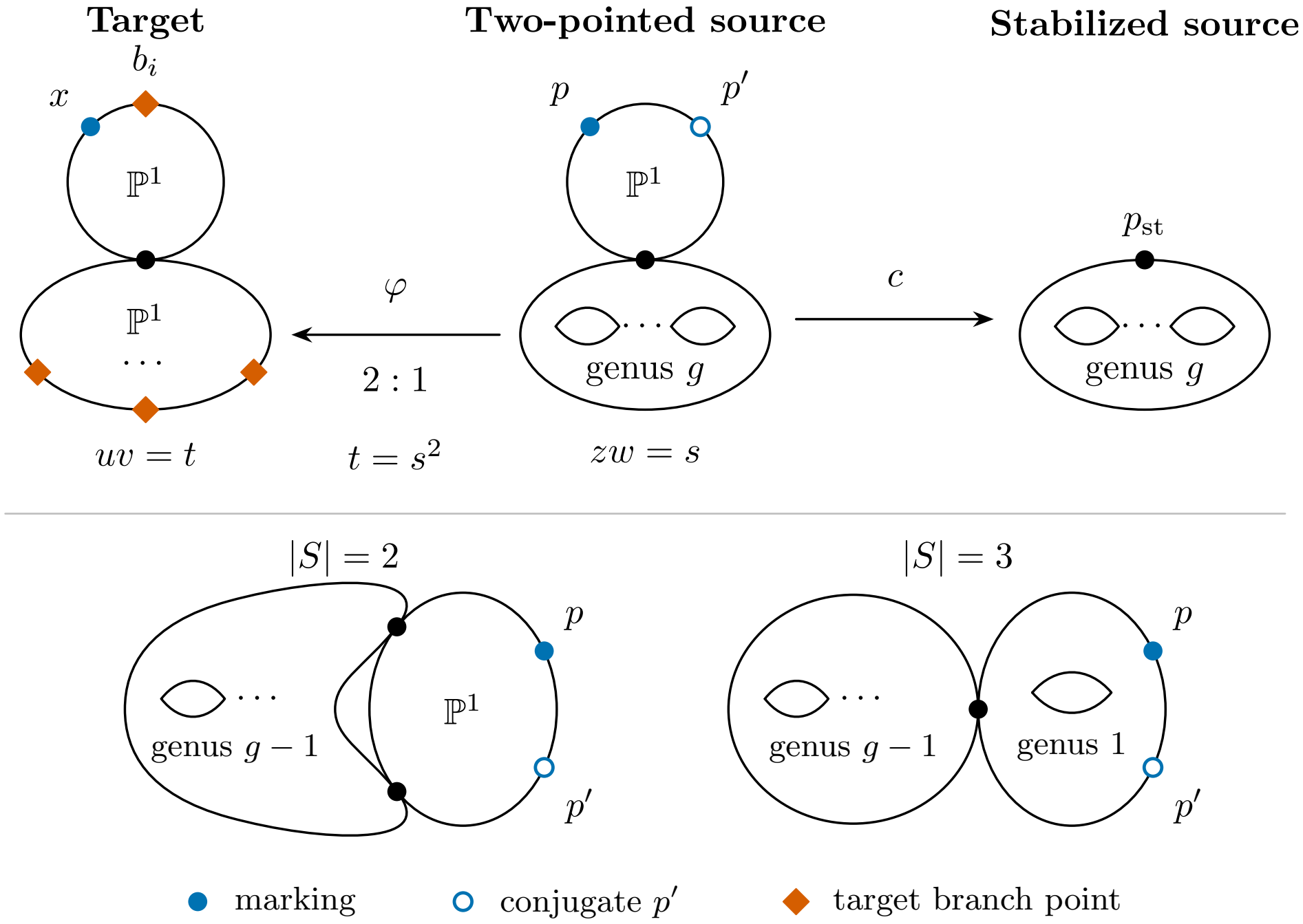

\begin{lemma}[Cotangent comparison]\label{lem:hyperL}
With the natural stabilizer characters,
\begin{equation}\label{eq:hyperL}
 \rho^*L=a^*L_x\otimes\OO_{\mathcal{A}_g}(-E_1).
\end{equation}
\end{lemma}
\begin{proof}
Let $\tau$ be the deck involution of the cover and $p'=\tau(p)$.  Since $x$
is unramified, $p'$ is a second section, disjoint from $p$. Therefore, $(C',p,p')$ is a family of two-pointed prestable curves of genus $g$. Recall that $C'$ was the universal source curve of the universal double cover. Let $f: \mathcal{A}_g \to \Ms[g,2]$ be the stabilization morphism, and let $\pi:\Ms[g,2] \to \Ms[g,1]$ forget $p'$. We obtain $ \rho = \pi \circ f$. Write $L^{(1)}$ for the cotangent line at $p$ in $\Ms[g,2]$, and $D_{12}$ for the boundary divisor whose generic point has a rational tail carrying exactly the two markings $p,p'$. The component containing $p$ is never contracted by $f$:
\begin{itemize}
    \item Over the interior of \(\mathcal{A}_g\), the target curve is smooth, so its double cover \(C'\) is also smooth. Hence the two-pointed curve \((C';p,p')\) is already stable, and \(f\) does not contract any component.

    \item Over a boundary divisor of \(\mathcal{A}_g\), let \(P'\) be the component of the target containing \(x\). We have two possibilities:
    \begin{enumerate}
        \item If \(P'\) contains at least one branch marking \(b_i\) or an odd node, then its double cover is connected. The component containing \(p\) therefore also contains \(p'\) and at least one node which is preimage of a node of $P'$. Hence it has at least three special points and is stable.

        \item If \(P'\) contains no branch markings and no odd node then its double cover is disconnected, and \(p\) and \(p'\) lie on different sheets. Since \(P'\) contains \(x\), stability of the target implies that it has at least two nodes. These nodes are even, and their inverse images give at least two nodes on the sheet containing \(p\). Thus this component has at least three special points (the two nodes and \(p\)), and is stable.
    \end{enumerate}
\end{itemize}

Consequently, the component containing \(p\) is never contracted by \(f\).
Therefore we obtain $f^*L^{(1)} \cong a^*L_x$. 

For the forgetful map $\pi$ we have $\pi^*L = L^{(1)}(-D_{12})$, therefore we obtain
\[
\rho^*L = f^* \pi^*L = f^*L^{(1)}(-D_{12}) = a^*L_x(-f^*D_{12}).
\]
It remains to show $f^*D_{12}=E_1$ as Cartier divisors. Note that $f^*D_{12}$ is a cartier divisor since $f(\mathcal{A}_g) \not\subset D_{12}$. As $\mathcal{A}_g$ is smooth,
it suffices to compare codimension-one components. A point over the interior of $\mathcal{A}_g$ has smooth source, so it misses $D_{12}$; hence only boundary divisors of $\mathcal{A}_g$(those over some $D_S$, $|S|$ even or odd) can occur. At the generic point of divisor $D_S$ the stabilization has tail carrying $p,p'$ if and only if $|S| =1$. For $|S|=1$ the $x$-side source is a $\mathbb P^1$ with $p,p'$ and the
ramified node. For $|S|\ge3$ odd, or $|S|\ge4$ even, the $x$-side source has
positive genus. For $|S|=2$ it is rational but has two attachments, and
the other side is then either stable or a contractible bridge. So the
codimension-one part of $f^{-1}(D_{12})$ is $E_1$. By \eqref{eq:ramifiednode}, at its generic point the
tail is joined at a ramified node with local equation $UV=s$, and $D_{12}$ is
cut out by the smoothing parameter of that node, so $f^*D_{12}=\operatorname{div}(s)=E_1$
with multiplicity one. This gives
\eqref{eq:hyperL}. All maps used are canonical, so the identification respects stabilizer characters. For instance, at a point of $E_1$ the extra $\mu_2$ acts as the hyperelliptic involution on $T^*_qC$ at the Weierstrass point $q$, hence by $-1$, matching its action on the conormal line of $E_1$. The singleton-boundary contraction responsible for this correction is illustrated in Figure~\ref{fig:pe-hyperelliptic-correction}.
\end{proof}

\subsection{Boundary jets and the finite calculation}
\label{subsec:boundary_jets}
The local invariant sections on a root chart $t=s^2$ give, for $k\geq0$,

\begin{lemma}  
\[
 Ra_*\OO(-kE_1)=\OO\bigl(-\lceil k/2\rceil D_1\bigr).
\]
\end{lemma}

\begin{proof}
Local sections of $ \OO(-kE_1)$ are given by the ideal $(s^k)$, and taking pushforward is just to take $\mu_2$-invariants under $s \mapsto -s$, so the invariant sections are given by the ideal $(s^{2 \lceil k/2\rceil}) $, which is $(t^{\lceil k/2\rceil})$ on $[Y_N/S_N]$, since $t=s^2$. The higher pushforwards are zero, and
the other root divisors have no twist and contribute the structure sheaf.

\end{proof}
By projection formula and Lemmas~\ref{lem:hyperO} and \ref{lem:hyperL},
\begin{equation}\label{eq:hyperreduction}
 \chi(\overline{\mathcal{H}}_{g,1},L^k) = \chi(\overline{\mathcal{H}}_{g,1},\rho_*(\rho^*L^k \,\mathcal{O}_{\mathcal{A}_g})) = \chi(\mathcal{A}_g,a^*L_x^k \,\mathcal{O}_{\mathcal{A}_g}(-kE_1))
 =\chi^{S_N}\left(Y_N,L_x^k(-mD_1)\right)
\end{equation}
for $m=\lceil k/2\rceil$. Here $\chi^{S_N}$ means the index of invariant cohomology.

Let $A_{n,k} \coloneqq [q^k]P_n(q)$, where $P_n(q)$ is from \eqref{eq:Pn}. The singleton divisors
$D_i=D_{\{i\}}$ are pairwise disjoint, and
\[
 D_i\simeq\Ms[0,N],\qquad
 L_x|_{D_i}\simeq\OO,
 \qquad \OO(-D_{i})|_{D_{i}}\simeq L_{\bullet},
\]
where $\bullet$ is the attaching marking on the complementary component.
The stabilizer of $D_i$ is $S_{N-1}$; it acts trivially on the cotangent
line of the rigid three-pointed tail. The filtration of
$\OO/\OO(-mD_1)$ therefore has invariant index
$\sum_{j=0}^{m-1}A_{N-1,j}$. There is one orbit of singleton divisors,
so no additional factor $N$ appears. We obtain
\begin{equation}\label{eq:hypercoeff}
 \chi(\overline{\mathcal{H}}_{g,1},L^k)
 =A_{N,k}-\sum_{0\leq j<\lceil k/2\rceil}A_{N-1,j}.
\end{equation}

\begin{proof}[Proof of Theorem~\ref{thm:hyper}]
For a fixed $j\geq0$, the condition $j<\lceil k/2\rceil$ is equivalent
to $k\geq2j+1$. Summing \eqref{eq:hypercoeff} gives
\[
 \sum_{k\geq0}q^k\sum_{j<\lceil k/2\rceil}A_{N-1,j}
 =\frac{q}{1-q}\sum_{j\geq0}A_{N-1,j}q^{2j}
 =\frac{q}{1-q}P_{N-1}(q^2).
\]
Subtract this from $P_N(q)$ and use \eqref{eq:Pn}.
\end{proof}
\begin{example}[Genus two]
Every stable genus-two curve is hyperelliptic, so
$\overline{\mathcal{H}}_{2,1}=\Ms[2,1]$. In this case
\[
 \chi\left(\Ms[2,1];\frac1{1-qL}\right)
 =\frac1{\prod_{j=2}^{6}(1-q^j)}
  -\frac{q}{(1-q)(1-q^4)(1-q^6)(1-q^8)(1-q^{10})}.
\]
\end{example}

\begin{remark}[Consistency checks]
\label{rem:genus_two_check}
The constant and linear coefficients in the example give
\[
    \chi(\Ms[2,1],\OO)=1,\qquad \chi(\Ms[2,1],L)=-1.
\]
These agree with the ordinary string and dilaton equations, as follows. Every genus-two curve has its hyperelliptic involution as an automorphism, and the involution acts by $-1$ on $\mathcal H$ and $\mathcal H^\vee$. Hence $\chi(\Ms[2],\mathcal H)=\chi(\Ms[2],\mathcal H^\vee)=0$, while $\chi(\Ms[2],\OO)=1$, because the coarse moduli space is rational with rational singularities. Corollary~\ref{cor:string_eqn} (with $n=0$) then gives $\chi(\Ms[2,1],\OO)=1$, and Corollary~\ref{cor:dilaton_eqn} gives $\chi(\Ms[2,1],L-1)=0+0-2=-2$.

The leading pole at $q=1$ gives a further check. Since $\dim\Ms[2,1]=4$, we obtain
\[
    \lim_{q\to1}(1-q)^5\chi\!\left(\Ms[2,1];\frac1{1-qL}\right)=\frac1{720}-\frac1{1920}=\frac1{24^2\,2!}=\intop\nolimits_{\Ms[2,1]}\psi_1^4,
\]
where $\psi_1=c_1(L)$. Thus the leading pole agrees with the cohomological one-point invariant.
\end{remark}
\appendix
\section{Proof of string equation via weighted stable curves and wall crossing}
\label{app:weighted_proof}

We give another proof of the permutation-equivariant string equation (Theorem~\ref{Thm:PE_string}) using weighted stable curves and Hassett reduction. We keep the notation of the theorem and assume $2g-2+|I|>0$.

The case $J=\varnothing$ is immediate. Assume $J\neq\varnothing$, choose a rational number $0<\epsilon<1/|J|$, and factor the forgetting morphism as
\[
    \Ms[g,I\sqcup J]\xrightarrow{r}\Ms[g,(1^I,\epsilon^J)]\xrightarrow{\rho}\mathcal C_{g,I}^{J}\xrightarrow{\pi^J}\Ms[g,I].
\]
Here $r$ is the Hassett reduction \cite[Theorems~2.1 and~4.1]{Hassett}: the markings in $I$ have weight one, while those in $J$ have weight $\epsilon$. It contracts exactly the rational tails carrying only markings from $J$. We write
\[
    \mathcal C_{g,I}^{J}:=\prod_{a\in J,\,\Ms[g,I]}\mathcal C_{g,I}
\]
for the $J$-fold fiber product of the universal curve $\pi:\mathcal C_{g,I}\to\Ms[g,I]$, and $\pi^J$ for its structural projection.

For each $a\in J$, forgetting the other light markings gives
\[
    \rho_a:\Ms[g,(1^I,\epsilon^J)]\longrightarrow\Ms[g,(1^I,\epsilon^{\{a\}})]\cong\mathcal C_{g,I}.
\]
The last identification is the usual identification with the universal curve: increasing the weight of the single remaining light marking does not change stability. The product map $\rho=(\rho_a)_{a\in J}$ is proper, birational, and $S_J$-equivariant, and
\[
    \pi_J=\pi^J\circ\rho\circ r.
\]

Generating series are interpreted coefficientwise, following Subsection~\ref{subsec:rational_function_conventions}. On the possibly singular fiber product $\mathcal C_{g,I}^{J}$, we use coherent equivariant $K$-theory $G_0$; on the smooth moduli spaces this agrees with $K^0$. As before, $f_*[E]=[Rf_*E]$ denotes pushforward of $K$-classes. Derived isomorphisms are stated explicitly.

We first establish a formula for fixed exponents $\mathbf n=(n_i)_{i\in I}\in\mathbb Z_{\geq0}^{I}$. Consider decompositions and positive pole orders
\[
    J=J_0\sqcup\bigsqcup_{i\in I}B_i,\qquad d_a\geq1\quad(a\in J\setminus J_0),\qquad b_i:=\sum_{a\in B_i}d_a\leq n_i.
\]
Thus $J_0$ records the coordinates with no pole, and $B_i$ records those with a pole at the old marking $i$. We call these data admissible for $\mathbf n$.

\noindent\textbf{Claim.}
For every $\mathbf n\in\mathbb Z_{\geq0}^{I}$, we have
\begin{equation}\label{eqn:pf_thm_1}
    (\pi_J)_*\left(\prod_{i\in I}L_i^{n_i}\right)=\sum_{\substack{J=J_0\sqcup\bigsqcup_iB_i\\d_a\geq1,\ b_i\leq n_i}}(1-\mathcal H^\vee)^{\otimes J_0}\,\prod_{i\in I}l_i^{n_i-b_i}.
\end{equation}
The sum is over the admissible data, with $S_J$ relabeling the summands. The following lemmas establish this claim; summing over $\mathbf n$ then gives the string equation.

\begin{lemma}
\label{lem:cotangent_comparison_reduction}
Let $L_i^{(\epsilon)}$ be the cotangent line at the old marking $i$ on $\Ms[g,(1^I,\epsilon^J)]$. Then
\[
    r_*\left(\prod_{i\in I}\frac{1}{1-q_iL_i}\right)=\prod_{i\in I}\frac{1}{1-q_iL_i^{(\epsilon)}}.
\]
\end{lemma}

\begin{proof}
The reduction does not contract any component containing an old marking, so $r^*L_i^{(\epsilon)}\simeq L_i$. Moreover, $r$ is proper and birational between smooth Deligne--Mumford stacks in characteristic zero. The rational-singularity property of the target therefore gives
\[
    Rr_*\OO_{\Ms[g,I\sqcup J]}\simeq\OO_{\Ms[g,(1^I,\epsilon^J)]}.
\]
The projection formula, applied coefficientwise, proves the identity.
\end{proof}

Let $x_i:\Ms[g,I]\to\mathcal C_{g,I}$ be the section corresponding to $i\in I$, and let $\operatorname{pr}_a:\mathcal C_{g,I}^{J}\to\mathcal C_{g,I}$ be the projection indexed by $a\in J$. Define
\[
    H_{i,a}:=\operatorname{pr}_a^{-1}\bigl(x_i(\Ms[g,I])\bigr).
\]
Thus $H_{i,a}$ is the divisor on which the $a$-th moving point meets the old section $i$.

For $i\in I$ and $\varnothing\neq S\subseteq J$, let $D_{i,S}$ be the boundary divisor on $\Ms[g,(1^I,\epsilon^J)]$ whose generic curve has a rational tail containing $i$ and the light markings in $S$, but no other old marking.

This tail becomes unstable after forgetting $J$. The contraction is illustrated in Figure~\ref{fig:core-tail-contraction}, with $S=B_i$ for the tail attached at $i$.

\begin{lemma}
\label{lem:PE_cotangent_comparison}
For every $i\in I$ and $a\in J$, we have
\[
    L_i^{(\epsilon)}\simeq(\pi^J\circ\rho)^*l_i\otimes\OO\left(\sum_{\varnothing\neq S\subseteq J}D_{i,S}\right),\qquad \rho^*H_{i,a}=\sum_{\substack{S\subseteq J\\a\in S}}D_{i,S}.
\]
Consequently,
\[
    \sum_{\varnothing\neq S\subseteq J}D_{i,S}=\rho^*\left(\sum_{a\in J}H_{i,a}\right)-\sum_{\substack{S\subseteq J\\|S|\geq2}}(|S|-1)D_{i,S}.
\]
\end{lemma}

\begin{proof}
We argue by induction on $|J|$. Let $f_a$ forget one light marking $a$, and use primes for the cotangent lines and boundary divisors on its target. The one-point comparison gives
\[
    L_i^{(\epsilon)}\simeq f_a^*L_i'\otimes\OO(D_{i,\{a\}}),\qquad f_a^*D_{i,T}'=D_{i,T}+D_{i,T\sqcup\{a\}}\quad(\varnothing\neq T\subseteq J\setminus\{a\}).
\]
The two divisors in the second identity correspond to placing $a$ on the core or on the tail. Their multiplicities are one: where forgetting $a$ contracts a rational bridge, the target smoothing parameter is the product of the two source smoothing parameters.

Induction now gives the first identity, since the singleton $\{a\}$ and the subsets $T$, $T\sqcup\{a\}$ account for every nonempty subset of $J$ exactly once.

With only one light marking, its moving point meets the old section precisely on the singleton divisor. Retaining $a$ and successively forgetting the other light markings, the same boundary pullback formula therefore gives
\[
    \rho^*H_{i,a}=\sum_{\substack{S\subseteq J\\a\in S}}D_{i,S}.
\]
Summing over $a$ counts $D_{i,S}$ exactly $|S|$ times and proves the last identity.
\end{proof}

Define
\[
    \mathcal J_i:=\sum_{a\in J}\prod_{\substack{b\in J\\b\neq a}}\OO(-H_{i,b})\subseteq\OO_{\mathcal C_{g,I}^{J}},\qquad E_i:=\sum_{\substack{S\subseteq J\\|S|\geq2}}(|S|-1)D_{i,S}.
\]
Products of ideal sheaves below are their ordinary ideal products inside the structure sheaf. The cotangent comparison introduces the exceptional divisor $E_i$; the next lemma converts its contribution into the collision ideal $\mathcal J_i$.

\begin{lemma}[Toric direct image]
\label{lem:PE_toric_direct_image}
For integers $n_i\geq0$, there is a canonical $S_J$-equivariant isomorphism
\[
    R\rho_*\OO\left(-\sum_{i\in I}n_iE_i\right)\simeq\left(\prod_{i\in I}\mathcal J_i^{n_i}\right).
\]
\end{lemma}

\begin{proof}
Put $X:=\mathcal C_{g,I}^{J}$ and $Y:=\Ms[g,(1^I,\epsilon^J)]$. We separate the proof into three steps.

\medskip
\noindent\textbf{Step 1. Principalization.}
We prove
\[
    \mathcal J_i\OO_Y:=\operatorname{im}(\rho^*\mathcal J_i\longrightarrow\OO_Y)=\OO_Y(-E_i)
\]
by induction on $|J|$. The case $|J|=1$ is immediate.

Write $J=J'\sqcup\{a\}$ and use primes for the corresponding objects with light-label set $J'$, keeping the same weight $\epsilon$. Forgetting $a$ gives the commutative diagram
\[
\begin{tikzcd}[column sep=large, row sep=large]
    Y \arrow[r,"f_a"] \arrow[d,"\rho"']
    & Y' \arrow[d,"\rho'"]\\
    X \arrow[r,"\operatorname{pr}_{J'}"']
    & X'.
\end{tikzcd}
\]
Since $\operatorname{pr}_{J'}^*H'_{i,b}=H_{i,b}$ for $b\in J'$, the definition gives
\[
    \mathcal J_i=\OO_X(-H_{i,a})(\mathcal J_i'\OO_X)+\OO_X\left(-\sum_{b\in J'}H_{i,b}\right).
\]
Lemma~\ref{lem:PE_cotangent_comparison} gives
\[
    \rho^*H_{i,a}+f_a^*E_i'=E_i+D_{i,\{a\}},\qquad \sum_{b\in J'}\rho^*H_{i,b}=E_i+\sum_{\varnothing\neq T\subseteq J'}D_{i,T}.
\]
Extending the preceding ideal identity to $Y$ and applying induction therefore yields
\[
    \mathcal J_i\OO_Y=\OO_Y(-E_i)\otimes\left(\OO_Y(-D_{i,\{a\}})+\OO_Y\left(-\sum_{\varnothing\neq T\subseteq J'}D_{i,T}\right)\right).
\]
For every nonempty $T\subseteq J'$, the divisors $D_{i,\{a\}}$ and $D_{i,T}$ are disjoint by the boundary intersection rule. The two ideals in parentheses are therefore comaximal, so their sum is $\OO_Y$. This proves the principalization identity.

\medskip
\noindent\textbf{Step 2. Vanishing on the normalized blowup.}
Put $\mathfrak a:=\prod_i\mathcal J_i^{n_i}$, and write $\overline{\mathfrak a}$ for its integral closure. Let $\beta:Z\to X$ be the normalized blowup of $\mathfrak a$. Step~1 and the universal property of the blowup, followed by normality of $Y$, give a factorization
\[
    Y\xrightarrow{h}Z\xrightarrow{\beta}X,\qquad \OO_Y\left(-\sum_i n_iE_i\right)\simeq h^*(\mathfrak a\OO_Z).
\]
The map $h$ is proper and birational.

We check the required properties of $Z$ locally. Near moving points specializing to a node of the stabilized curve, the fiber product $X$ has, up to smooth factors, the form
\[
    \operatorname{Spec}\frac{\CC[u_1,v_1,\ldots,u_r,v_r,t]}{(u_av_a-t)_{a=1}^{r}}.
\]
Different nodes give independent groups of these equations. These are normal affine toric models. Since the old sections lie in the smooth locus of the universal curve, the coordinates near them are independent smooth coordinates, separate from the node coordinates. The ideal $\mathfrak a$ is monomial in these old-section coordinates.

Consequently, $\beta$ is étale-locally a normalized monomial blowup, up to smooth factors. Thus $Z$ has rational singularities, and smoothness of $Y$ gives
\[
    Rh_*\OO_Y\simeq\OO_Z.
\]
The invertible ideal $\mathfrak a\OO_Z$ is $\beta$-ample. Relative toric vanishing gives
\[
    R^k\beta_*(\mathfrak a\OO_Z)=0\qquad(k>0)
\]
on these charts, hence globally by flat base change; see \cite[Theorem~5.2]{Fujino}. Notice that this applies to the normalized blowup $\beta$; no toric description of $h$ is required.

The projection formula and the normalized-blowup description of integral closure now give
\[
    R\rho_*\OO\left(-\sum_i n_iE_i\right)\simeq R\beta_*(\mathfrak a\OO_Z)\simeq\overline{\mathfrak a}.
\]

\medskip
\noindent\textbf{Step 3. Integral closure.}
If at most one moving point lies on $x_i$, then $\mathcal J_i$ is the unit ideal. Near a point of $X$ where exactly the moving points in a set $R$, $|R|=r\geq2$, lie on the old section $x_i$, let $z_b=0$ ($b\in R$) be the local equations of the divisors $H_{i,b}$. For $b\notin R$, the factor $\OO(-H_{i,b})$ is a unit there. Hence, locally,
\[
    \mathcal J_i=I_r:=(g_1,\ldots,g_r),\qquad g_a=\prod_{b\in R\setminus\{a\}}z_b.
\]
The terms of $\mathcal J_i$ with $a\notin R$ give $\prod_{b\in R}z_b\in I_r$. After identifying $R$ with $\{1,\ldots,r\}$, for $\alpha\in\mathbb Z_{\geq0}^{r}$ we have
\[
    z^\alpha\in I_r^n\Longleftrightarrow\sum_{a=1}^{r}\max\{n-\alpha_a,0\}\leq n\Longleftrightarrow\sum_{a\in S}\alpha_a\geq n(|S|-1)\quad\text{for every nonempty }S\subseteq\{1,\ldots,r\}.
\]
Indeed, membership means that nonnegative integers $c_a$ can be chosen with $\sum_a c_a=n$ so that
\[
    \prod_a g_a^{c_a}=\prod_a z_a^{n-c_a}
\]
divides $z^\alpha$. Such a choice exists precisely when the first inequality holds.

These inequalities also prove integral closedness. The integral closure of a monomial ideal is monomial. For a monomial in the integral closure of $I_r^n$, a positive integral power belongs to the corresponding power of $I_r^n$. Applying the inequalities to that power and dividing by its exponent gives the same inequalities for the original monomial, which therefore already belongs to $I_r^n$.

Different old sections involve disjoint coordinate blocks. The same argument applies to their product, while the remaining node-coordinate semigroups are saturated. Hence $\overline{\mathfrak a}=\mathfrak a$. Together with Step~2, this proves the lemma. All identifications are compatible with relabeling.
\end{proof}

For $\mathbf n=(n_i)_{i\in I}\in\mathbb Z_{\geq0}^{I}$, put
\[
    \mathcal F_{\mathbf n}:=\OO\left(\sum_{i\in I}\sum_{a\in J}n_iH_{i,a}\right)\otimes\prod_{i\in I}\mathcal J_i^{n_i}.
\]
We use the admissible decompositions and pole orders introduced above.

\begin{lemma}[Principal-parts filtration]
\label{lem:PE_principal_parts}
In $S_J$-equivariant $K$-theory,
\[
    (\pi^J)_*[\mathcal F_{\mathbf n}]=\sum_{\substack{J=J_0\sqcup\bigsqcup_iB_i\\d_a\geq1,\ b_i\leq n_i}}(1-\mathcal H^\vee)^{\otimes J_0}\,\prod_{i\in I}l_i^{-b_i}.
\]
The sum is over admissible decompositions and pole orders, with $S_J$ relabeling the summands.
\end{lemma}

\begin{proof}
Since $x_i^*\OO(x_i)\simeq l_i^{-1}$, the principal-parts sequences are
\[
    0\longrightarrow\OO((d-1)x_i)\longrightarrow\OO(dx_i)\longrightarrow R^0(x_i)_*l_i^{-d}\longrightarrow0,\qquad d\geq1.
\]
Regard sums and products below as subsheaves of meromorphic functions. The definition of $\mathcal J_i$ gives
\[
    \OO\left(n_i\sum_{a\in J}H_{i,a}\right)\mathcal J_i^{n_i}=\left(\sum_{a\in J}\OO(H_{i,a})\right)^{n_i}.
\]
In a fixed coordinate, divisors coming from different old sections are disjoint. Consequently,
\[
    \OO(dH_{i,a}+eH_{j,a})=\OO(dH_{i,a})+\OO(eH_{j,a})\qquad(i\neq j,\ d,e\geq0).
\]
Expanding the products gives the total-pole-order filtration
\[
    \mathcal F_{\mathbf n}^{\leq m}:=\sum_{\substack{J=J_0\sqcup\bigsqcup_iB_i\\d_a\geq1,\ b_i\leq n_i,\ \sum_i b_i\leq m}}\OO\left(\sum_{i\in I}\sum_{a\in B_i}d_aH_{i,a}\right),\qquad\mathcal F_{\mathbf n}^{\leq-1}:=0.
\]
This is a finite $S_J$-invariant filtration exhausting $\mathcal F_{\mathbf n}$.

Let $\iota_{(B_i)}:\mathcal C_{g,I}^{J_0}\hookrightarrow\mathcal C_{g,I}^{J}$ fix coordinate $a\in B_i$ at the old section $x_i$. Tensoring the principal-parts sequences in the different coordinates gives
\[
    \operatorname{gr}_m\mathcal F_{\mathbf n}\simeq\bigoplus_{\substack{J=J_0\sqcup\bigsqcup_iB_i\\d_a\geq1,\ b_i\leq n_i,\ \sum_i b_i=m}}R^0(\iota_{(B_i)})_*(\pi^{J_0})^*\left(\bigotimes_{i\in I}l_i^{-b_i}\right).
\]
Here $\pi^\varnothing$ is the identity of $\Ms[g,I]$.

To check this, choose local parameters in the curve factors near the old sections. Multiplication by a parameter in a pole coordinate lowers the total pole order, so the leading coefficient lies on the corresponding section stratum with the displayed twist. Iterating the one-variable principal-parts sequences gives these quotients; their flatness over the base preserves exactness under tensor products. Lowering pole orders preserves $b_i\leq n_i$, so the same calculation applies to the admissible subfiltration.

Finally, derived K\"unneth gives
\[
    (\pi^{J_0})_*[\OO_{\mathcal C_{g,I}^{J_0}}]=(1-\mathcal H^\vee)^{\otimes J_0}.
\]
Applying $(\pi^J)_*$ to the graded quotients and using the projection formula proves the identity. The construction commutes with relabeling, proving the equivariant statement.
\end{proof}

\begin{proof}[Proof of Theorem~\ref{Thm:PE_string}]
For fixed $\mathbf n$, combine Lemmas~\ref{lem:cotangent_comparison_reduction}, \ref{lem:PE_cotangent_comparison}, and~\ref{lem:PE_toric_direct_image} with the projection formula to obtain
\[
    (\pi_J)_*\left(\prod_{i\in I}L_i^{n_i}\right)=\left(\prod_{i\in I}l_i^{n_i}\right)\,(\pi^J)_*[\mathcal F_{\mathbf n}].
\]
Lemma~\ref{lem:PE_principal_parts} proves the claim \eqref{eqn:pf_thm_1}.

Multiply by $\prod_iq_i^{n_i}$ and sum over $\mathbf n$. For each fixed decomposition and collection of pole orders, admissibility means precisely $n_i\geq b_i$. Writing $n_i=b_i+m$ gives
\[
    \sum_{n_i\geq b_i}q_i^{n_i}l_i^{n_i-b_i}=\frac{q_i^{b_i}}{1-q_il_i},\qquad q_i^{b_i}=\prod_{a\in B_i}q_i^{d_a}.
\]
The interchange of sums is valid coefficientwise, since only finitely many admissible data contribute to each monomial.

Summing the positive pole orders and distributing the labelled tensor power gives
\[
    (\pi_J)_*\mathcal U^{\mathrm{up}}(\mathbf q)=\mathcal U(\mathbf q)\,\left(1-\mathcal H^\vee+\sum_{i\in I}\frac{q_i}{1-q_i}\mathcal O_i\right)^{\otimes J}.
\]
Each new label contributes either the core term $1-\mathcal H^\vee$ or a positive pole term at an old section.

All constructions commute with relabeling the old markings and their tagged copies. When $q_{h(i)}=q_i$ for $h\in G$, the identity is therefore $G\times S_J$-equivariant. This proves the theorem.
\end{proof}

\begin{remark}
The same set of techniques can be used to prove the permutation-equivariant dilaton equation (Theorem~\ref{Thm:PE_dilaton}). We omit the proof for brevity.
\end{remark}

\end{document}